\documentclass[10pt]{amsart}
\usepackage{graphicx}
\usepackage{amsmath,amscd,amsthm,amsxtra,stackrel}
\usepackage{epsfig,graphics,color,colortbl}
\IfFileExists{yhmath.sty}{\usepackage{yhmath}}{}
\usepackage{amssymb,latexsym} 
\usepackage{mathrsfs}
\usepackage{bm}
\usepackage[poly,all]{xy}
\usepackage{tikz-cd}
\usepackage[draft]{todonotes}
\usepackage{upgreek}
\IfFileExists{ytableau.sty}{\usepackage{ytableau}}{}
\IfFileExists{stmaryrd.sty}{\usepackage{stmaryrd}}{}
\usepackage{verbatim}
\usepackage{mathtools}
\usepackage[title]{appendix}
\usepackage{enumerate}
\usepackage{needspace}
\IfFileExists{ulem.sty}{\usepackage[normalem]{ulem}}{}
\usepackage{datetime}
\usepackage[pagewise]{lineno} 
\usepackage{longtable}
\usepackage{tabularx}
\usepackage{array}
\usetikzlibrary{decorations.pathreplacing,decorations.pathmorphing}
\usepackage{adjustbox}
\usepackage{multicol}
\usepackage{multirow}
\usepackage{diagbox}
\usepackage{float}
\usepackage{hyperref}

\usetikzlibrary{calc}

\newtheorem{thm}{\bf Theorem}[section]

\newtheorem{prop}[thm]{\bf Proposition}
\newtheorem{cor}[thm]{\bf Corollary}
\newtheorem{lem}[thm]{\bf Lemma}
\newtheorem{rem}[thm]{\bf Remark}

\numberwithin{equation}{section}

\newcommand{\mf}{\mathfrak}

\newcommand{\ov}{\overline}

\newcommand{\bi}{{\bf i}}
\newcommand{\bj}{{\bf j}}

\newcommand{\Z}{\mathbb{Z}}
\newcommand{\Q}{\mathbb{Q}}

\newcommand{\e}{\epsilon}

\newcommand{\gl}{\mf{gl}}

\newcommand{\g}{\mf{g}}

\newcommand{\bgamma}{\boldsymbol{\gamma}}
\newcommand{\bdelta}{\boldsymbol{\delta}}

\usepackage{graphicx}
\newcommand{\HOM}{\mathrm{H\scalebox{0.8}{OM}}}
\newcommand{\EXT}{\mathrm{E\scalebox{0.8}{XT}}}

\makeatletter
\newcommand{\raisedeqtag}[1]{%
  \def\maketag@@@##1{\hbox{\m@th\normalfont\raisebox{#1}{##1}}}%
}
\makeatother

\begin{document}
\title[]{Reflection Functors and Dual Canonical Basis for Length-Two Kostant Partitions of Classical Type}

\author{JIWON CHUN}
\address{Department of Mathematical Sciences, Seoul National University, Seoul 08826, Korea}
\email{tyu06060@snu.ac.kr}

\author{AKITO URUNO}
\address{Mathematics Division, National Center for Theoretical Sciences, Taipei 106319, Taiwan}
\email{a.uruno@ncts.ntu.edu.tw}

\thanks{The first author is supported by the National Research Foundation of Korea(NRF) grant funded by the Korea government(MSIT) (No.2020R1A5A1016126 and RS-2024-00342349). The second author is supported by National Center for Theoretical Sciences.}

\begin{abstract}
    We construct explicit resolutions for the simple modules indexed by length-two Kostant partitions over the quiver Hecke algebras of classical type. These resolutions extend the exact sequences of Brundan--Kleshchev--McNamara associated to the minimal pairs to the case of arbitrary pairs of positive roots. We first construct a finite collection of exact sequences in small ranks of root systems, and then apply reflection functors to obtain the resolutions for pairs of distinct positive roots in arbitrary rank. As an application, we show that the class of the corresponding simple module is equal to the dual canonical basis element together with its dual PBW expansion. We further derive explicit dual Levendorskii--Soibelman formulas for all pairs of positive roots, which give a presentation of the unipotent quantum coordinate ring of classical type by dual root vectors.
\end{abstract}

\maketitle
\setcounter{tocdepth}{2}
\tableofcontents

\noindent

\section{Introduction}\label{sec:introduction}

The unipotent quantum coordinate ring $\mathcal{A}_q(\mathfrak{n})$ of a finite-dimensional simple Lie algebra $\mathfrak{g}$ has two distinguished bases: the dual canonical basis and the dual PBW basis ~\cite{Lu93}. There is a recursive algorithm by Leclerc ~\cite[Section 5.5]{Le} for expanding the dual canonical basis elements with respect to a dual PBW basis. But it is difficult in general to obtain uniform or closed formulas for these expansions.

Under the categorification of $\mathcal{A}_q(\mathfrak{n})$ by the quiver Hecke algebra $R$~\cite{KhLa09,KhLa11,Rou}, the dual PBW basis elements are the classes of finite dimensional $R$-modules $\ov\Delta(\lambda)$, which are defined by ordered convolution products of cuspidal modules associated to a Kostant partition $\lambda$~\cite{KlRa1,McN}. These modules, called proper standard, have self-dual simple heads $L(\lambda)$, and furthermore the set of classes $[L(\lambda)]$ is the dual canonical basis when $\mathfrak{g}$ is simply-laced and the base ring of $R$ is a field of characteristic zero ~\cite{Rou12,VV11}.

We assume that $\mathfrak{g}$ is of classical type with the convex order $\prec$ on the set of positive roots $\Phi^+$ as in \cite{Le}, and the base ring of $R$ is a field of arbitrary characteristic. Let $\lambda=(\beta,\gamma)$ be a length-two Kostant partition with $\beta\succ\gamma$. In this case, $\ov\Delta(\lambda)$ is the convolution product $L(\beta) \circ L(\gamma)$, and let $\pi : \ov\Delta(\lambda) \rightarrow L(\lambda)$ be the canonical projection. 

In this paper, we explicitly construct a resolution of $K := \text{ker}(\pi)$ in terms of proper standard modules, where in some cases of type $B$, an extension of a proper standard and a simple module may appear. More precisely, we have the following (Theorems \ref{thm:main-1 type A}, \ref{thm:main-1 type B}, \ref{thm:main-1 type C} and \ref{thm:main-1 type D}).
\begin{thm}
\label{thm:introduction-resolutions}
Let $\g$ be of type $A_n$, $B_n$, $C_n$, or $D_n$. For any $\lambda=(\beta,\gamma)$ with $\beta\succ\gamma$, there is an exact sequence
\begin{equation}\label{eq : main result}
    0\longrightarrow K_2
\longrightarrow K_1
\longrightarrow \ov\Delta(\lambda)
\longrightarrow L(\lambda)
\longrightarrow 0,
\end{equation}
such that 
\begin{itemize}
    \item[(1)] nonzero $K_2$ is a grading shift of some simple $\ov\Delta(\mu)$,
    \item[(2)] nonzero $K_1$ is a grading shift of some $\ov\Delta(\mu)$ except in the cases in Theorem \ref{thm:main-1 type B}(5), (6),
    \item[(3)] nonzero $K_1$ in Theorem \ref{thm:main-1 type B}(5), (6) is a direct sum of a grading shift of some $\ov\Delta(\mu)$ and an indecomposable module given by an extension of grading shifts of a proper standard module and a simple module,
\end{itemize}
where $\mu\preccurlyeq\lambda$ and $\mu\ne\lambda$. The maps in \eqref{eq : main result} are morphisms in the category of finite dimensional graded $R$-modules. The degrees of grading shifts, the Kostant partitions $\mu$ and the maps in \eqref{eq : main result} are described explicitly.
\end{thm}

It is shown in~\cite[Theorem 4.7]{BKM} that $K$ is a grading shift of $L(\beta+\gamma)$ when $\mathfrak{g}$ is of any finite type and $\lambda$ is a minimal pair. In case of type $A$, it is shown in~\cite[Proposition 4.3]{KKK18} that a nonzero $K$ is a grading shift of a proper standard module. In cases of type $B$ and $C$, a recent work about $R$-matrix invariants for quiver Hecke algebras of finite type ~\cite{KO24} recovers our resolutions of $K$ when it is simple. In the other finite types, $K$ is not necessarily a proper standard module, and its structure is not known in general.

Let us briefly explain the proof of Theorem~\ref{thm:introduction-resolutions}. We first classify $(\beta,\gamma)$ for $\mathfrak{g}$ of arbitrary rank into the families parametrized by certain length-two Kostant partitions of type $A_3$, $B_4$, $C_4$, and $D_4$ called \emph{fundamental representatives}. Under the canonical embeddings into higher rank and the Weyl group action, these representatives recover all pairs $(\beta,\gamma)$ with $\beta\succ\gamma$. We then construct a resolution of $K$ associated to each fundamental representative satisfying the conditions in Theorem~\ref{thm:introduction-resolutions}, called the \emph{fundamental exact sequence}, and finally we apply a sequence of reflection functors to them to generate a required resolution of $K$ in general. 

A reflection functor is a categorification of Lusztig's braid symmetry. It was first introduced in ~\cite{Kato} when $\mathfrak{g}$ is of finite simply-laced type, and constructed in ~\cite{KKOP24,KKOP25,Mu} when $\mathfrak{g}$ is an arbitrary symmetrizable Kac-Moody algebra. Since the reflection functor is a monoidal equivalence between certain subcategories of $R$-modules and hence it preserves the properties for the resolution in Theorem \ref{thm:introduction-resolutions}, it allows us to obtain a resolution of $K$ for arbitrary $(\beta,\gamma)$.

For example, we have a fundamental representative $(\beta,\gamma)=(23,1)$ in type $D_4$, (case~(d7) in Section~\ref{subsec:fundamental-D} using the Lyndon-word notation). A direct calculation of graded characters using the quantum shuffle product gives $[K]=q[\ov\Delta(2,13)]-q^2[L(132)]$. The negative coefficient suggests realizing this expression as the Euler characteristic of a resolution of $K$ by proper standard modules. Indeed, we construct a surjection $q\ov\Delta(2,13)\twoheadrightarrow K$ with kernel $q^2L(132)$ which gives a fundamental exact sequence in this case. Composing this with the short exact sequence $0 \longrightarrow K \longrightarrow \ov\Delta(23,1) \longrightarrow L(23,1) \longrightarrow 0$, we obtain a resolution of $L(23,1)$ by proper standard modules
\[ 0 \longrightarrow q^2L(132) \longrightarrow q\ov\Delta(2,13) \longrightarrow \ov\Delta(23,1) \longrightarrow L(23,1) \longrightarrow 0 \]
(see \eqref{eq:D-23-1}). Now we apply the sequence of reflection functors according to \textup{(D14)} of Table~\ref{tab:reflection-D}, and obtain a resolution \eqref{eq : main result} corresponding to Theorem~\ref{thm:main-1 type D}(4).

Let $r_\lambda^*$ and $b_\lambda^*$ denote the dual PBW and dual canonical basis elements corresponding to $\lambda$, respectively. The resolution \eqref{eq : main result} also yields the following dual PBW expansion of $[L(\lambda)]$
\[
[L(\lambda)]=r_\lambda^*
+\sum_{\substack{\mu\preccurlyeq\lambda\\\mu\ne\lambda}}
a_{\lambda,\mu}(q)r_\mu^*,
\qquad a_{\lambda,\mu}(q)\in q\Z[q],
\]
with all coefficients determined explicitly due to Theorem~\ref{thm:introduction-resolutions} (see Theorem~\ref{thm:length-two-dual-PBW}). Then from the self-duality and triangularity of the dual canonical basis with respect to the dual PBW basis, we obtained the following:

\begin{cor}
\label{cor:introduction-dual-canonical}
Under the above hypotheses, we have $[L(\lambda)]=b_\lambda^*$.
\end{cor}

Since $L(\lambda)$ is self-dual, we obtain an exact sequence associated to the $q$-commutator of $r^{*}_{\beta}$ and $r^{*}_{\gamma}$ by splicing \eqref{eq : main result} and its dual at $L(\lambda)$. Using this, we obtain a closed formula for the dual Levendorskii--Soibelman relation for $r^{*}_{\beta}$ and $r^{*}_{\gamma}$ (see also ~\cite{JKU23,JKU24} for quantum superalgebras). In particular, this gives a presentation of $\mathcal{A}_q(\mathfrak{n})$ in terms of dual root vectors.

The paper is organized as follows. In Section~\ref{sec:quantum-groups}, we recall some necessary materials on quantum group. In Section~\ref{sec:quiver-hecke}, we review quiver Hecke algebras, cuspidal and proper standard modules, and reflection functors. In Section~\ref{sec:lyndon-reflections}, we give formulas for the reflection functors on cuspidal modules, whose proofs are given in Appendix~\ref{app:reflection-formulas}. In Section~\ref{sec:5}, we construct the fundamental exact sequences. In Section~\ref{sec:resolutions}, we prove Theorem~\ref{thm:introduction-resolutions} and Corollary~\ref{cor:introduction-dual-canonical}. In Section~\ref{sec:dual-ls}, we derive explicit dual LS formulas from the categorical dual LS sequences obtained here.

\medskip
\noindent\textit{Acknowledgment.} We thank Jae-Hoon Kwon for his contributions to the early stages of this work and for his careful reading of the manuscript. His detailed comments helped us clarify several proofs and improve the organization of the paper. We also thank Euiyong Park for pointing out the reference~\cite{KO24}.

\section{Quantum groups and dual PBW bases}\label{sec:quantum-groups}

\subsection{Quantum groups}	\label{subsec:quantum-groups}
Let $\Z_+$ denote the set of non-negative integers. For an indeterminate $z$, put $[m]_z=(z^m-z^{-m})/(z-z^{-1})$ for $m\in\Z_+$. Set $[m]_z!=\prod_{r=1}^m[r]_z$, with $[0]_z!=1$.

Let $\g$ be a complex finite-dimensional simple Lie algebra with Cartan matrix $A=(a_{ij})_{i,j\in I}$, weight lattice $P$, and dual weight lattice $P^\vee=\operatorname{Hom}_{\Z}(P,\Z)$. We write $\langle\,\cdot\,,\,\cdot\,\rangle:P^\vee\times P\to\Z$ for the natural pairing. Let $\Pi=\{\alpha_i\mid i\in I\}\subset P$ and $\Pi^\vee=\{h_i\mid i\in I\}\subset P^\vee$ be the sets of simple roots and simple coroots, respectively, so that $\langle h_i,\alpha_j\rangle=a_{ij}$ for $i,j\in I$. Put $Q=\bigoplus_{i\in I}\Z\alpha_i$ and $Q_+=\bigoplus_{i\in I}\Z_+\alpha_i$, and denote the sets of roots and positive roots by $\Phi$ and $\Phi^+$. For $\alpha=\sum_{i\in I}m_i\alpha_i\in Q_+$, set $\operatorname{ht}(\alpha)=\sum_{i\in I}m_i$.

Choose positive integers $(d_i)_{i\in I}$ with $\gcd\{d_i\mid i\in I\}=1$ such that $(d_i a_{ij})_{i,j\in I}$ is symmetric, and fix the symmetric bilinear form $(\,\cdot\,|\,\cdot\,)$ on $Q$ given by $(\alpha_i|\alpha_j)=d_i a_{ij}$. Put $q_i=q^{d_i}$ for $i\in I$ and, more generally, $q_\alpha=q^{(\alpha|\alpha)/2}$ for $\alpha\in\Phi^+$.

Following \cite{BKM}, let $\mathbf f$ be the half quantum group associated with $\g$, namely the $\Q(q)$-algebra generated by $\theta_i$ $(i\in I)$ subject to the quantum Serre relations
\[
    \sum_{r+s=1-a_{ij}}
    (-1)^r\theta_i^{(r)}\theta_j\theta_i^{(s)}=0
    \qquad (i\ne j),
\]
where $\theta_i^{(m)}=\theta_i^m/[m]_i!$ and $[m]_i!=[m]_{q_i}!$. The algebra $\mathbf f$ is $Q_+$-graded by $\deg\theta_i=\alpha_i$. Lusztig's bilinear form is the unique non-degenerate symmetric form $(\,\cdot\,,\,\cdot\,):\mathbf f\times\mathbf f\to\Q(q)$ compatible with the twisted coproduct and satisfying $(1,1)=1$ and $(\theta_i,\theta_j)=\delta_{ij}/(1-q_i^2)$.

Let ${\bf A}=\Z[q,q^{-1}]$, and let $\mathbf f_{\bf A}$ be the ${\bf A}$-subalgebra generated by all divided powers $\theta_i^{(m)}$. Its dual ${\bf A}$-form
\[
    \mathbf f_{\bf A}^{*}
    =\{\,x\in\mathbf f\mid (y,x)\in{\bf A}
      \text{ for all }y\in\mathbf f_{\bf A}\,\}
\]
is again an ${\bf A}$-subalgebra of $\mathbf f$. The bar involution on $\mathbf f_{\bf A}$ is defined by $\overline q=q^{-1}$ and $\overline{\theta_i}=\theta_i$ $(i\in I)$. The dual bar involution $\overline{\,\cdot\,}^{\,*}$ on $\mathbf f_{\bf A}^{*}$ is characterized by
\[
    \bigl(y,\overline{x}^{\,*}\bigr)
    =\overline{(\overline y,x)}
    \qquad (y\in\mathbf f_{\bf A},\ x\in\mathbf f_{\bf A}^{*}).
\]

When comparing $\mathbf f$ with Lusztig's quantum group \cite{Lu93}, we follow \cite{BKM} and use the parameter $v=q^{-1}$, so that $v_i=v^{d_i}=q_i^{-1}$. We identify $\mathbf f$ with $U_v^+(\mathfrak g)$ via $\theta_i\mapsto E_i$, and write $x^+$ for the image of $x\in\mathbf f$. One may also identify $\mathbf f$ with $U_v^-(\mathfrak g)$ by the standard anti-isomorphism interchanging $E_i$ and $F_i$, which reverses products. Throughout this paper we use the positive convention to keep the order of the formulas compatible with convolution for quiver Hecke algebras and with \cite{BKM}.

\subsection{PBW and dual PBW bases}	\label{subsec:pbw-bases}

We recall Lusztig's braid operators, which are categorified by reflection functors on suitable subcategories. In $U_v(\mathfrak g)$, put $K_i=v_i^{h_i}=q_i^{-h_i}$ and $T_i=T''_{i,1}$ for $i\in I$, following the convention of \cite{BKM}. These automorphisms satisfy $T_i(K_j)=K_jK_i^{-a_{ij}}$, $T_i(E_i)=-F_iK_i$, and $T_i(F_i)=-K_i^{-1}E_i$. For $j\ne i$,
\[
\begin{aligned}
T_i(E_j)&=\sum_{r+s=-a_{ij}}(-q_i)^r E_i^{(s)}E_jE_i^{(r)},\\
T_i(F_j)&=\sum_{r+s=-a_{ij}}(-q_i^{-1})^r F_i^{(r)}F_jF_i^{(s)}.
\end{aligned}
\]
Here $E_i^{(m)}=E_i^m/[m]_i!$ and $F_i^{(m)}=F_i^m/[m]_i!$. The operators $T_i$ satisfy the braid relations.

Fix a reduced expression $w_0=s_{i_1}\cdots s_{i_N}$ of the longest element, and write $\bi=(i_1,\ldots,i_N)$. Put $\beta_k=s_{i_1}\cdots s_{i_{k-1}}(\alpha_{i_k})$ for $1\le k\le N$, so that $\beta_1\prec\cdots\prec\beta_N$ is the corresponding convex order on $\Phi^+$. The PBW root vector $r_{\beta_k}\in\mathbf f$ is defined by
\[
    r_{\beta_k}^+
    =T_{i_1}\cdots T_{i_{k-1}}(E_{i_k})
    \in U_v^+(\mathfrak g).
\]
For $m\in\Z_+$, set $r_{\beta_k}^{(m)}=r_{\beta_k}^m/[m]_{\beta_k}!$, where $[m]_{\beta_k}!=[m]_{q_{\beta_k}}!$.

For example, in type $A_2$ with $w_0=s_1s_2s_1$, the convex order is $\alpha_1\prec\alpha_1+\alpha_2\prec\alpha_2$, and $r_{\alpha_1+\alpha_2}=\theta_1\theta_2-q\theta_2\theta_1$.

For $\mathbf c=(c_1,\ldots,c_N)\in\Z_+^N$, define the \emph{PBW monomial}
\[
    r_{\bi}(\mathbf c)
    =r_{\beta_N}^{(c_N)}r_{\beta_{N-1}}^{(c_{N-1})}
     \cdots r_{\beta_1}^{(c_1)}.
\]
These monomials form an ${\bf A}$-basis of $\mathbf f_{\bf A}$. For $\beta\in\Phi^+$, set $r_\beta^*=(1-q_\beta^2)r_\beta$, the \emph{dual root vector}, and put $d(\mathbf c)=\frac14\sum_{k=1}^N(\beta_k|\beta_k)c_k(c_k-1)$. The dual PBW monomials are
\[
    r_{\bi}^*(\mathbf c)
    =q^{d(\mathbf c)}(r_{\beta_N}^*)^{c_N}
     (r_{\beta_{N-1}}^*)^{c_{N-1}}\cdots(r_{\beta_1}^*)^{c_1}.
\]
They form the ${\bf A}$-basis of $\mathbf f_{\bf A}^*$ dual to $\{\,r_{\bi}(\mathbf c)\mid\mathbf c\in\Z_+^N\,\}$ with respect to Lusztig's bilinear form.

\subsection{Quantum shuffle algebras}\label{subsec:quantum-shuffle}

Let $\langle I\rangle$ be the free monoid on $I$, whose elements we call words. For $\bj=j_1\cdots j_m$, set $|\bj|=\alpha_{j_1}+\cdots+\alpha_{j_m}\in Q_+$. Let $\mathcal F$ be the free $\Q(q)$-module with basis $\langle I\rangle$. For a word $\bi=i_1\cdots i_d$ of length $d$ and a permutation $w\in\mathfrak S_d$, we let $w(\bi)=i_{w^{-1}(1)}\cdots i_{w^{-1}(d)}$. For words $\bi=i_1\cdots i_m$ and $\bj=j_1\cdots j_n$, write their concatenation as $\bi\bj=k_1\cdots k_{m+n}$. The quantum shuffle product is
\[
\begin{aligned}
    \bi\circ\bj
    &=\sum_w q^{d(w;\bi,\bj)}\,w(\bi\bj),\\
    d(w;\bi,\bj)
    &=-\sum_{\substack{1\le a\le m<b\le m+n\\w(a)>w(b)}}
      (\alpha_{k_a}|\alpha_{k_b}),
\end{aligned}
\]
where $w$ ranges over the minimal shuffle permutations in $\mathfrak S_{m+n}$ satisfying $w(1)<\cdots<w(m)$ and $w(m+1)<\cdots<w(m+n)$.

For a word $\bi=i_1\cdots i_m$, put $\theta_{\bi}=\theta_{i_1}\cdots\theta_{i_m}$. There is an injective algebra homomorphism $\operatorname{Ch}:\mathbf f_{\bf A}^{*}\to{\bf A}\langle I\rangle$ given by
\[
    \operatorname{Ch}(x)
    =\sum_{\bi\in\langle I\rangle}(\theta_{\bi},x)\,\bi.
\]
This realization is compatible with the character map for quiver Hecke algebras under the categorification isomorphism introduced in Section~\ref{subsec:klr-categorification}.

\subsection{Dual canonical bases}\label{subsec:dual-canonical-bases}

For the fixed reduced expression $\bi$, write $\mathbf B^{\mathrm{up}}=\{\,b_{\bi}^*(\mathbf c)\mid \mathbf c\in\Z_+^N\,\}$ for Lusztig's dual canonical basis of $\mathbf f_{\bf A}^{*}$.

For $\mathbf c,\mathbf c'\in\Z_+^N$ satisfying $\sum_{k=1}^N c_k\beta_k=\sum_{k=1}^N c'_k\beta_k$, we use the partial order of~\cite[Section~2.4]{BKM}, expressed in terms of Lusztig data: $\mathbf c'\preccurlyeq\mathbf c$ if and only if $\mathbf c'\le_{\rm lex}\mathbf c$ and $\mathbf c'\le_{\rm rev}\mathbf c$. Here $\le_{\rm lex}$ and $\le_{\rm rev}$ are the lexicographic orders obtained by reading the coordinates from left to right and from right to left, respectively, using the usual order on $\Z_+$ in both cases. We write $\mathbf c'\precneqq\mathbf c$ if $\mathbf c'\preccurlyeq\mathbf c$ and $\mathbf c'\ne\mathbf c$.

We recall the following triangular characterization of the dual canonical basis~\cite{Ki,Lu93}; see also~\cite[(4.11)]{BKM}.

\begin{prop}
\label{prop:dual-canonical-triangularity}
For each $\mathbf c\in\Z_+^N$, there exists a unique element $b_{\bi}^*(\mathbf c)\in\mathbf f_{\bf A}^{*}$ such that $\overline{b_{\bi}^*(\mathbf c)}^{\,*}=b_{\bi}^*(\mathbf c)$ and
\[
    b_{\bi}^*(\mathbf c)
    =r_{\bi}^*(\mathbf c)
     +\sum_{\mathbf c'\precneqq\,\mathbf c}
      a_{\mathbf c'}(q)r_{\bi}^*(\mathbf c'),
    \qquad a_{\mathbf c'}(q)\in q\Z[q].
\]
These elements form the dual canonical basis of $\mathbf f_{\bf A}^{*}$.
\end{prop}

\section{Quiver Hecke algebras}\label{sec:quiver-hecke}

\subsection{Quiver Hecke algebras and categorification}\label{subsec:klr-categorification}

Let $\Bbbk$ be a field. We use the quiver Hecke parameters of Kleshchev--Ram~\cite[(3.2)]{KlRa1} associated with the natural order $1<\cdots<n$:
\[
Q_{ij}(u,v)=
\begin{cases}
0,&i=j,\\
1,&a_{ij}=0,\\
u^{-a_{ij}}-v^{-a_{ji}},&a_{ij}<0,\ i<j,\\
v^{-a_{ji}}-u^{-a_{ij}},&a_{ij}<0,\ i>j.
\end{cases}
\]
For $m\geq0$, the quiver Hecke algebra $R_m$ is the $\Bbbk$-algebra generated by $e(\nu)$ ($\nu\in I^m$), $x_1,\ldots,x_m$, and $\tau_1,\ldots,\tau_{m-1}$, subject to
\[
\begin{aligned}
&\sum_{\nu\in I^m}e(\nu)=1,\qquad
  e(\nu)e(\nu')=\delta_{\nu,\nu'}e(\nu),\\
&x_rx_s=x_sx_r,\qquad x_re(\nu)=e(\nu)x_r,\\
&\tau_ke(\nu)=e(s_k\nu)\tau_k,\qquad
  \tau_k^2e(\nu)=Q_{\nu_k,\nu_{k+1}}(x_k,x_{k+1})e(\nu),\\
&\tau_k\tau_l=\tau_l\tau_k\qquad (|k-l|>1),
\end{aligned}
\]
and the dot-sliding relation
\[
(\tau_kx_l-x_{s_k(l)}\tau_k)e(\nu)
=\begin{cases}
-e(\nu),&l=k,\ \nu_k=\nu_{k+1},\\
e(\nu),&l=k+1,\ \nu_k=\nu_{k+1},\\
0,&\text{otherwise}.
\end{cases}
\]
The braid correction vanishes unless $\nu_k=\nu_{k+2}\ne\nu_{k+1}$, in which case
\[
\begin{aligned}
&(\tau_{k+1}\tau_k\tau_{k+1}-\tau_k\tau_{k+1}\tau_k)e(\nu)\\[-2pt]
&\qquad=\frac{Q_{\nu_k,\nu_{k+1}}(x_k,x_{k+1})-
Q_{\nu_k,\nu_{k+1}}(x_{k+2},x_{k+1})}{x_k-x_{k+2}}e(\nu).
\end{aligned}
\]
Here $s_k$ interchanges positions $k$ and $k+1$. We set $R_0=\Bbbk$. The grading is given by $\deg e(\nu)=0$, $\deg(x_re(\nu))=(\alpha_{\nu_r}\mid\alpha_{\nu_r})$, and $\deg(\tau_ke(\nu))=-(\alpha_{\nu_k}\mid\alpha_{\nu_{k+1}})$.

For $\alpha\in Q_+$ of height $m$, set $I^\alpha=\{\nu\in I^m\mid|\nu|=\alpha\}$, $e(\alpha)=\sum_{\nu\in I^\alpha}e(\nu)$, and $R(\alpha)=R_me(\alpha)$. Thus $R_m=\bigoplus_{\operatorname{ht}(\alpha)=m}R(\alpha)$. For $\alpha,\beta\in Q_+$, concatenation defines $R(\alpha)\otimes R(\beta)\hookrightarrow R(\alpha+\beta)$, with associated idempotent $e(\alpha,\beta)=\sum_{|\nu|=\alpha,\,|\nu'|=\beta}e(\nu,\nu')$ where $e(\nu,\nu')$ denotes the idempotent corresponding to the concatenation of $\nu$ and $\nu'$. The convolution product and restriction functor are
\[
M\circ N=R(\alpha+\beta)e(\alpha,\beta)
\otimes_{R(\alpha)\otimes R(\beta)}(M\otimes N),
\qquad
\operatorname{Res}_{\alpha,\beta}X=e(\alpha,\beta)X,
\]
for $M\in R(\alpha)$-gmod, $N\in R(\beta)$-gmod, and $X\in R(\alpha+\beta)$-gmod.

Let $R(\alpha)$-gmod denote the category of finite-dimensional graded $R(\alpha)$-modules and put $R$-gmod$=\bigoplus_{\alpha\in Q_+}R(\alpha)$-gmod. The grading shift is $(qM)_d=M_{d-1}$, and we write $[M]$ for the class of $M$ in the Grothendieck group. Write $\operatorname{qdim}_{\Bbbk}V=\sum_d(\dim_{\Bbbk}V_d)q^d$ for the graded dimension of a graded vector space $V$. The graded character is $\operatorname{ch}_qM=\sum_{\nu\in I^\alpha} \operatorname{qdim}_{\Bbbk}(e(\nu)M)\,\nu\in{\bf A}\langle I\rangle$. Following~\cite[Section~2.3]{BKM}, we call $e(\nu)M$ the \emph{$\nu$-word space} of $M$. We say that $\nu$ \emph{occurs} in $M$ if $e(\nu)M\ne0$. In particular, the coefficient of $\nu$ in $\operatorname{ch}_qM$ is its graded word-space dimension. The character map is compatible with convolution and the quantum shuffle product of Section~\ref{subsec:quantum-shuffle}.

Let $\psi$ be the anti-involution of $R_m$ fixing $e(\nu)$, $x_r$, and $\tau_k$. The graded duality $D^*(M)=\HOM_{\Bbbk}(M,\Bbbk)^\psi$ is exact and contravariant, with
\begin{equation}\label{eq:graded-duality}
D^*(q^aM)\simeq q^{-a}D^*(M),\qquad
D^*(M\circ N)\simeq q^{(\alpha\mid\beta)}D^*(N)\circ D^*(M).
\end{equation}

\begin{thm}[Khovanov--Lauda~\cite{KhLa09,KhLa11}, Rouquier~\cite{Rou}]
\label{thm:KLR-categorification}
There is an ${\bf A}$-algebra isomorphism $\gamma^*:K(R\text{-gmod})\xrightarrow{\sim}\mathbf f_{\bf A}^*$ intertwining $D^*$ with the dual bar involution and satisfying $\operatorname{ch}_qM=\operatorname{Ch}(\gamma^*([M]))$ for every $M\in R$-gmod.
\end{thm}
Henceforth we identify $K(R\text{-gmod})$ with $\mathbf f_{\bf A}^*$ and use $[M]$ for the image of a module under $\gamma^*$.

\subsection{Cuspidal and proper standard modules}\label{subsec:cuspidal-standards}

Fix the convex order $\beta_1\prec\cdots\prec\beta_N$ on $\Phi^+$. For $\alpha\in Q_+$ let ${\rm KP}(\alpha)$ be the set of Kostant partitions $\bgamma=(\gamma_1,\ldots,\gamma_r)$ of $\alpha$ with $\gamma_1\succeq\cdots\succeq\gamma_r$, and put ${\rm KP}=\bigsqcup_{\alpha\in Q_+}{\rm KP}(\alpha)$. The Lusztig datum ${\bf c}(\bgamma)=(c_1,\ldots,c_N)$ records the multiplicity of each $\beta_k$. For $\bdelta,\bgamma\in{\rm KP}(\alpha)$, we write $\bdelta\preccurlyeq\bgamma$ if ${\bf c}(\bdelta)\preccurlyeq{\bf c}(\bgamma)$ in the order defined in Section~\ref{subsec:dual-canonical-bases}, and $\bdelta\precneqq\bgamma$ if additionally $\bdelta\ne\bgamma$.

\begin{thm}[{\cite[Theorem 3.1]{McN}}]
\label{thm:classification of simples}
For each positive root $\beta$, there is a unique simple cuspidal $R(\beta)$-module $L(\beta)$ with $[L(\beta)]=r_\beta^*$. For $\bgamma\in{\rm KP}(\alpha)$, the \emph{proper standard module}
\[
\ov\Delta(\bgamma)
=q^{d({\bf c}(\bgamma))}
L(\gamma_1)\circ\cdots\circ L(\gamma_r)
\]
has a simple head $L(\bgamma)$. These heads give all self-dual simple $R(\alpha)$-modules, up to isomorphism. Moreover, $[\ov\Delta(\bgamma)]=r_{\bi}^*({\bf c}(\bgamma))$, and $L(\bdelta)$ can occur in $\ov\Delta(\bgamma)$ only if $\bdelta\preccurlyeq\bgamma$, with multiplicity one when $\bdelta=\bgamma$.
\end{thm}

The \emph{proper costandard module} is $\ov\nabla(\bgamma)=D^*(\ov\Delta(\bgamma))$; its socle is $L(\bgamma)$. For $m\ge1$, the module $L(\beta^m)=q_\beta^{m(m-1)/2}L(\beta)^{\circ m}$ is simple. We shall also use the cuspidal self-extension calculation $\EXT_{R(\beta)}^1(L(\beta),L(\beta))\cong q_\beta^{-2}\Bbbk$ and $\EXT_{R(\beta)}^k(L(\beta),L(\beta))=0$ for $k\ge2$; see~\cite[Section~4]{McN} and \cite[Theorem~3.1]{BKM}. Here $\EXT$ denotes graded extension groups.

\subsection{Minimal pairs and fundamental maps}
\label{subsec:minimal-pairs}

A pair $(\beta,\gamma)$ of positive roots is a \emph{minimal pair} for $\alpha\in\Phi^+$ if $\alpha=\beta+\gamma$, $\beta\succ\alpha\succ\gamma$, and there are no roots $\delta,\epsilon$ with $\alpha=\delta+\epsilon$ and $\beta\succ\delta\succ\alpha\succ\epsilon\succ\gamma$.

\begin{thm}[{\cite[Theorem~4.7]{BKM}}]
\label{thm:minimal-pairs}
Let $(\beta,\gamma)$ be a minimal pair for $\alpha\in\Phi^+$, and put $p_{\beta,\gamma}=\max\{p\in\Z\mid\beta-p\gamma\in\Phi\}$. Then there are short exact sequences
\begin{equation}\label{eq:minimal-pair-sequences}
\begin{aligned}
0&\longrightarrow q^{p_{\beta,\gamma}-(\beta\mid\gamma)}L(\alpha)
\longrightarrow L(\beta)\circ L(\gamma)
\longrightarrow L(\beta,\gamma)\longrightarrow0,\\
0&\longrightarrow q^{-(\beta\mid\gamma)}L(\beta,\gamma)
\longrightarrow L(\gamma)\circ L(\beta)
\longrightarrow q^{-p_{\beta,\gamma}}L(\alpha)\longrightarrow0.
\end{aligned}
\end{equation}
\end{thm}
We call the injection and surjection involving $L(\alpha)$ in these sequences the \emph{fundamental maps} of $(\beta,\gamma)$.

\subsection{Reflection functors}
\label{subsec:reflection-functors}

Reflection functors for quiver Hecke algebras were constructed geometrically by Kato~\cite{Kato} in finite ADE type and extended to symmetric Kac--Moody type in~\cite{KatoMon}. For arbitrary symmetrizable types, reflection functors were constructed by Kashiwara--Kim--Oh--Park~\cite{KKOP25} and Murata~\cite{Mu}. We fix reflection functors satisfying the properties recalled below. Our arguments use only these properties and do not depend on a particular construction.

For $i\in I$ and $M\in R(\alpha)$-gmod, put $E_iM=e(\alpha_i,\alpha-\alpha_i)M$ and $E_i^*M=e(\alpha-\alpha_i,\alpha_i)M$, understood to be zero when $\alpha-\alpha_i\notin Q_+$. Consider the monoidal full subcategories
\[
{}_iR\text{-gmod}=\{M\mid E_iM=0\},\qquad
R_i\text{-gmod}=\{M\mid E_i^*M=0\}.
\]

\begin{thm}[{\cite{KKOP25,Mu}}]
\label{thm:KKOP-reflection-functors}
For each $i\in I$, there are mutually quasi-inverse exact graded monoidal equivalences
\[
S_i:{}_iR\text{-gmod}\xrightarrow{\sim}R_i\text{-gmod},
\qquad
S_i':R_i\text{-gmod}\xrightarrow{\sim}{}_iR\text{-gmod}.
\]
Under the isomorphism of Theorem~\ref{thm:KLR-categorification}, these functors induce Lusztig's braid operators: $[S_i(M)]=T_i([M])$ and $[S_i'(N)]=T_i^{-1}([N])$ for objects in their respective domains.
\end{thm}

We use these exact monoidal equivalences to transport the fundamental exact sequences of Section~\ref{sec:5}.

\section{Lyndon words and reflection functors}\label{sec:lyndon-reflections}

\subsection{Lyndon words}
\label{subsec:lyndon-words}

We recall the Lyndon words used in the construction of cuspidal modules for finite type quiver Hecke algebras, following \cite[Section 8]{KlRa1}. From now on, unless otherwise stated, we assume that \(\g\) is of classical type \(X_n\), where \(X=A,B,C,D\), and we set \(I=\{1,\ldots,n\}\) with the natural order \(1<2<\cdots<n\). We number the vertices of the Dynkin diagrams as follows.

\begin{center}
\begin{tikzpicture}[scale=.9, every node/.style={inner sep=1pt}]
\node at (0,0) {$A_n:$};
\node[circle,draw,minimum size=2mm] (a1) at (1.1,0) {};
\node[circle,draw,minimum size=2mm] (a2) at (2.1,0) {};
\node[circle,draw,minimum size=2mm] (a3) at (3.1,0) {};
\node at (4.1,0) {$\cdots$};
\node[circle,draw,minimum size=2mm] (a4) at (5.1,0) {};
\node[circle,draw,minimum size=2mm] (a5) at (6.1,0) {};
\draw (a1)--(a2)--(a3);
\draw (a4)--(a5);
\node at (1.1,-.35) {\scriptsize \(1\)};
\node at (2.1,-.35) {\scriptsize \(2\)};
\node at (3.1,-.35) {\scriptsize \(3\)};
\node at (5.1,-.35) {\scriptsize \(n-1\)};
\node at (6.1,-.35) {\scriptsize \(n\)};
\end{tikzpicture}

\medskip

\begin{tikzpicture}[scale=.9, every node/.style={inner sep=1pt}]
\node at (0,0) {$B_n:$};
\node[circle,draw,minimum size=2mm,outer sep=0pt] (b1) at (1.1,0) {};
\node[circle,draw,minimum size=2mm,outer sep=0pt] (b2) at (2.4,0) {};
\node[circle,draw,minimum size=2mm] (b3) at (3.4,0) {};
\node at (4.4,0) {$\cdots$};
\node[circle,draw,minimum size=2mm] (b4) at (5.4,0) {};
\node[circle,draw,minimum size=2mm] (b5) at (6.4,0) {};
\draw (b1.20) -- (b2.160)
      (b1.340) -- (b2.200);
\path (b1.center) -- coordinate[midway] (bmid) (b2.center);
\draw[line join=round] ([xshift=.7mm,yshift=1mm]bmid)
  -- ([xshift=-.7mm]bmid)
  -- ([xshift=.7mm,yshift=-1mm]bmid);
\draw (b2)--(b3);
\draw (b4)--(b5);
\node at (1.1,-.35) {\scriptsize \(1\)};
\node at (2.4,-.35) {\scriptsize \(2\)};
\node at (3.4,-.35) {\scriptsize \(3\)};
\node at (5.4,-.35) {\scriptsize \(n-1\)};
\node at (6.4,-.35) {\scriptsize \(n\)};
\end{tikzpicture}

\medskip

\begin{tikzpicture}[scale=.9, every node/.style={inner sep=1pt}]
\node at (0,0) {$C_n:$};
\node[circle,draw,minimum size=2mm,outer sep=0pt] (c1) at (1.1,0) {};
\node[circle,draw,minimum size=2mm,outer sep=0pt] (c2) at (2.4,0) {};
\node[circle,draw,minimum size=2mm] (c3) at (3.4,0) {};
\node at (4.4,0) {$\cdots$};
\node[circle,draw,minimum size=2mm] (c4) at (5.4,0) {};
\node[circle,draw,minimum size=2mm] (c5) at (6.4,0) {};
\draw (c1.20) -- (c2.160)
      (c1.340) -- (c2.200);
\path (c1.center) -- coordinate[midway] (cmid) (c2.center);
\draw[line join=round] ([xshift=-.7mm,yshift=1mm]cmid)
  -- ([xshift=.7mm]cmid)
  -- ([xshift=-.7mm,yshift=-1mm]cmid);
\draw (c2)--(c3);
\draw (c4)--(c5);
\node at (1.1,-.35) {\scriptsize \(1\)};
\node at (2.4,-.35) {\scriptsize \(2\)};
\node at (3.4,-.35) {\scriptsize \(3\)};
\node at (5.4,-.35) {\scriptsize \(n-1\)};
\node at (6.4,-.35) {\scriptsize \(n\)};
\end{tikzpicture}

\medskip

\begin{tikzpicture}[scale=.9, every node/.style={inner sep=1pt}]
\node at (0,0) {$D_n:$};
\node[circle,draw,minimum size=2mm] (d1) at (1.2,.75) {};
\node[circle,draw,minimum size=2mm] (d2) at (1.2,-.75) {};
\node[circle,draw,minimum size=2mm] (d3) at (2.4,0) {};
\node[circle,draw,minimum size=2mm] (d4) at (3.4,0) {};
\node at (4.4,0) {$\cdots$};
\node[circle,draw,minimum size=2mm] (d5) at (5.4,0) {};
\node[circle,draw,minimum size=2mm] (d6) at (6.4,0) {};
\draw (d1)--(d3)--(d2);
\draw (d3)--(d4);
\draw (d5)--(d6);
\node at (1.2,1.10) {\scriptsize \(1\)};
\node at (1.2,-1.10) {\scriptsize \(2\)};
\node at (2.4,-.35) {\scriptsize \(3\)};
\node at (3.4,-.35) {\scriptsize \(4\)};
\node at (5.4,-.35) {\scriptsize \(n-1\)};
\node at (6.4,-.35) {\scriptsize \(n\)};
\end{tikzpicture}
\end{center}

For $X=B,C,D$, the roots $\alpha_2,\ldots,\alpha_n$ generate a subsystem of type $A_{n-1}$.

Recall from Section~\ref{subsec:quantum-shuffle} that $\langle I\rangle$ is the free monoid on $I$. We order its words lexicographically with respect to $1<\cdots<n$. In particular, $u<uv$ for every word $u$ and every nonempty word $v$.

A nonempty word \(\bi=i_1\cdots i_d\) is called a {\em Lyndon word} if $\bi < i_s i_{s+1}\cdots i_d \; \text{for all } 2\le s\le d.$ A word $\bi$ is called \emph{good} if it is the largest word occurring with nonzero coefficient in $\operatorname{Ch}(x)$ for some nonzero $x\in\mathbf f_{\bf A}^*$; see~\cite[Section~5.3]{KlRa1}. We denote by \(\mathcal{GL}(X_n)\) the following set of good Lyndon words:
\begin{equation}
\label{eq:good-lyndon-words}
\begin{split}
\mathcal{GL}(A_n)
={}&
\{\,i\,(i+1)\cdots j\mid 1\le i\le j\le n\,\},\\
\mathcal{GL}(B_n)
={}&
\{\,i\,(i+1)\cdots j\mid 1\le i\le j\le n\,\}\\
&\cup
\{\,12\cdots j\,12\cdots k\mid 1\le j<k\le n\,\},\\
\mathcal{GL}(C_n)
={}&
\{\,i\,(i+1)\cdots j\mid 1\le i\le j\le n\,\}\\
&\cup
\{\,12\cdots k\,23\cdots j \mid 2\le j\le k\le n\,\},\\
\mathcal{GL}(D_n)
={}&
\{\,1\,\}
\cup
\{\,134\cdots i\mid 3\le i\le n\,\}\\
&\cup
\{\,i\,(i+1)\cdots j \mid 2\le i\le j\le n\,\}\\
&\cup
\{\,134 \cdots k\,23\cdots j\mid 2\le j<k\le n\,\}.
\end{split}
\end{equation}

The weight map $w\mapsto |w|$ is a bijection from $\mathcal{GL}(X_n)$ to $\Phi^+$~\cite[Lemma~5.7]{KlRa1}. We use this bijection to identify each positive root $\beta$ with its good Lyndon word $\ell(\beta)$. We order $\Phi^+$ by setting $\beta\prec\gamma$ if and only if $\ell(\beta)<\ell(\gamma)$ in the lexicographic order. This order is convex~\cite[Proposition~26]{Le}.

For $\lambda=(\gamma_1,\ldots,\gamma_r)\in{\rm KP}$, the largest word in $\operatorname{ch}_qL(\lambda)$ is $\ell(\gamma_1)\cdots\ell(\gamma_r)$, called its \emph{dominant word}; see~\cite[Theorem~7.2(ii)]{KlRa1}.

In each classical type, the reduced expression of $w_0$ given below induces the order $\prec$. Parentheses indicate the blocks of each expression; in type $D_n$, the expression depends on the parity of $n$.
\begin{equation}
\label{eq:lyndon-reduced-expressions}
w_0=
\begin{cases}
\begin{aligned}
& (s_1s_2\cdots s_n)
(s_1s_2\cdots s_{n-1})
\cdots
(s_1s_2)s_1,
\end{aligned}
& \text{for type \(A_n\)},\\[2.5ex]

\begin{aligned}
& (s_1s_2\cdots s_n)
(s_1s_2\cdots s_{n-1})
\cdots
(s_1s_2)s_1 \\
&\quad\cdot
(s_ns_{n-1}\cdots s_2)
(s_ns_{n-1}\cdots s_3)
\cdots
(s_ns_{n-1})s_n,
\end{aligned}
& \text{for type \(B_n\)},\\[4ex]

\begin{aligned}
& s_1(s_2s_1)(s_3s_2s_1)\cdots
(s_ns_{n-1}\cdots s_1)\\
&\quad\cdot
(s_ns_{n-1}\cdots s_2)
(s_ns_{n-1}\cdots s_3)
\cdots
(s_ns_{n-1})s_n,
\end{aligned}
& \text{for type \(C_n\)},\\[4ex]

\begin{aligned}
& s_1(s_3s_2)(s_4s_3s_1)(s_5s_4s_3s_2)
(s_6s_5s_4s_3s_1)\cdots \\
&\quad\cdot
(s_ns_{n-1}\cdots s_3s_1)
(s_ns_{n-1}\cdots s_3s_2)\\
&\quad\cdot (s_ns_{n-1}\cdots s_3)
\cdots
(s_ns_{n-1})s_n,
\end{aligned}
& \text{for type \(D_n\), \(n\) even},\\[4ex]

\begin{aligned}
& s_1(s_3s_2)(s_4s_3s_1)(s_5s_4s_3s_2)
(s_6s_5s_4s_3s_1)\cdots \\
&\quad\cdot
(s_ns_{n-1}\cdots s_3s_2)
(s_ns_{n-1}\cdots s_3s_1)\\
&\quad\cdot (s_ns_{n-1}\cdots s_3)
\cdots
(s_ns_{n-1})s_n,
\end{aligned}
& \text{for type \(D_n\), \(n\) odd}.
\end{cases}
\end{equation}

We denote the corresponding reduced word by $\bi_{X_n}$.

\subsection{Reflection functors on cuspidal modules}
\label{subsec:cuspidal-modules-reflection}

We describe how reflection functors act on the cuspidal modules of Kleshchev--Ram~\cite[Section~8]{KlRa1} for the convex order fixed in Section~\ref{subsec:lyndon-words}. In Section~\ref{subsec: exact resolution}, we use these formulas to construct a resolution of $L(\beta,\gamma)$ for each pair of positive roots $\beta\succ\gamma$. We do this by applying reflection functors to the exact sequence constructed in Section~\ref{sec:5} for the corresponding fundamental representative. For each expression $S_kL(\beta)$ below, no word of $L(\beta)$ begins with $k$. Thus $E_kL(\beta)=0$, so the functor is defined. Since $S_k'$ is quasi-inverse to $S_k$, each formula $S_kL(\beta)\simeq L(\gamma)$ below also gives $S_k'L(\gamma)\simeq L(\beta)$. We use these inverse formulas in Sections~\ref{sec:5} and~\ref{sec:resolutions}.

\subsubsection{Type A}\label{subsubsec:cuspidal-reflection-A}

For $1\le i\le j\le n$, write $L([i,j]):=L(i(i+1)\cdots j)=L(\alpha_i+\cdots+\alpha_j)$. This is a one-dimensional $R(\alpha_i+\cdots+\alpha_j)$-module $\Bbbk u_{i\cdots j}$, with $\deg(u_{i\cdots j})=0$, $x_ku_{i\cdots j}=\tau_lu_{i\cdots j}=0$, and $e(\nu)u_{i\cdots j}=\delta_{\nu,(i,i+1,\ldots,j)}u_{i\cdots j}$.

\begin{lem}
\label{lem:type-A-reflection-cuspidal}
The following reflection formulas hold in type $A_n$.
\begin{itemize}
\item[(1)] For $1 \leq i < j \leq n$, $S_jL([i,j])\simeq L([i,j-1])$.
\item[(2)] For $2 \leq i \leq j \leq n$, $S_{i-1}L([i,j])\simeq L([i-1,j])$.
\item[(3)] For $1 \leq i \leq j\leq n$, $S_kL([i,j])\simeq L([i,j])\quad (k \neq i-1,i,j,j+1)$.
\end{itemize}
\end{lem}

\begin{proof}[Proof of~(1)]
Since $S_j$ preserves simplicity and induces $T_j$ on the Grothendieck group, it suffices to show that $T_j(r_{[i,j]}^*)=r_{[i,j-1]}^*$. In type $A$ we have $r_\beta^*=(1-q^2)r_\beta$, so this is equivalent to $T_j(r_{[i,j]}^+)=r_{[i,j-1]}^+$.

Using the braid relations together with $T_aT_{a+1}(E_a)=E_{a+1}$ and $T_a(E_b)=E_b$ for $|a-b|>1$, we obtain
\begin{align*}
T_j(r_{[i,j]}^+)
&=
T_j(T_1\cdots T_n)(T_1\cdots T_{n-1})\cdots
(T_1\cdots T_{n-i+2})(T_1\cdots T_{j-i})(E_{j-i+1})\\
&=
(T_1\cdots T_n)T_{j-1}(T_1\cdots T_{n-1})\cdots
(T_1\cdots T_{n-i+2})(T_1\cdots T_{j-i})(E_{j-i+1})\\
&=\cdots\\
&=
(T_1\cdots T_n)(T_1\cdots T_{n-1})\cdots
(T_1\cdots T_{n-i+2})
T_{j-i+1}(T_1\cdots T_{j-i})(E_{j-i+1})\\
&=
(T_1\cdots T_n)(T_1\cdots T_{n-1})\cdots
(T_1\cdots T_{n-i+2})(T_1\cdots T_{j-i-1})(E_{j-i})\\
&=
r_{[i,j-1]}^+.
\end{align*}
Hence $T_j(r_{[i,j]}^*)=r_{[i,j-1]}^*$, and therefore $S_jL([i,j])\simeq L([i,j-1])$.
\end{proof}

Parts~(2) and~(3) of Lemma~\ref{lem:type-A-reflection-cuspidal} and the reflection formulas in types $B$, $C$, and $D$ follow by the same method; see Appendix~\ref{app:reflection-formulas} for the calculations.

\subsubsection{Type B}
We label the cuspidal modules as follows:
\[
\begin{aligned}
L((0,j))
  &:= L(12\cdots j) = L\bigl(\alpha_1+\alpha_2+\cdots+\alpha_j\bigr),
  && 1\le j\le n,\\
L([i,j])
  &:= L(i(i+1)\cdots j) = L\bigl(\alpha_i+\alpha_{i+1}+\cdots+\alpha_j\bigr),
  && 2\le i\le j\le n,\\
L((i,j))
  &:= L(12\cdots i12\cdots j) = L\bigl(
      2\alpha_1+\cdots+2\alpha_i
      +\alpha_{i+1}+\cdots+\alpha_j
    \bigr),
  && 1\le i<j\le n.
\end{aligned}
\]
We index the positive roots involving $\alpha_1$ uniformly by pairs $(i,j)$ with $0\le i<j\le n$. The index $(0,j)$ corresponds to the single segment $12\cdots j$, whereas $(i,j)$ corresponds to the concatenation $12\cdots i\,12\cdots j$. Equivalently, $\ell((i,j))=12\cdots i\,12\cdots j$, where the first segment is understood to be empty when $i=0$. We use double parentheses in $L((i,j))$ to distinguish the root labeling from that of Kostant partitions.

We use the following two properties of the type $B_n$ cuspidal modules constructed by Kleshchev--Ram~\cite[Section~8]{KlRa1}:
\begin{itemize}
\item[$\bullet$] For $1\le i<j\le n$, put $\nu=12\cdots i\,12\cdots j$. The word space $e(\nu)L((i,j))$ is two-dimensional. We fix a homogeneous basis $\{u_\nu^{+1},u_\nu^{-1}\}$ with $\deg u_\nu^{+1}=1$ and $\deg u_\nu^{-1}=-1$.

\item[$\bullet$] When $i=1$, the vectors $u_{112\cdots j}^{+1}$ and $u_{112\cdots j}^{-1}$ form a basis of the whole module $L((1,j))=L(112\cdots j)$ for $2\le j\le n$.
\end{itemize}
\begin{lem}
\label{lem:type-B-reflection-cuspidal}
The following reflection formulas hold in type $B_n$.
\begin{itemize}
\item[(1)] For $2\le i\le n$, $S_iL((0,i))\simeq L((0,i-1))$.
\item[(2)] For $2\le j\le n$, $S_1L([2,j])\simeq L((1,j))$.
\item[(3)] For $1\le i\le n$, $S_kL((0,i))\simeq L((0,i)) \quad (k\neq 1,i,i+1)$.
\item[(4)] For $2\le i<j\le n$, $S_jL([i,j])\simeq L([i,j-1])$.
\item[(5)] For $3\le i\le j\le n$, $S_{i-1}L([i,j])\simeq L([i-1,j])$.
\item[(6)] For $2\le i\le j\le n$, $S_kL([i,j])\simeq L([i,j]) \quad (k\neq i-1,i,j,j+1)$.
\item[(7)] For $2\le i<j\le n$, $S_iL((i,j))\simeq L((i-1,j))$.
\item[(8)] For $1\le i<j-1\le n-1$, $S_jL((i,j))\simeq L((i,j-1))$.
\item[(9)] For $1\le i<j\le n$, $S_kL((i,j))\simeq L((i,j)) \quad (k\neq1,i,i+1,j,j+1)$.
\end{itemize}
\end{lem}

\subsubsection{Type C}
We label the cuspidal modules as follows:
\[
\begin{aligned}
L((i,j))
&:=L(12\cdots i\,23\cdots j)\\
&=L\bigl(
\alpha_1+\alpha_2+\cdots+\alpha_i
+\alpha_2+\alpha_3+\cdots+\alpha_j
\bigr),
&&1\le j\le i\le n,\\
L([i,j])
&:=L(i(i+1)\cdots j)
=L\bigl(\alpha_i+\alpha_{i+1}+\cdots+\alpha_j\bigr),
&&2\le i\le j\le n.
\end{aligned}
\]

When $j=1$, the segment $23\cdots j$ is empty and the second sum in the definition of $L((i,j))$ is zero. The root corresponding to $(i,j)$ is long if $i=j$ and short if $i>j$.

We use the following properties of the type $C_n$ cuspidal modules constructed by Kleshchev--Ram~\cite[Section~8.6]{KlRa1}:
\begin{itemize}
\item[$\bullet$] The modules $L((i,1))=L(12\cdots i)$ for $1\le i\le n$ and $L([i,j])=L(i(i+1)\cdots j)$ for $2\le i\le j\le n$ are one-dimensional and concentrated in degree $0$. We choose basis elements $u_{12\cdots i}$ and $u_{i(i+1)\cdots j}$, respectively.

\item[$\bullet$] For $2\le j\le i\le n$, put $\nu=12\cdots i\,23\cdots j$. If $j<i$, the word space $e(\nu)L((i,j))$ is one-dimensional; we fix a basis element $u_\nu$ of degree $0$. If $j=i$, the word space $e(\nu)L((i,i))$ is two-dimensional; we fix a homogeneous basis $\{u_\nu^{+1},u_\nu^{-1}\}$ with $\deg u_\nu^{+1}=1$ and $\deg u_\nu^{-1}=-1$.
\end{itemize}

\begin{lem}
\label{lem:type-C-reflection-cuspidal}
The following reflection formulas hold in type $C_n$.
\begin{itemize}
\item[(1)] For $3\le i\le n$, $S_iL((i,1))\simeq L((i-1,1))$.
\item[(2)] For $2 \le j \le n$, $S_1L([2,j])\simeq L((j,1))$.
\item[(3)] For $1\le i\le n$, $S_kL((i,1))\simeq L((i,1)) \quad (k\neq 1,2,i,i+1)$.
\item[(4)] For $2\le i<j\le n$, $S_jL([i,j])\simeq L([i,j-1])$.
\item[(5)] For $ 3 \leq i \leq j \leq n$, $S_{i-1}L([i,j])\simeq L([i-1,j])$.
\item[(6)] For $2\le i\le j\le n$, $S_kL([i,j])\simeq L([i,j]) \quad (k\neq i-1,i,j,j+1)$.
\item[(7)] For $2 \le i \le n$, $S_iL((i,i))\simeq L((i-1,i-1))$.
\item[(8)] For $2\le j<i\le n$, $S_jL((i,j))\simeq L((i,j-1))$.
\item[(9)] For $2\le j<i-1\le n-1$, $S_iL((i,j))\simeq L((i-1,j))$.
\item[(10)] For $2\le j\le i\le n$, $S_kL((i,j))\simeq L((i,j)) \quad (k\neq 1,i,i+1,j,j+1)$.
\end{itemize}
\end{lem}

\subsubsection{Type D}
We label the cuspidal modules as follows:
\[
\begin{aligned}
L((2,1))
  &:=L(1)=L(\alpha_1),\\
L((i,1))
  &:=L(134\cdots i)
    =L\bigl(\alpha_1+\textstyle\sum_{k=3}^i\alpha_k\bigr),
  &&3\le i\le n,\\
L((i,j))
  &:=L(134\cdots i\,23\cdots j)
    =L\bigl(\alpha_1+\textstyle\sum_{k=3}^i\alpha_k
                     +\sum_{k=2}^j\alpha_k\bigr),
  &&2\le j<i\le n,\\
L([i,j])
  &:=L(i(i+1)\cdots j)
    =L\bigl(\textstyle\sum_{k=i}^j\alpha_k\bigr),
  &&2\le i\le j\le n.
\end{aligned}
\]

The type $D_n$ cuspidal modules above are homogeneous by the explicit construction in~\cite[Section~8]{KlRa1}. Every irreducible homogeneous module has one-dimensional nonzero word spaces \cite{KlRa2}, so each occurring word determines a 	basis element up to scalar. In particular, we fix the vector corresponding to the good Lyndon word and denote it by $u_{\bi}$, where $\bi$ is that word. Thus, for example, we write $u_{134\cdots i\,23\cdots j}\in L((i,j))$, $u_{134\cdots i}\in L((i,1))$, and $u_{i(i+1)\cdots j}\in L([i,j])$.

\begin{lem}
\label{lem:type-D-reflection-cuspidal}
The following reflection formulas hold in type $D_n$.
\begin{itemize}
\item[(1)] For $1\le j<i-1\le n-1$, $S_iL((i,j))\simeq L((i-1,j))$.
\item[(2)] For $2\le j<i\le n$, $S_jL((i,j))\simeq L((i,j-1))$.
\item[(3)] For $1\le j<i\le n$, $S_kL((i,j))\simeq L((i,j)) \quad (k \neq 1,j,j+1,i,i+1 )$.
\item[(4)] For $2\le i<j\le n$, $S_jL([i,j])\simeq L([i,j-1])$.
\item[(5)] For $2< i\le j\le n$, $S_{i-1}L([i,j])\simeq L([i-1,j])$.
\item[(6)] For $2\le i\le j\le n$, $S_kL([i,j])\simeq L([i,j]) \quad (k\neq 1,i-1,i,j,j+1)$.
\end{itemize}
\end{lem}

\section{Fundamental exact sequences}
\label{sec:5}

We choose a finite set of length-two Kostant partitions in types $A_3$, $B_4$, $C_4$, and $D_4$ as \emph{fundamental representatives}. For each representative $\lambda$, we give a \emph{fundamental exact sequence} resolving the kernel of the canonical quotient $\ov\Delta(\lambda)\twoheadrightarrow L(\lambda)$. In Section~\ref{sec:resolutions}, we obtain each pair $(\beta,\gamma)$ with $\beta\succ\gamma$ in arbitrary rank from one of these representatives by a sequence of simple reflections. We apply the corresponding reflection functors to the fundamental exact sequences to obtain the resolutions of Theorem~\ref{thm:introduction-resolutions}, from which we compute the dual PBW expansions of the dual canonical basis elements indexed by these pairs.

We call a Kostant partition $\bgamma\in{\rm KP}(\alpha)$ \emph{order-minimal} if there is no $\bdelta\in{\rm KP}(\alpha)$ with $\bdelta\preccurlyeq\bgamma$ and $\bdelta\ne\bgamma$. By Theorem~\ref{thm:classification of simples}, $\ov\Delta(\bgamma)\simeq L(\bgamma)$ whenever $\bgamma$ is order-minimal.

We divide the fundamental representatives into three classes: \emph{order-minimal cases}, \emph{minimal-pair cases}, and \emph{remaining cases}. The fundamental exact sequences in the minimal-pair cases are given by Theorem~\ref{thm:minimal-pairs}. Thus we only need to construct the exact sequences for the remaining representatives explicitly. Since $\bar\Delta(\beta^2)=L(\beta^2)$ is already simple, we assume $\beta\succ\gamma$ throughout this section.

In the fundamental exact sequence, the map from a proper standard module to its simple head is the canonical quotient. Any short exact sequence associated to the canonical quotient with non-trivial kernel is non-split, since the middle term has a simple head. When listing possible lower simple composition factors, we suppress grading shifts.

\subsection{Type $A$}	\label{subsec:fundamental-A}

The order-minimal representatives are 
\begin{equation}\label{eq:A-order-minimal}
(3,1),\quad (2,123),\quad (12,1),\quad \text{and } (2,12).
\end{equation}
Their proper standard modules are simple, so no nontrivial resolutions are needed. For the minimal-pair representative $(2,1)$ of the root $12$, Theorem~\ref{thm:minimal-pairs} gives $0\to qL(12)\to L(2)\circ L(1)\to L(2,1)\to0$.

The sole remaining fundamental case is 
\[ (23,12), \]
corresponding to two overlapping segments. We construct the short exact sequence
\begin{equation}\label{eq:A-nonminimal}
0\longrightarrow qL(2)\circ L(123)\xlongrightarrow{f}
L(23)\circ L(12)\xlongrightarrow{g}L(23,12)\longrightarrow 0.
\end{equation}
Here $g$ is the canonical quotient. The map $f$ is obtained by composing the fundamental injection for $(3,12)$ and the fundamental surjection for $(3,2)$, through $L(2)\circ L(3)\circ L(12)$. With the normalizations $u_{123}\mapsto\tau_2\tau_1(u_3\otimes u_{12})$ and $u_2\otimes u_3\mapsto u_{23}$, we have $f(u_2\otimes u_{123}) =\tau_3\tau_2(u_{23}\otimes u_{12})\neq0$, the latter being an element of the induction basis. Since $(2,123)$ is order-minimal, the source is simple, so $f$ is injective. Moreover, $\operatorname{Im}f\subseteq\ker g$, as the source is not isomorphic to the simple head.

By unitriangularity and the Kostant-partition order, the only possible lower simple in $L(23)\circ L(12)$ is $L(2,123)$, up to grading shift. For $\nu=2123$, a shuffle calculation gives $\operatorname{qdim}e(\nu)(L(23)\circ L(12)) =\operatorname{qdim}e(\nu)(qL(2)\circ L(123))=q$. Since $f$ is injective, its image exhausts the $\nu$-word space of $L(23)\circ L(12)$. Thus no lower simple survives in the cokernel of $f$, which must therefore be $L(23,12)$. This proves \eqref{eq:A-nonminimal}.

\subsection{Type $B$}	\label{subsec:fundamental-B}

The order-minimal representatives are
\begin{equation}\label{eq:B-order-minimal}
\begin{gathered}
(112,1),\quad (1123,112),\quad (12,112),\quad (12,1123),\\
(12123,1123),\quad (12123,11234),\quad (2,12),\quad (2,123),\\
(2,12123),\quad (2,1231234),\quad (3,1),\quad (3,1123),\\
(3,11234),\quad (4,112).
\end{gathered}
\end{equation}
Their proper standard modules are simple, so no nontrivial resolutions are needed. The minimal-pair representatives are $(12,1)$, $(2,1)$, and $(3,112)$, corresponding to the roots $112$, $12$, and $1123$, respectively. Their fundamental exact sequences follow from Theorem~\ref{thm:minimal-pairs}.

The remaining fundamental cases fall into two families. The first family consists of
\begin{equation}\label{eq:B-first-family}
\begin{gathered}
(2,1123),\quad (121234,1123),\quad (23,121234),\\
(12123,112),\quad (23,12123),\quad (123,112),\\
(12123,1),\quad (23,12),\quad (2,112),\quad (34,1123).
\end{gathered}
\end{equation}
We label these pairs (b1)--(b10) in the order shown. The second family consists of $(23,112)$, $(234,12123)$, and $(1231234,112)$, labeled (b11), (b12), and (b13), respectively. For the first family, one nonzero term precedes $L(\beta)\circ L(\gamma)$ in the resolution~\eqref{eq:B-short-family}. For the second family, there are two such terms; see, for example,~\eqref{eq:B-23-112}. Moreover, the term immediately preceding $L(\beta)\circ L(\gamma)$ involves a non-split extension module. We construct this module after treating the first family.

\subsubsection{Cases (b1)--(b10)}
\label{subsubsec:B-simple-kernels}

We briefly explain how, for each pair $(\beta,\gamma)$ in~\eqref{eq:B-first-family}, we construct a non-split short exact sequence
\begin{equation}\label{eq:B-short-family}
0\longrightarrow K_{\beta,\gamma}\xlongrightarrow{f_{\beta,\gamma}}
L(\beta)\circ L(\gamma)\longrightarrow L(\beta,\gamma)\longrightarrow 0,
\end{equation}
where the module $K_{\beta,\gamma}$ and the map $f_{\beta,\gamma}$ are specified below.

The source $K_{\beta,\gamma}$ is simple in every case, so a nonzero generator image proves injectivity. The image of $f_{\beta,\gamma}$ lies in the radical since $K_{\beta,\gamma}$ is not isomorphic to the head. In (b1), we construct the map by adjunction; in (b2)--(b10), we use composites of the fundamental maps for minimal pairs in
\ifcsname r@eq:minimal-pair-sequences\endcsname
  \eqref{eq:minimal-pair-sequences}%
\else
  Theorem~\ref{thm:minimal-pairs}%
\fi.
In (b3), we also use the injection obtained by applying $S'_2S'_3S'_4$ to the map $f_{2,1123}$ constructed in (b1). Word-space comparisons and unitriangularity then identify the cokernel. We give the details in (b1) and (b2), and specify the maps and graded word-space dimensions for (b3)--(b10), excluding additional lower simples where necessary.

Recall that $u_{12123}^{\pm1} \in L(12123)$ and $u_{121234}^{\pm1} \in L(121234)$ are the homogeneous vectors of degrees $\pm1$ and words $12123$ and $121234$, respectively.

\textbf{(b1)} $(2,1123)$. Put $K_{2,1123}=q^2L(12123)$. Since $(\alpha_2\mid2\alpha_1+\alpha_2+\alpha_3)=-2$, the induction--coinduction isomorphism and adjunction \cite[Section~2.4]{McN} identify $\HOM(K_{2,1123},L(2)\circ L(1123))$ with $\HOM(\operatorname{Res}_{1123,2}L(12123), L(1123)\boxtimes L(2))$. The restriction is the two-dimensional $11232$-word space of $L(12123)$ and is isomorphic, as an $R(2\alpha_1+\alpha_2+\alpha_3)\otimes R(\alpha_2)$-module, to $L(1123)\boxtimes L(2)$ by its explicit KLR action. The Hom space is therefore one-dimensional. Fix the above isomorphism and let $f_{2,1123}$ be the corresponding map under adjunction. With compatible normalizations,
\[
f_{2,1123}(u_{12123}^{\pm1})
=\tau_1(u_2\otimes u_{1123}^{\pm1})\neq0.
\]
Since $K_{2,1123}$ is simple, this map is injective; its image lies in the radical, since the source simple is not the head. The possible lower simples are $L(12123)$ and $L(123,12)$. The latter is excluded by its dominant word $12312$, which is absent from $L(2)\circ L(1123)$. For $\nu=12123$, the graded word-space dimensions of the middle term and $K_{2,1123}$ are both $q+q^3$. Thus the image exhausts this word space, and unitriangularity identifies the cokernel with $L(2,1123)$, proving \eqref{eq:B-short-family} in this case.

\textbf{(b2)} $(121234,1123)$. Put $K_{121234,1123}=q^2L(12123)\circ L(11234)$ and write $f=f_{121234,1123}$. Let $g$ be the canonical quotient onto $L(121234,1123)$. Using the minimal pairs $(4,1123)$ and $(4,12123)$, define $f$ by the composite through $L(12123)\circ L(4)\circ L(1123)$. Normalize the fundamental injection and surjection by $u_{11234}^{-1}\mapsto\tau_4\tau_3\tau_2\tau_1 (u_4\otimes u_{1123}^{-1})$ and $u_{12123}^{-1}\otimes u_4\mapsto u_{121234}^{-1}$. Then $f(u_{12123}^{-1}\otimes u_{11234}^{-1})= \tau_9\tau_8\tau_7\tau_6(u_{121234}^{-1}\otimes u_{1123}^{-1})\neq0$. The source is simple because $(12123,11234)$ is order-minimal, so $f$ is injective.

By unitriangularity, the only possible lower simple is $L(12123,11234)$. Its dominant word $1212311234$ has coefficient $q^2[2]_q^2$ in the character of the source. It has the same coefficient in $\operatorname{ch}_q(L(121234)\circ L(1123))$: indeed, the explicit cuspidal characters give $\operatorname{ch}_q(L(121234)\circ L(1123))= [2]_q^2\bigl(1\cdot(1234\circ2)\bigr)\circ1123$. The unique shuffle producing $1212311234$ places the first $1$ at position $1$, the single $2$ at position $2$, the letters of $1234$ at positions $3,4,5,10$, and those of $1123$ at positions $6,7,8,9$; its degree is $2$. Thus the image of $f$ exhausts the entire $1212311234$-word space of the middle term. Since $\operatorname{Im}f\simeq q^2L(12123,11234)$ lies in $\ker g$, no further lower composition factor survives in $\ker g/\operatorname{Im}f$. Hence $\operatorname{Im}f=\ker g$, proving \eqref{eq:B-short-family} in this case.

\textbf{(b3)} $(23,121234)$. Put $K_{23,121234}=q^2L(2)\circ L(1231234)$. Applying $S_2'S_3'S_4'$ to the injection constructed in (b1) gives
\[
\iota:q^2L(1231234)\hookrightarrow L(3)\circ L(121234).
\]
By Lemma~\ref{lem:type-B-reflection-cuspidal}, applying $S_4'$ to the injection in (b1) gives $q^2L(121234)\hookrightarrow L(2)\circ L(11234)$. Applying $S_3'$ then gives $q^2L(1231234)\hookrightarrow L(23)\circ L(11234)$, and applying $S_2'$ gives $\iota$. The same lemma verifies the domain conditions at each step, so exact monoidality applies. This constructs $\iota$ although $(3,121234)$ is not a minimal pair. Convolving $\iota$ with $L(2)$ on the left and composing with the fundamental surjection $L(2)\circ L(3)\twoheadrightarrow L(23)$ for $(3,2)$ defines $f_{23,121234}$ through $L(2)\circ L(3)\circ L(121234)$. Normalize it by $f_{23,121234}(u_2\otimes u_{1231234}^{-1}) =\tau_3\tau_2(u_{23}\otimes u_{121234}^{-1})\neq0$. The possible lower simples are $L(2,1231234)$ and $L(2,1234,123)$. The dominant word $21234123$ of the latter is absent from $L(23)\circ L(121234)$. For $\nu=21231234$, the $\nu$-word spaces of the middle term and $K_{23,121234}$ have the same graded dimension $q+q^3$.

\textbf{(b4)} $(12123,112)$. Put $K_{12123,112}=q^2L(12^2)\circ L(1123)$. From the minimal pairs $(3,112)$, $(3,12)$, and $(123,12)$, the map $f_{12123,112}$ is the composite through $qL(12)\circ L(12)\circ L(3)\circ L(112)$ and $qL(12)\circ L(123)\circ L(112)$. In the chosen normalizations it sends $u_{12}\otimes u_{12}\otimes u_{1123}^{-1}$ to $\tau_7\tau_6\tau_5(u_{12123}^{+1}\otimes u_{112}^{-1})\neq0$. The only possible lower simple is $L(12,12,1123)$; for $\nu=12121123$, both graded word-space dimensions equal $1+2q^2+q^4$.

\textbf{(b5)} $(23,12123)$. Put $K_{23,12123}=q^2L(2)\circ L(123^2)$. The map is obtained from the minimal pairs $(3,12)$, $(3,2)$, and $(123,12)$, through $qL(2)\circ L(3)\circ L(12)\circ L(123)$. It sends $u_2\otimes u_{123}\otimes u_{123}$ to $\tau_3\tau_2(u_{23}\otimes u_{12123}^{+1})\neq0$. The only possible lower simple is $L(2,123,123)$, and for $\nu=2123123$ both graded word-space dimensions equal $q+q^3$.

\textbf{(b6)} $(123,112)$. Put $K_{123,112}=q^2L(12)\circ L(1123)$. The map is the composite via $L(12)\circ L(3)\circ L(112)$ from the minimal pairs $(3,112)$ and $(3,12)$, and sends $u_{12}\otimes u_{1123}^{-1}$ to $\tau_5\tau_4\tau_3(u_{123}\otimes u_{112}^{-1})\neq0$. The only possible lower simple is $L(12,1123)$; for $\nu=121123$ both graded word-space dimensions equal $q+q^3$.

\textbf{(b7)} $(12123,1)$. Put $K_{12123,1}=q^2L(12)\circ L(1123)$. The map is obtained from $(123,1)$ and $(123,12)$, via $qL(12)\circ L(123)\circ L(1)$, and sends $u_{12}\otimes u_{1123}^{-1}$ to $\tau_3\tau_4\tau_5(u_{12123}^{+1}\otimes u_1)\neq0$. The only possible lower simple is $L(12,1123)$. Here the dominant word does not give matching dimensions, so we use $\nu=112312$, for which both graded word-space dimensions equal $q+q^3$.

\textbf{(b8)} $(23,12)$. Put $K_{23,12}=q^2L(2)\circ L(123)$. The map from $(3,12)$ and $(3,2)$, via $L(2)\circ L(3)\circ L(12)$, sends $u_2\otimes u_{123}$ to $\tau_3\tau_2(u_{23}\otimes u_{12})\neq0$. The only possible lower simple is $L(2,123)$; for $\nu=2123$ both graded word-space dimensions equal $q^2$.

\textbf{(b9)} $(2,112)$. Put $K_{2,112}=q^2L(12^2)\simeq q^3L(12)\circ L(12)$. Using the minimal pairs $(2,1)$ and $(12,1)$, the map $f_{2,112}$ factors through $qL(2)\circ L(1)\circ L(12)$ and sends $u_{12}\otimes u_{12}$ to $\tau_1(u_2\otimes u_{112}^{+1})\neq0$. The only possible lower simple is $L(12,12)$; for $\nu=1212$ both graded word-space dimensions equal $q+q^3$.

\textbf{(b10)} $(34,1123)$. Put $K_{34,1123}=q^2L(3)\circ L(11234)$. The map from $(4,1123)$ and $(4,3)$, through $L(3)\circ L(4)\circ L(1123)$, sends $u_3\otimes u_{11234}^{-1}$ to $\tau_5\tau_4\tau_3\tau_2(u_{34}\otimes u_{1123}^{-1})\neq0$. The only possible lower simple is $L(3,11234)$; for $\nu=311234$ both graded word-space dimensions equal $q+q^3$.

\subsubsection{Cases (b11)--(b13)}
\label{subsubsec:B-extension-terms}

For each of these three pairs $(\beta,\gamma)$, let $h\colon L(\beta)\circ L(\gamma)\twoheadrightarrow L(\beta,\gamma)$ be the canonical quotient onto the simple head. We describe $\ker h$ as a sum of two submodules and identify their intersection. We first construct the non-split extension from which one of these submodules is obtained.

\begin{lem}\label{lem:B-extension}
There exists, up to isomorphism, a unique $R(2\alpha_1+2\alpha_2+\alpha_3)$-module $\mathcal E_{123,12}$ fitting into a non-split short exact sequence
\begin{equation}\label{eq:B-defining-extension}
0\longrightarrow q^2L(123)\circ L(12)\longrightarrow \mathcal E_{123,12}
\longrightarrow L(123,12)\longrightarrow 0.
\end{equation}
\end{lem}
\begin{proof}
Throughout the proof, $\operatorname{HOM}$ and $\operatorname{EXT}$ are taken over the appropriate quiver Hecke algebras.

The minimal-pair sequence $0\to qL(12123)\to L(123)\circ L(12) \to L(123,12)\to0$ and the explicit cuspidal characters give $\operatorname{ch}_qL(123,12)=12312+12132$. Taking the $(12,123)$-restriction, these words split as $12|312$ and $12|132$. Since $\operatorname{ch}_qL(3,12)=312+132$ and $L(12)\boxtimes L(3,12)$ is simple, we obtain $\operatorname{Res}_{12,123}L(123,12) \simeq L(12)\boxtimes L(3,12)$.

The induction--coinduction isomorphism identifies $L(123)\circ L(12)$ with $\operatorname{Coind}_{12,123}(L(12)\boxtimes L(123))$. Put $E=\operatorname{EXT}^1(L(3,12),L(123))$. Coinduction--restriction adjunction reduces $\operatorname{EXT}^1(L(123,12),q^2L(123)\circ L(12))$ to the tensor-product Ext between $L(12)\boxtimes L(3,12)$ and $L(12)\boxtimes L(123)$, with overall grading shift $q^2$. The K\"unneth formula then identifies this group with $q^2E$: its other degree-one summand vanishes since $\operatorname{HOM}(L(3,12),L(123))=0$, while $\operatorname{HOM}(L(12),L(12))=\Bbbk$.

To compute $E$, consider the minimal-pair sequence
\[
0\longrightarrow q^2L(3,12)\longrightarrow  L(12)\circ L(3)\longrightarrow L(123)\longrightarrow 0.
\]
The cuspidal self-extension formula gives $\operatorname{EXT}^1(L(123),L(123))\simeq q^{-2}\Bbbk$. Since $\operatorname{Res}_{12,3}L(123) \simeq L(12)\boxtimes L(3)$, adjunction and the K\"unneth formula give $\operatorname{EXT}^1(L(12)\circ L(3),L(123)) \simeq q^{-2}\Bbbk\oplus q^{-4}\Bbbk$. Put $V=\operatorname{EXT}^1(q^2L(3,12),L(123))$. Applying $\operatorname{HOM}(-,L(123))$ to the minimal-pair sequence above, and using $\operatorname{HOM}(L(3,12),L(123))=0$ and $\operatorname{EXT}^2(L(123),L(123))=0$, yields
\[
0\longrightarrow q^{-2}\Bbbk
\longrightarrow q^{-2}\Bbbk\oplus q^{-4}\Bbbk
\longrightarrow V\longrightarrow 0.
\]

Since the maps have degree zero, the first map identifies $q^{-2}\Bbbk$ with the summand of the same degree. Hence $V\simeq q^{-4}\Bbbk$ and $E\simeq q^{-2}\Bbbk$.

It follows that $\operatorname{EXT}^1(L(123,12),q^2L(123)\circ L(12)) \simeq\Bbbk$. All nonzero extension classes differ by a scalar and yield isomorphic middle terms. This proves the existence and uniqueness, up to isomorphism, of the required non-split extension.
\end{proof}

For later use, fix a homogeneous basis of $\mathcal E_{123,12}$. Let $\iota:q^2L(123)\circ L(12)\hookrightarrow\mathcal E_{123,12}$ and $\pi:\mathcal E_{123,12}\twoheadrightarrow L(123,12)$ be the maps in~\eqref{eq:B-defining-extension}, and identify the source of $\iota$ with its image. Write $\operatorname{Sh}(3,2)$ for the set of $(3,2)$-shuffles. The vectors $\tau_w(u_{123}\otimes u_{12})$, $w\in\operatorname{Sh}(3,2)$, form a homogeneous basis of this ten-dimensional submodule. Choose homogeneous lifts $\widetilde u_{12312}$ and $\widetilde u_{12132}$ of the degree-zero basis elements $u_{12312}$ and $u_{12132}$ of $L(123,12)$. Together with the ten vectors above, these form a homogeneous basis of $\mathcal E_{123,12}$.

We now give the fundamental exact sequences for (b11)--(b13).

\textbf{(b11)} $(23,112)$. Put $X=L(23)\circ L(112)$. We construct the exact sequence
\begin{equation}\label{eq:B-23-112}
0\longrightarrow q^4L(12123)\xlongrightarrow{f}q^2L(2)\circ L(1123)
\oplus q\mathcal E_{123,12}\xlongrightarrow{g}X
\xlongrightarrow{h}L(23,112)\longrightarrow 0.
\end{equation}
Here $h$ is the canonical quotient. Write $f=(f_1,f_2)^t$. The map $f_1$ is the $q^2$-shift of the injection for $(2,1123)$. We normalize it by $f_1(u_{12123}^{-1})=-\tau_1(u_2\otimes u_{1123}^{-1})$. The map $f_2$ is the composite $q^4L(12123)\hookrightarrow q^3L(123)\circ L(12) \hookrightarrow q\mathcal E_{123,12}$, obtained from the minimal pair $(123,12)$ and Lemma~\ref{lem:B-extension}.

Write $g=(g_1,g_2)$. The map $g_1:q^2L(2)\circ L(1123)\to X$ is the composite through $L(2)\circ L(3)\circ L(112)$ given by the fundamental maps for $(3,112)$ and $(3,2)$. In particular, $g_1(u_2\otimes u_{1123}^{\varepsilon}) =\tau_4\tau_3\tau_2(u_{23}\otimes u_{112}^{\varepsilon})\neq0$ for $\varepsilon=\pm1$.

To construct $g_2$, set $z^\varepsilon=u_{23}\otimes u_{112}^\varepsilon\in X$ ($\varepsilon=\pm1$), and let $\operatorname{Sh}(2,3)$ be the set of $(2,3)$-shuffles. The vectors $\tau_wz^\varepsilon$ for $w\in\operatorname{Sh}(2,3)$ and $\varepsilon=\pm1$ form a homogeneous basis of $X$, so $\dim_{\Bbbk}X=20$. Put $v^-=\tau_1\tau_2z^{-1}$ and $M=Rv^-$. The explicit action on $L(112)$ shows that $x_1v^-$ is a nonzero scalar multiple of $v^+=\tau_1\tau_2z^{+1}$. The following twelve linearly independent homogeneous vectors belong to $M$:
\[
\begin{gathered}
\tau_1\tau_2z^\varepsilon,\quad
\tau_3\tau_1\tau_2z^\varepsilon,\quad
\tau_2\tau_3\tau_1\tau_2z^\varepsilon,\\
\tau_4\tau_2\tau_3\tau_1\tau_2z^\varepsilon,\quad
\tau_4\tau_3\tau_1\tau_2z^\varepsilon,\quad
\tau_3\tau_4\tau_2\tau_3\tau_1\tau_2z^\varepsilon
\qquad(\varepsilon=\pm1).
\end{gathered}
\]
Let $V$ be their span. For each basis element $v$, we record the pair $(d,\nu)$, where $d$ is its degree and $\nu$ is its word, so that $v\in(e(\nu)X)_d$. For the twelve vectors spanning $V$, these pairs are
\[
\begin{gathered}
(1,12312),\ (3,12312),\ (1,12132),\ (3,12132),\ (3,11232),\ (5,11232),\\
(5,11223),\ (7,11223),\ (3,12123),\ (5,12123),\ (1,11223),\ (3,11223),
\end{gathered}
\]
whereas the other eight basis elements of $X$ have pairs
\[
\begin{gathered}
(1,23112),\ (-1,23112),\ (1,21312),\ (-1,21312),\\
(1,21132),\ (-1,21132),\ (1,21123),\ (3,21123).
\end{gathered}
\]
The twelve vectors spanning $V$ are distinct elements of the basis $\{\tau_w z^\varepsilon \mid w\in\operatorname{Sh}(2,3),\
\varepsilon=\pm1\}$ of $X$. They span an $R$-submodule: idempotents and dots preserve words, as do crossings of equal letters, and $V$ contains the entire word space of $X$ for every word occurring in $V$. The only adjacent swaps taking a word of $V$ to a word in its complement are $12312\to21312$, $12132\to21132$, and $12123\to21123$. Each crossing has degree $2$; in all three cases the degrees of the source components, after adding $2$, do not occur in the target word spaces listed above. Thus $V$ is a submodule of $X$. Since $V\subseteq M$ and $v^-\in V$, we obtain $M=V$ and $\dim_{\Bbbk}M=12$.

Put $N=Rv^+\subseteq M$. The fundamental maps for $(23,1)$ and $(12,1)$ yield a map $\phi:q^3L(123)\circ L(12)\to X$, factoring through $qL(23)\circ L(1)\circ L(12)$, with $\phi(u_{123}\otimes u_{12})=v^+$. By the minimal-pair sequence for $(123,12)$, the source of $\phi$ has an essential simple socle $q^4L(12123)$. A generator of this socle is $\tau_4\tau_3(u_{123}\otimes u_{12})$, whose image is the nonzero shuffle basis element $\tau_4\tau_3v^+$. Hence $\phi$ is injective. Since its source is cyclic, $\operatorname{Im}\phi=Rv^+=N$, so $N\simeq q^3L(123)\circ L(12)$ and $\dim_{\Bbbk}N=10$. Comparing the graded characters of $M$ and $N$ using the degrees of their basis elements gives $\operatorname{ch}_q(M/N)=q(12312+12132)$; therefore $M/N\simeq qL(123,12)$. We obtain a short exact sequence $0\to q^3L(123)\circ L(12)\to M\to qL(123,12)\to0$. This sequence is non-split: $v^-$ has degree $1$ and word $12312$, whereas $N$ has no vector of this degree and word. In a splitting, $v^-$ would belong to the complementary summand $qL(123,12)$; but $v^-$ generates all of $M$, a contradiction. By Lemma~\ref{lem:B-extension}, $M\simeq q\mathcal E_{123,12}$. Fix an isomorphism identifying the canonical submodule $q^3L(123)\circ L(12)$ with $N$ via $\phi$ and the lift $\widetilde u_{12312}$ with $v^-$. The inclusion $M\hookrightarrow X$ now defines $g_2:q\mathcal E_{123,12}\hookrightarrow X$.

We verify exactness. The map $f$ is injective since $f_1$ is. On the nonzero vector $u_{12123}^{+1}$, the normalizations give $g_1f_1(u_{12123}^{+1})=-\tau_1\tau_4\tau_3\tau_2z^{+1}$ and $g_2f_2(u_{12123}^{+1})=\tau_4\tau_3\tau_1\tau_2z^{+1}$. Therefore
\[
(gf)(u_{12123}^{+1})
=-\tau_1\tau_4\tau_3\tau_2z^{+1}
+\tau_4\tau_3\tau_1\tau_2z^{+1}=0,
\]
since $\tau_1$ commutes with $\tau_3$ and $\tau_4$. Thus $gf=0$.

Put $A=q^2L(2)\circ L(1123)$. The case $(2,1123)$ shows that $f_1(q^4L(12123))$ is the simple essential socle of $A$. As $g_1f_1=-g_2f_2$ is injective, so is $g_1$. From the shuffle basis of $A$ and the degrees and words listed above for the basis of $M$, the only common homogeneous components are the words $12123$ and $11232$ in degrees $3,5$, and $11223$ in degrees $1,3,5,7$; each is one-dimensional. Thus $\dim(\operatorname{Im}g_1\cap\operatorname{Im}g_2)\le8$. On the other hand, $K=\operatorname{Im}(g_1f_1) =\operatorname{Im}(g_2f_2)$ is contained in the intersection and has dimension $8$, since $\dim L(12123)=8$. Therefore $\operatorname{Im}g_1\cap\operatorname{Im}g_2=K$. Together with $gf=0$ and the injectivity of $g_1,g_2$, this gives $\ker g=\operatorname{Im}f$.

Finally, the word $23112$ occurs in $X$ but in neither summand of the domain of $g$, so $\operatorname{Im}g$ is a proper submodule of $X$ and lies in $\ker h=\operatorname{rad}X$. By unitriangularity, the only possible simple constituents of $\operatorname{rad}X$ are $L(2,1123)$, $L(123,12)$, and $L(12123)$, with dominant words $21123$, $12312$, and $12123$, respectively. Each corresponding word space of $X$ is two-dimensional and is exhausted by $\operatorname{Im}g$: the vectors are $\tau_4\tau_3\tau_2z^{\pm1}$ from $g_1$, $\tau_1\tau_2z^{\pm1}$ from $g_2$, and $\tau_4\tau_3\tau_1\tau_2z^{\pm1}$ from $g_2$, respectively. Thus $\operatorname{rad}X/\operatorname{Im}g$ has no nonzero composition factor, and so $\operatorname{Im}g=\ker h$. This proves exactness of \eqref{eq:B-23-112}.

In (b12) and (b13), we apply the following lemma with $\Lambda=R(\beta+\gamma)$ to prove exactness at $A\oplus B$.

\begin{lem}\label{lem:two-summand-kernel}
Let $K,A,B,X$ be graded modules over a graded $\Bbbk$-algebra $\Lambda$, with $K$ simple and $A$ of composition length two. Let $f=(f_1,f_2)^t:K\to A\oplus B$ and $g=(g_1,g_2):A\oplus B\to X$ be homomorphisms of graded $\Lambda$-modules. Suppose that $f_1,g_1,g_2$ are injective, $f_1(K)=\operatorname{soc}(A)$, $gf=0$, and $g_1(A)\not\subseteq g_2(B)$. Then $\ker g=\operatorname{Im}f$.
\end{lem}
\begin{proof}
Put $J=g_1(A)\cap g_2(B)$. Since $gf=0$, $g_1f_1(K)\subseteq J$. The assumption $g_1(A)\not\subseteq g_2(B)$ makes $J$ a proper submodule of $g_1(A)$, whose socle is the simple module $g_1f_1(K)$. Hence $J=g_1f_1(K)$. If $g_1(a)+g_2(b)=0$, then $g_1(a)=g_1f_1(k)$ for some $k\in K$, so $a=f_1(k)$ and, using $gf=0$ and injectivity of $g_2$, $b=f_2(k)$. Thus $(a,b)=f(k)$.
\end{proof}

\textbf{(b12)} $(234,12123)$. Put $\mathcal E'=S_3'S_4'\mathcal E_{123,12}$. By exact monoidality and Lemma~\ref{lem:type-B-reflection-cuspidal}, applying $S_4'$ and then $S_3'$ to~\eqref{eq:B-defining-extension} gives $0\to q^2L(1234)\circ L(123)\to\mathcal E' \to L(1234,123)\to0$. This sequence remains non-split, since a splitting would induce a splitting of the original extension under the quasi-inverse equivalence. Choose a homogeneous lift $\widetilde u_{1234123}\in\mathcal E'$ of the vector of word $1234123$ in the quotient.

For brevity, put $K=q^4L(2)\circ L(1231234)$, $A=q^2L(23)\circ L(121234)$, $B=qL(2)\circ\mathcal E'$, and $X=L(234)\circ L(12123)$. We construct the exact sequence
\begin{equation}\label{eq:B-234-12123}
0\longrightarrow K\xlongrightarrow{f}A\oplus B\xlongrightarrow{g}X
\xlongrightarrow{h}L(234,12123)\longrightarrow 0,
\end{equation}
where $h$ is the canonical quotient, $f=(f_1,f_2)^t$, and $g=(g_1,g_2)$.

The pair $(2,1231234)$ is order-minimal, so $K$ is simple. Define $f_1:K\to A$ by $f_1=-q^2f_{23,121234}$, using the map constructed in (b3). Thus
\[
f_1(u_2\otimes u_{1231234}^{-1})
=-\tau_3\tau_2(u_{23}\otimes u_{121234}^{-1}).
\]
The map $f_2:K\to B$ is induced by convolving $L(2)$ with the inclusions $q^4L(1231234)\hookrightarrow q^3L(1234)\circ L(123) \hookrightarrow q\mathcal E'$. With the chosen fundamental-map normalization, $f_2(u_2\otimes u_{1231234}^{+1}) =\tau_7\tau_6\tau_5(u_2\otimes u_{1234}\otimes u_{123})$. The map $g_1:A\to X$ is obtained from the minimal pairs $(4,12123)$ and $(4,23)$ through $L(23)\circ L(4)\circ L(12123)$, with $g_1(u_{23}\otimes u_{121234}^{-1}) =\tau_7\tau_6\tau_5\tau_4\tau_3 (u_{234}\otimes u_{12123}^{-1})$.

To construct $g_2$, we first embed $B$ and $X$ into a common module $Y$ and show that the image of $B$ is contained in the image of $X$. Applying $S_3'S_4'$ to the embedding $q\mathcal E_{123,12}\hookrightarrow L(23)\circ L(112)$ constructed in (b11) gives
\[
q\mathcal E'\hookrightarrow L(234)\circ L(1123).
\]
Normalize this embedding by sending $\widetilde u_{1234123}$ to $\tau_1\tau_2\tau_3(u_{234}\otimes u_{1123}^{-1})$. Convolving with $L(2)$ on the left and using $L(2)\circ L(234)\simeq q^{-2}L(234)\circ L(2)$ gives an injection $\widehat g_2:B\hookrightarrow Y$, where $Y=q^{-2}L(234)\circ L(2)\circ L(1123)$. Convolving the injection constructed in (b1) with $L(234)$ on the left and shifting by $q^{-2}$ gives an embedding $X\hookrightarrow Y$. We identify $X$ with its image in $Y$. Put $B_0=q^3L(2)\circ L(1234)\circ L(123)\subset B$. The minimal pairs $(34,12)$, $(34,2)$, and $(123,12)$ give a map $c:B_0\to X$ through $qL(2)\circ L(34)\circ L(12)\circ L(123)$. With compatible normalizations, its value on the cyclic generator $v_0=u_2\otimes u_{1234}\otimes u_{123}$ is
\[
c(v_0)=\tau_3\tau_2\tau_4\tau_3
(u_{234}\otimes u_{12123}^{+1})\ne0.
\]
This basis element of $X$ is obtained from a minimal shuffle and has word $21234123$ and degree $3$. Composing $c$ with the embedding $X\hookrightarrow Y$ therefore gives a nonzero map. The restriction $\widehat g_2|_{B_0}$ is also nonzero, since $\widehat g_2$ is injective. Both maps are determined by $v_0$, and a shuffle calculation gives $\operatorname{qdim}e(21234123)Y=q^{-3}+q^{-1}+q+q^3$. Its degree-$3$ component is one-dimensional, so the two maps agree up to a nonzero scalar. In particular, $\widehat g_2(B_0)\subseteq X$. The quotient $B/B_0\simeq qL(2)\circ L(1234,123)$ is generated by the class of $u_2\otimes\widetilde u_{1234123}$. It remains to check that the image of this lift under $\widehat g_2$ belongs to $X$. The KLR relations give
\[
\begin{aligned}
\widehat g_2(u_2\otimes\widetilde u_{1234123})
&=\tau_2\tau_3\tau_4\tau_2\tau_3
(u_{234}\otimes u_2\otimes u_{1123}^{-1})\\
&=\tau_3\tau_2\tau_4\tau_3
\bigl(u_{234}\otimes
\tau_1(u_2\otimes u_{1123}^{-1})\bigr).
\end{aligned}
\]
Since $\tau_1(u_2\otimes u_{1123}^{-1})=f_{2,1123}(u_{12123}^{-1})$ by \textup{(b1)}, the last vector belongs to the image of $X=L(234)\circ L(12123)$ in $Y$. Together with $\widehat g_2(B_0)\subseteq X$, this proves $\operatorname{Im}\widehat g_2\subseteq X$. Thus $\widehat g_2$ factors as an injection $g_2:B\hookrightarrow X$.

We verify exactness. The injection $f_1$ implies that $f$ is injective. Since $K$ is simple, it suffices to check that $gf$ vanishes on a nonzero vector. Take $v=u_2\otimes u_{1231234}^{+1}$. The chosen maps give
\[
\begin{aligned}
(gf)(v)
={}&-\tau_3\tau_2\tau_7\tau_6\tau_5\tau_4\tau_3
(u_{234}\otimes u_{12123}^{+1})\\
&+\tau_7\tau_6\tau_5\tau_3\tau_2\tau_4\tau_3
(u_{234}\otimes u_{12123}^{+1})=0,
\end{aligned}
\]
by commuting $\tau_2,\tau_3$ past $\tau_5,\tau_6,\tau_7$. The case~(b3) identifies $f_1(K)$ with the simple socle of $A$, which has composition length two. The maps $f_2$ and $g_2$ are injective by construction, so $g_1f_1=-g_2f_2$ is nonzero. Thus $g_1$ is injective as well. Moreover, $e(23121234)A\neq0$ (it contains $u_{23}\otimes u_{121234}^{-1}$), whereas $e(23121234)B=0$: every word of $\mathcal E'$ begins with $1$, and thus every word of $B$ begins with $1$ or $21$. Lemma~\ref{lem:two-summand-kernel} now gives $\ker g=\operatorname{Im}f$.

Finally, the word $23412123$ occurs in $X$ but not in $A\oplus B$, so $\operatorname{Im}g\subseteq\ker h=\operatorname{rad}X$. Unitriangularity leaves only the possible lower simples $L(23,121234)$, $L(2,1234,123)$, and $L(2,1231234)$, with dominant words $23121234$, $21234123$, and $21231234$. For these three words, the word spaces of $X$ have dimension two, equal respectively to the word-space dimensions in $g_1(A)$, $g_2(B)$, and $g_1f_1(K)$. These three word spaces are therefore exhausted by $\operatorname{Im}g$, so no lower simple survives in $\operatorname{rad}X/\operatorname{Im}g$. Thus $\operatorname{Im}g=\ker h$, proving the exactness of \eqref{eq:B-234-12123}.

\textbf{(b13)} $(1231234,112)$. Put $K=q^4L(12123)\circ L(11234)$, $A=q^2L(121234)\circ L(1123)$, $B=q\mathcal E_{123,12}\circ L(11234)$, and $X=L(1231234)\circ L(112)$. The pair $(12123,11234)$ is order-minimal, so $K$ is simple. Fix its cyclic generator $w=u_{12123}^{-1}\otimes u_{11234}^{-1}$. We construct the exact sequence
\begin{equation}\label{eq:B-1231234-112}
0\longrightarrow K\xlongrightarrow{f}A\oplus B\xlongrightarrow{g}X
\xlongrightarrow{h}L(1231234,112)\longrightarrow 0,
\end{equation}
where $h$ is the quotient onto the simple head, $f=(f_1,f_2)^t$, and $g=(g_1,g_2)$.

Set $f_1=-q^2f_{121234,1123}$, using the map constructed in (b2). Thus
\[
f_1(w)=-\tau_9\tau_8\tau_7\tau_6
(u_{121234}^{-1}\otimes u_{1123}^{-1}).
\]
The map $f_2:K\to B$ comes from $q^4L(12123)\hookrightarrow q^3L(123)\circ L(12) \hookrightarrow q\mathcal E_{123,12}$, convolved with $L(11234)$. In the normalization of~(b11), $f_2(w)=\tau_4\tau_3 (\widetilde u_{12312}\otimes u_{11234}^{-1})$. Applying graded duality to the injection $q^2L(1231234)\hookrightarrow L(3)\circ L(121234)$ from \textup{(b3)} gives a surjection
\[
\pi:L(121234)\circ L(3)\twoheadrightarrow L(1231234).
\]
Indeed, $(\alpha_3\mid |121234|)=-2$, so duality introduces the same shift $q^{-2}$ on both sides, which cancels. The map $g_1:A\to X$ is obtained by convolving the fundamental injection $q^2L(1123)\hookrightarrow L(3)\circ L(112)$ for $(3,112)$ with $L(121234)$ on the left, and then applying $\pi\circ\operatorname{id}_{L(112)}$. Normalize it by $g_1(u_{121234}^{-1}\otimes u_{1123}^{-1}) =\tau_9\tau_8\tau_7\tau_6\tau_5\tau_4\tau_3 (u_{1231234}^{-1}\otimes u_{112}^{-1})$.

We construct $g_2$ by the same factorization argument as in (b12). Convolving the embedding $q\mathcal E_{123,12}\hookrightarrow L(23)\circ L(112)$ from (b11) with $L(11234)$ on the right, and using the $q$-commutation isomorphism between $L(112)$ and $L(11234)$, gives an injection $\widehat g_2:B\hookrightarrow Y$, where $Y=q^{-2}L(23)\circ L(11234)\circ L(112)$. Applying $S_3'S_4'$ to the injection in (b1), as in the first two reflection steps of (b3), gives
\[
q^2L(1231234)\hookrightarrow L(23)\circ L(11234).
\]
Convolving with $L(112)$ and shifting by $q^{-2}$ yields an embedding $X\hookrightarrow Y$; more precisely, for $v=u_{1231234}^{-1}\otimes u_{112}^{-1}\in X$, its image is $\tau_1\tau_2(u_{23}\otimes u_{11234}^{-1} \otimes u_{112}^{-1})$. By the cyclic realization of $\mathcal E_{123,12}$ in~(b11), $B$ is generated by $\widetilde u_{12312}\otimes u_{11234}^{-1}$, and
\[
\widehat g_2(\widetilde u_{12312}\otimes u_{11234}^{-1})
=\tau_8\tau_7\tau_6\tau_9\tau_8\tau_7\tau_1\tau_2
(u_{23}\otimes u_{11234}^{-1}\otimes u_{112}^{-1}).
\]
This is obtained by applying the first six crossings to the image of $v$, and hence belongs to $X\subseteq Y$. Therefore $\widehat g_2$ factors as an injection $g_2:B\hookrightarrow X$. Under the above embedding $X\hookrightarrow Y$, the computed generator image gives
\[
g_2(\widetilde u_{12312}\otimes u_{11234}^{-1})
=\tau_8\tau_7\tau_6\tau_9\tau_8\tau_7v.
\]

We verify exactness. The map $f$ is injective because $f_1$ is. It suffices to compute $gf$ on $w$. With the above normalizations, the result is
\[
\begin{aligned}
(gf)(w)={}&-\tau_9\tau_8\tau_7\tau_6\tau_9\tau_8\tau_7
\tau_6\tau_5\tau_4\tau_3\,v
+\tau_8\tau_7\tau_6\tau_9\tau_8\tau_7\tau_4\tau_3\,v=0.
\end{aligned}
\]
To verify the cancellation, denote the first unsigned expression by $H$, and put
\[
P=\tau_8\tau_9\tau_7\tau_8\tau_6\tau_7,
\qquad t=\tau_4\tau_3v.
\]
Commuting distant crossings and applying the ordinary braid relations successively at positions $8$, $7$, and $6$ gives
\[
H=P\tau_6^2\tau_5t=P(x_6-x_7)\tau_5t.
\]
Here $t$ has word $1212334112$, so the quadratic relation uses $Q_{34}(x_6,x_7)=x_6-x_7$. The equal letters in positions $5,6$ give the dot-sliding correction
\[
(x_6-x_7)\tau_5t
=\tau_5(x_5-x_7)t+t=t,
\]
because $(x_5-x_7)t=\tau_4\tau_3(x_3-x_7)v=0$. Indeed, $x_3$ and $x_7$ act on the first cuspidal factor with degree $4$, whereas its $1231234$-word space is concentrated in degrees $\pm1$. Finally, commuting distant crossings gives $P=\tau_8\tau_7\tau_6\tau_9\tau_8\tau_7$. Thus $H=Pt$ is precisely the second unsigned expression, proving $gf=0$. By~(b2), $f_1(K)=\operatorname{soc}(A)$ and $A$ has composition length two. Since $f_2$ and $g_2$ are injective by construction, $g_1f_1=-g_2f_2\neq0$; hence $g_1$ is injective. The word $1212341123$ occurs in $A$ but not in $B$, as follows by inspecting the characters of $\mathcal E_{123,12}$ and $L(11234)$. Thus $g_1(A)\not\subseteq g_2(B)$, and Lemma~\ref{lem:two-summand-kernel} proves $\ker g=\operatorname{Im}f$.

The word $1231234112$ occurs in $X$ but in neither $A$ nor $B$; hence $\operatorname{Im}g\subseteq \operatorname{rad}X=\ker h$. Put $Q=X/\operatorname{Im}g$. By unitriangularity, its only possible lower simples are $L(121234,1123)$, $L(123,12,11234)$, and $L(12123,11234)$. The first two have dominant words $1212341123$ and $1231211234$; each word space in $X$ has graded dimension $1+2q^2+q^4$ and is exhausted by the image of $g_1$, respectively $g_2$, since their sources have the same graded word-space dimensions. Thus neither simple occurs in $Q$.

For the last possible constituent, the explicit cuspidal dimensions give $\dim K=4032$, $\dim A=4200$, $\dim B=6048$, and $\dim X=7200$. Exactness at $A\oplus B$ therefore yields $\dim Q=7200-(4200+6048)+4032=984$. But the order-minimality of $(12123,11234)$ gives $\dim L(12123,11234)=8\cdot2\binom{10}{5}=4032$. This simple cannot occur in $Q$, even up to grading shift. The simple head $L(1231234,112)$ occurs with multiplicity one in the proper standard module $X$. Consequently $Q\simeq L(1231234,112)$, proving $\operatorname{Im}g=\ker h$ and the exactness of \eqref{eq:B-1231234-112}.

To verify Theorem~\ref{thm:introduction-resolutions}(3) in the fundamental cases (b11)--(b13), we show that each extension summand is indecomposable and that its quotient by the specified shifted proper standard submodule is simple. In (b11), $v^-$ generates $q\mathcal E_{123,12}$ and spans its degree-$1$ subspace of word $12312$. Thus every degree-zero endomorphism of $\mathcal E_{123,12}$ is scalar, and the same holds for its reflection $\mathcal E'$. In (b12), every word of $\mathcal E'$ begins with $1$. In (b13), for each word of $\mathcal E_{123,12}$ listed in (b11) and each $1\le r\le 5$, the weight of its last $r$ letters differs from that of the first $r$ letters of $11234$. In both cases, only the identity shuffle survives restriction to the ordered pair of inducing weights. Since $L(2)$ and $L(11234)$ have only scalar endomorphisms, the degree-zero endomorphism algebra of each convolution is $\Bbbk$ by adjunction. Thus all three extension summands are indecomposable.

For the simplicity assertion, the quotient in (b11) is $qL(123,12)$ by Lemma~\ref{lem:B-extension}. In (b12), the quotient of $qL(2)\circ\mathcal E'$ by $q^3L(2)\circ L(1234)\circ L(123)$ is $qL(2)\circ L(1234,123)$. It is a quotient of $q\ov\Delta(2,1234,123)$, whose only possible lower simple, up to grading shift, is $L(2,1231234)$. In \textup{(b12)}, the image of $g_1f_1=-g_2f_2$ contains the entire $21231234$-word space of $L(234)\circ L(12123)$. Since $g_2$ embeds $qL(2)\circ\mathcal E'$ into this module and $f_2$ factors through $q^3L(2)\circ L(1234)\circ L(123)$, the dominant word $21231234$ of $L(2,1231234)$ does not occur in the quotient. In (b13), the quotient of $q\mathcal E_{123,12}\circ L(11234)$ by $q^3L(123)\circ L(12)\circ L(11234)$ is $qL(123,12)\circ L(11234)$. It is a quotient of $q\ov\Delta(123,12,11234)$, whose only possible lower simple, up to grading shift, is $L(12123,11234)$. This simple has dimension $4032$, whereas the quotient has dimension $2\cdot2\binom{10}{5}=1008$. Thus neither lower simple occurs. Since the head of each proper standard module occurs with multiplicity one by Theorem~\ref{thm:classification of simples}, the two quotients are isomorphic to $qL(2,1234,123)$ and $qL(123,12,11234)$, respectively.

\subsection{Type $C$}\label{subsec:fundamental-C}

The order-minimal representatives are
\begin{equation}\label{eq:C-order-minimal}
\begin{gathered}
(12,1),\quad (122,12),\quad (123,12),\quad (123,122),\quad
(1232,123),\quad (1234,1232),\\
(2,122),\quad (2,1232),\quad (2,12323),\quad (2,123423),\\
(3,1),\quad (3,123),\quad (3,1234),\quad (4,12).
\end{gathered}
\end{equation}
The corresponding proper standard modules are simple. The minimal-pair representatives are $(2,1)$, $(2,12)$, $(2,123)$, and $(3,12)$, for the roots $12$, $122$, $1232$, and $123$, respectively. The associated fundamental exact sequences are the ones given in Theorem~\ref{thm:minimal-pairs}.

The remaining fundamental cases fall into two families. The first family consists of
\begin{equation}\label{eq:C-first-family}
\begin{gathered}
(122,1),\quad (1232,1),\quad (1232,12),\quad
(12323,12),\quad (12342,123),\\
(23,122),\quad (23,1232),\quad
(23,12342),\quad (34,123).
\end{gathered}
\end{equation}
We label these pairs (c1)--(c9) in the order shown. The second family consists of $(123423,12)$, $(23,12)$, and $(234,1232)$, labeled (c10), (c11), and (c12), respectively. As in type $B$, we construct a non-split short exact sequence in each of the cases (c1)--(c12):
\begin{equation}\label{eq:C-short-family}
0\longrightarrow K_{\beta,\gamma}\xlongrightarrow{f_{\beta,\gamma}}
L(\beta)\circ L(\gamma)\longrightarrow L(\beta,\gamma)\longrightarrow 0,
\end{equation}
where the module $K_{\beta,\gamma}$ and the map $f_{\beta,\gamma}$ are specified below. For the pairs in~\eqref{eq:C-first-family}, $K_{\beta,\gamma}$ is simple. In (c10)--(c12), $K_{\beta,\gamma}$ has composition length two, and we prove injectivity by showing that $f_{\beta,\gamma}$ is nonzero on its simple socle.

\subsubsection{Cases (c1)--(c9)}
\label{subsubsec:C-simple-kernels}

As in type $B$, we prove injectivity by exhibiting a nonzero image of a generator, and identify the cokernel using word-space comparisons and unitriangularity. We use the fundamental maps for minimal pairs in~\eqref{eq:minimal-pair-sequences}. In (c6), we also use the injection obtained by applying $S'_2S'_3$ to the fundamental injection for $(2,1)$. We give the details in (c1) and specify the maps and graded word-space dimensions for (c2)--(c9). Each stated graded word-space dimension is shared by $K_{\beta,\gamma}$ and $L(\beta)\circ L(\gamma)$; additional possible lower simple composition factors are excluded separately.

\textbf{(c1)} $(122,1)$. Put $K_{122,1}=q^2L(12^2)$. The map $f_{122,1}$ is obtained from the minimal pairs $(2,1)$ and $(2,12)$, via $qL(12)\circ L(2)\circ L(1)$, using $q^2L(12^2)\simeq q^3L(12)\circ L(12)$. Normalize the fundamental maps by $u_{12}\mapsto\tau_1(u_2\otimes u_1)$ and $u_{12}\otimes u_2\mapsto u_{122}^{+1}$. Then $f_{122,1}(u_{12}\otimes u_{12}) =\tau_3(u_{122}^{+1}\otimes u_1)\ne0$, an element of the induction basis. Since the source is simple, $f_{122,1}$ is injective, and its image lies in the radical of the middle term. The only possible lower simple is $L(12,12)$. A shuffle calculation gives
\[
\operatorname{qdim}e(1212)(L(122)\circ L(1))
=\operatorname{qdim}e(1212)(q^2L(12^2))=q+q^3.
\]
Thus the image exhausts this word space, excluding every lower composition factor from the cokernel. This proves \eqref{eq:C-short-family} in this case.

\textbf{(c2)} $(1232,1)$. Put $K_{1232,1}=q^2L(123)\circ L(12)$. The map from $(2,1)$ and $(2,123)$, via $L(123)\circ L(2)\circ L(1)$, sends $u_{123}\otimes u_{12}$ to $\tau_4(u_{1232}\otimes u_1)\ne0$. The only possible lower simple is $L(123,12)$; for $\nu=12312$, both graded word-space dimensions equal $q^2$.

\textbf{(c3)} $(1232,12)$. Put $K_{1232,12}=qL(123)\circ L(122)$. The map from $(2,12)$ and $(2,123)$, via $L(123)\circ L(2)\circ L(12)$, sends $u_{123}\otimes u_{122}^{+1}$ to $\tau_4(u_{1232}\otimes u_{12})\ne0$. The only possible lower simple is $L(123,122)$; for $\nu=123122$, both dimensions equal $1+q^2$.

\textbf{(c4)} $(12323,12)$. Put $K_{12323,12}=q^2L(1232)\circ L(123)$. The map from $(3,12)$ and $(3,1232)$, via $qL(1232)\circ L(3)\circ L(12)$, uses the normalization $u_{1232}\otimes u_3\mapsto u_{12323}^{+1}$ and sends $u_{1232}\otimes u_{123}$ to $\tau_6\tau_5(u_{12323}^{+1}\otimes u_{12})\ne0$. The only possible lower simple is $L(1232,123)$. Its dominant word does not give matching dimensions; instead, $\nu=1231232$ gives $q+q^3$ in both modules.

\textbf{(c5)} $(12342,123)$. Put $K_{12342,123}=qL(1234)\circ L(1232)$. The map from $(2,123)$ and $(2,1234)$, via $L(1234)\circ L(2)\circ L(123)$, sends $u_{1234}\otimes u_{1232}$ to $\tau_7\tau_6\tau_5(u_{12342}\otimes u_{123})\ne0$. The only possible lower simple is $L(1234,1232)$; for $\nu=12341232$, both dimensions equal $q$.

\textbf{(c6)} $(23,122)$. Put $K_{23,122}=q^2L(2)\circ L(1232)$. Apply $S_2'S_3'$ to the fundamental injection $q^2L(12)\hookrightarrow L(2)\circ L(1)$ for $(2,1)$ to obtain
\[
q^2L(1232)\hookrightarrow L(3)\circ L(122).
\]
By Lemma~\ref{lem:type-C-reflection-cuspidal}, applying $S_3'$ to the fundamental injection for $(2,1)$ gives $q^2L(123)\hookrightarrow L(23)\circ L(1)$, and applying $S_2'$ gives the displayed injection. The same lemma verifies the domain conditions at both steps, so exact monoidality applies. This constructs the required injection although $(3,122)$ is not a minimal pair. Convolve it with $L(2)$ on the left and compose with the fundamental surjection for $(3,2)$ through $L(2)\circ L(3)\circ L(122)$. Normalize the reflected injection by $u_{1232}\mapsto\tau_2\tau_1(u_3\otimes u_{122}^{+1})$. Then $u_2\otimes u_{1232}$ maps to $\tau_3\tau_2(u_{23}\otimes u_{122}^{+1})\ne0$. The possible lower simples are $L(2,1232)$ and $L(2,2,123)$. The latter is excluded by its dominant word $22123$, which is absent from the middle term. For $\nu=12322$, both dimensions equal $q+q^3$.

\textbf{(c7)} $(23,1232)$. Put $K_{23,1232}=qL(2)\circ L(12323)$ and $u_{1223}^{+1}=\tau_3u_{1232}$, a degree-one vector of word $1223$. Use the maps for $(3,1232)$ and $(3,2)$ through $L(2)\circ L(3)\circ L(1232)$, with $u_{12323}^{+1}\mapsto\tau_2\tau_1(u_3\otimes u_{1223}^{+1})$. Then $u_2\otimes u_{12323}^{+1}$ maps to $\tau_3\tau_2(u_{23}\otimes u_{1223}^{+1})\ne0$. The only possible lower simple is $L(2,12323)$; the non-dominant word $\nu=123232$ gives dimension $1+q^2$ in both modules.

\textbf{(c8)} $(23,12342)$. Put $K_{23,12342}=qL(2)\circ L(123423)$. The map from $(3,12342)$ and $(3,2)$, via $L(2)\circ L(3)\circ L(12342)$, uses $u_{123423}\mapsto \tau_5\tau_4\tau_3\tau_2\tau_1(u_3\otimes u_{12342})$ and sends $u_2\otimes u_{123423}$ to $\tau_6\tau_5\tau_4\tau_3\tau_2(u_{23}\otimes u_{12342})\ne0$. The only possible lower simple is $L(2,123423)$; for $\nu=2123423$, both dimensions equal $q$.

\textbf{(c9)} $(34,123)$. Put $K_{34,123}=qL(3)\circ L(1234)$. The map from $(4,123)$ and $(4,3)$, via $L(3)\circ L(4)\circ L(123)$, sends $u_3\otimes u_{1234}$ to $\tau_4\tau_3\tau_2(u_{34}\otimes u_{123})\ne0$. The only possible lower simple is $L(3,1234)$; for $\nu=31234$, both dimensions equal $q$.

\subsubsection{Cases (c10)--(c12)}
\label{subsubsec:C-length-two-kernels}

In (c10)--(c12), $K_{\beta,\gamma}$ has composition length two with simple head, so its socle is simple and essential. As in (b11), it therefore suffices to show that $f_{\beta,\gamma}$ is nonzero on this socle. In each case below, we specify the socle embedding and verify this condition, then identify the cokernel by word-space comparison.

\textbf{(c10)} $(123423,12)$. Put $K=K_{123423,12}=qL(12342)\circ L(123)$. The map $f=f_{123423,12}$ is the composite through $L(12342)\circ L(3)\circ L(12)$ from $(3,12)$ and $(3,12342)$, normalized by $u_{123}\mapsto\tau_2\tau_1(u_3\otimes u_{12})$ and $u_{12342}\otimes u_3\mapsto u_{123423}$. Writing $v=u_{123423}\otimes u_{12}$, we have $f(u_{12342}\otimes u_{123})=\tau_7\tau_6v$. By (c5), the socle embedding is
\[
\begin{gathered}
j:q^2L(1234)\circ L(1232)\hookrightarrow K,\\
j(u_{1234}\otimes u_{1232})
=\tau_7\tau_6\tau_5(u_{12342}\otimes u_{123}).
\end{gathered}
\]
Since $\tau_5\tau_6v$ has word $12341232$ and $Q_{23}(x,y)=x-y$, the braid correction on its final subword $232$ gives
\[
\begin{aligned}
f j(u_{1234}\otimes u_{1232})
&=\tau_7\tau_6\tau_7\tau_5\tau_6v\\
&=\tau_6\tau_7\tau_6\tau_5\tau_6v+\tau_5\tau_6v
=\tau_5\tau_6v\ne0.
\end{aligned}
\]
Indeed, $\tau_6\tau_5\tau_6v=\tau_5\tau_6\tau_5v=0$, since the word $123432$ is absent from $L(123423)$. The vector $\tau_5\tau_6v$ is a basis element of $L(123423)\circ L(12)$ corresponding to a minimal shuffle. Thus $f$ is injective. Its image lies in the radical, since the simple head $qL(12342,123)$ of $K$ differs from $L(123423,12)$. The only possible lower simples are $L(1234,1232)$ and $L(12342,123)$. For their dominant words $12341232$ and $12342123$, the dimensions in both $K$ and the middle term are $q^2$ and $q$, respectively. Hence the cokernel is $L(123423,12)$.

\textbf{(c11)} $(23,12)$. Put $K_{23,12}=qL(2)\circ L(123)$. The map $f=f_{23,12}$ comes from $(3,12)$ and $(3,2)$ through $L(2)\circ L(3)\circ L(12)$. The minimal-pair sequence for $(2,123)$ gives the socle embedding $j:q^2L(1232)\hookrightarrow K_{23,12}$. For $v=u_{23}\otimes u_{12}$, the same braid calculation shows that $f j(u_{1232})$ is a nonzero scalar multiple of the basis element $\tau_1\tau_2v$. Thus $f$ is injective. The only possible lower simples are $L(1232)$ and $L(2,123)$. The $1232$- and $2123$-word spaces have graded dimensions $q^2$ and $q$, respectively, in both $K_{23,12}$ and $L(23)\circ L(12)$. The simple head of $K_{23,12}$ is not isomorphic to $L(23,12)$, so $\operatorname{Im}f$ lies in the radical. The word-space comparison therefore identifies the cokernel with $L(23,12)$.

\textbf{(c12)} $(234,1232)$. Put $K_{234,1232}=qL(23)\circ L(12342)$. Applying $S_2'$ to the fundamental injection $qL(1234)\hookrightarrow L(4)\circ L(123)$ for $(4,123)$ gives
\[
qL(12342)\hookrightarrow L(4)\circ L(1232).
\]
By Lemma~\ref{lem:type-C-reflection-cuspidal}, the required domain conditions hold, and $S_2'$ sends $L(1234)$, $L(4)$, and $L(123)$ to $L(12342)$, $L(4)$, and $L(1232)$, respectively. Hence this injection follows from exact monoidality, although $(4,1232)$ is not a minimal pair. Convolving it with $L(23)$ on the left and composing with the fundamental surjection for $(4,23)$ defines $f=f_{234,1232}$ through $L(23)\circ L(4)\circ L(1232)$. Normalize these maps by $u_{12342}\mapsto\tau_3\tau_2\tau_1(u_4\otimes u_{1232})$ and $u_{23}\otimes u_4\mapsto u_{234}$. Then, for $w=u_{234}\otimes u_{1232}$, we have $f(u_{23}\otimes u_{12342})=\tau_5\tau_4\tau_3w$. By (c8), its source has socle embedding
\[
\begin{gathered}
j:q^2L(2)\circ L(123423)\hookrightarrow K_{234,1232},\\
j(u_2\otimes u_{123423})
=\tau_6\tau_5\tau_4\tau_3\tau_2(u_{23}\otimes u_{12342}).
\end{gathered}
\]
The word of $\tau_3\tau_4\tau_2\tau_3w$ is $2123432$. The braid correction on its subword $343$ gives
\[
\begin{aligned}
f j(u_2\otimes u_{123423})
&=\tau_6\tau_5\tau_4\tau_3\tau_2\tau_5\tau_4\tau_3w\\
&=\tau_6\tau_4\tau_5\tau_4\tau_3\tau_4\tau_2\tau_3w
+\tau_3\tau_4\tau_2\tau_3\tau_6w\\
&=\tau_3\tau_4\tau_2\tau_3
(u_{234}\otimes u_{1223}^{+1})\ne0.
\end{aligned}
\]
Indeed, the first term vanishes by the ordinary braid relations $\tau_4\tau_3\tau_4\tau_2\tau_3w =\tau_3\tau_4\tau_3\tau_2\tau_3w$ and $\tau_3\tau_2\tau_3w=\tau_2\tau_3\tau_2w=0$, since $\tau_2w=0$. Here $u_{1223}^{+1}=\tau_3u_{1232}$, and the remaining term is a basis element of $L(234)\circ L(1232)$ corresponding to a minimal shuffle. Thus $f$ is injective. Unitriangularity allows the lower simples $L(2,123423)$, $L(23,12342)$, and $L(23,2,1234)$. The last is excluded by its dominant word $2321234$, which is absent from the middle term. For the remaining two simples, the $1234232$- and $2312342$-word spaces have graded dimensions $q^2$ and $q$, respectively, in both $K_{234,1232}$ and $L(234)\circ L(1232)$. The simple head $qL(23,12342)$ of $K_{234,1232}$ is not isomorphic to $L(234,1232)$. Hence $\operatorname{Im}f$ lies in the radical, and the word-space comparison identifies the cokernel with $L(234,1232)$.

\subsection{Type $D$}\label{subsec:fundamental-D}

The order-minimal representatives are
\begin{equation}\label{eq:D-order-minimal}
\begin{gathered}
(13,1),\quad (132,13),\quad (134,132),\quad (2,132),\quad
(2,13423),\quad (2,1),\\
(23,132),\quad (23,2),\quad (3,13),\quad (3,134),\quad
(3,23),\quad (3,234),\quad (4,1),\quad (4,2).
\end{gathered}
\end{equation}
Their proper standard modules are simple. The minimal-pair representatives are $(2,13)$, $(3,1)$, and $(3,2)$, for the roots $132$, $13$, and $23$, respectively; their sequences follow from Theorem~\ref{thm:minimal-pairs}.

The first remaining family consists of $(1342,13)$, $(23,1342)$, $(34,13)$, and $(34,23)$, labeled (d1)--(d4) in this order. For each of these pairs, the short exact sequence~\eqref{eq:D-short-family} has simple kernel. The second family consists of $(13423,1)$, $(234,132)$, and $(23,1)$, labeled (d5), (d6), and (d7), respectively. In these three cases, two nonzero terms precede $L(\beta)\circ L(\gamma)$ in the resolution; see, for example,~\eqref{eq:D-13423-1}.

\subsubsection{Cases (d1)--(d4)}
\label{subsubsec:D-short-family}

As in type $B$, for each pair $(\beta,\gamma)$ in this family we construct a non-split short exact sequence
\begin{equation}\label{eq:D-short-family}
0\longrightarrow K_{\beta,\gamma}\xlongrightarrow{f_{\beta,\gamma}}
L(\beta)\circ L(\gamma)\longrightarrow L(\beta,\gamma)\longrightarrow0,
\end{equation}
where the module $K_{\beta,\gamma}$ and the map $f_{\beta,\gamma}$ are specified below. In each case, $K_{\beta,\gamma}$ is simple and is not isomorphic to $L(\beta,\gamma)$. A nonzero generator image therefore proves injectivity, and the image lies in the radical. To identify the cokernel, we compare the graded dimensions of the relevant word spaces in $K_{\beta,\gamma}$ and $L(\beta)\circ L(\gamma)$ and apply unitriangularity. We give the details in (d1) and specify the maps and graded word-space dimensions in (d2) and (d3). Case (d4) follows from the type $A$ case.

\textbf{(d1)} $(1342,13)$. Put $K_{1342,13}=qL(134)\circ L(132)$. The map $f_{1342,13}$ comes from $(2,13)$ and $(2,134)$ through $L(134)\circ L(2)\circ L(13)$, with normalizations $u_{132}\mapsto\tau_2\tau_1(u_2\otimes u_{13})$ and $u_{134}\otimes u_2\mapsto u_{1342}$. It sends $u_{134}\otimes u_{132}$ to $\tau_5\tau_4(u_{1342}\otimes u_{13})\ne0$. This is a basis element of $L(1342)\circ L(13)$ corresponding to a minimal shuffle. Since $(134,132)$ is order-minimal, the source is simple and the map is injective. The only possible lower simple is $L(134,132)$, and
\[
\operatorname{qdim}e(134132)(L(1342)\circ L(13))
=\operatorname{qdim}e(134132)(qL(134)\circ L(132))=q.
\]
Its image lies in the radical and exhausts this word space; unitriangularity therefore identifies the cokernel with $L(1342,13)$.

\textbf{(d2)} $(23,1342)$. Put $K_{23,1342}=qL(2)\circ L(13423)$. The map from $(3,1342)$ and $(3,2)$, via $L(2)\circ L(3)\circ L(1342)$, sends $u_2\otimes u_{13423}$ to $\tau_5\tau_4\tau_3\tau_2(u_{23}\otimes u_{1342})\ne0$. The source is simple, the only possible lower simple is $L(2,13423)$, and the $213423$-word spaces of $K_{23,1342}$ and the middle term both have graded dimension $q$.

\textbf{(d3)} $(34,13)$. Put $K_{34,13}=qL(3)\circ L(134)$. The map from $(4,13)$ and $(4,3)$, via $L(3)\circ L(4)\circ L(13)$, sends $u_3\otimes u_{134}$ to $\tau_3\tau_2(u_{34}\otimes u_{13})\ne0$. The source is simple, the only possible lower simple is $L(3,134)$, and the $3134$-word spaces of both modules have graded dimension $q$.

\textbf{(d4)} $(34,23)$. This is the type $A$ case \eqref{eq:A-nonminimal}, with the indices shifted by one. Thus \eqref{eq:D-short-family} holds with $K_{34,23}=qL(3)\circ L(234)$.

\subsubsection{Cases (d5)--(d7)}
\label{subsubsec:D-long-family}

For the first map $f$, we use the $q$-shifts of the injections in (d1), (d2), and the minimal-pair sequence for $(2,13)$, respectively. Let $g$ denote the next map in each resolution. The map $f$ is injective with simple cokernel. Once $gf=0$ and $g\ne0$ are established, the induced map from $\operatorname{coker}f$ is nonzero and therefore injective, proving $\ker g=\operatorname{Im}f$. We then identify $\operatorname{Im}g$ with the radical of the proper standard module by word-space comparison.

\textbf{(d5)} $(13423,1)$. We construct the following exact sequence:
\begin{equation}\label{eq:D-13423-1}
\begin{aligned}
0\longrightarrow  q^2L(134)\circ L(132)&\xlongrightarrow{f}
qL(1342)\circ L(13)\xlongrightarrow{g}
L(13423)\circ L(1)\\
&\longrightarrow L(13423,1)\longrightarrow 0.
\end{aligned}
\end{equation}
Here $f=qf_{1342,13}$, so $\operatorname{coker}f=qL(1342,13)$. The map $g$ comes from $(3,1)$ and $(3,1342)$ through $L(1342)\circ L(3)\circ L(1)$. For $v=u_{1342}\otimes u_{13}$ and $w=u_{13423}\otimes u_1$, normalize it by $g(v)=\tau_5w\ne0$. The ordinary braid relation gives
\[
gf(u_{134}\otimes u_{132})
=\tau_5\tau_4\tau_5w
=\tau_4\tau_5\tau_4w=0,
\]
since $\tau_4w=0$ in the cuspidal factor. Thus $\ker g=\operatorname{Im}f$ and $\operatorname{Im}g\simeq qL(1342,13)$ lies in the radical. The only possible lower simples are $L(1342,13)$ and $L(134,132)$. In the proper standard, the word $134132$ is absent and $\operatorname{qdim}e(134213)\bigl(L(13423)\circ L(1)\bigr)=q$. The nonzero vector $g(v)=\tau_5w$ spans the latter word space, so no lower simple remains in the cokernel. This proves \eqref{eq:D-13423-1}.

\textbf{(d6)} $(234,132)$. We construct the following exact sequence:
\begin{equation}\label{eq:D-234-132}
\begin{aligned}
0\longrightarrow q^2L(2)\circ L(13423)&\xlongrightarrow{f}
qL(23)\circ L(1342)\xlongrightarrow{g}
L(234)\circ L(132)\\
&\longrightarrow L(234,132)\longrightarrow 0.
\end{aligned}
\end{equation}
Here $f=qf_{23,1342}$, with cokernel $qL(23,1342)$. Applying $S_2'$ to the fundamental injection $qL(134)\hookrightarrow L(4)\circ L(13)$ for $(4,13)$ gives
\[
qL(1342)\hookrightarrow L(4)\circ L(132).
\]
By Lemma~\ref{lem:type-D-reflection-cuspidal}, the required domain conditions hold, and $S_2'$ sends $L(134)$, $L(4)$, and $L(13)$ to $L(1342)$, $L(4)$, and $L(132)$, respectively. Hence this injection follows from exact monoidality, although $(4,132)$ is not a minimal pair. Convolving it with $L(23)$ on the left and composing with the fundamental surjection for $(4,23)$ defines $g$ through $L(23)\circ L(4)\circ L(132)$. Normalize these maps by $u_{1342}\mapsto\tau_2\tau_1(u_4\otimes u_{132})$ and $u_{23}\otimes u_4\mapsto u_{234}$. For $v=u_{23}\otimes u_{1342}$ and $w=u_{234}\otimes u_{132}$, we have $g(v)=\tau_4\tau_3w\ne0$, since this is a basis element of $L(234)\circ L(132)$ corresponding to a minimal shuffle. The word of $\tau_2\tau_3w$ is $213432$; the braid correction on its subword $343$ gives
\[
\begin{aligned}
gf(u_2\otimes u_{13423})
&=\tau_5\tau_4\tau_3\tau_2\tau_4\tau_3w\\
&=\tau_5\tau_3\tau_4\tau_3\tau_2\tau_3w
+\tau_5\tau_2\tau_3w=0.
\end{aligned}
\]
Indeed, $\tau_3\tau_2\tau_3w=\tau_2\tau_3\tau_2w=0$ and $\tau_5\tau_2\tau_3w=\tau_2\tau_3\tau_5w=0$, since $\tau_2w=\tau_5w=0$ in the two cuspidal factors. Hence $\ker g=\operatorname{Im}f$ and $\operatorname{Im}g\simeq qL(23,1342)$ lies in the radical. The possible lower simples are $L(23,1342)$, $L(2,13423)$, and $L(23,2,134)$. Their dominant words are $231342$, $213423$, and $232134$, respectively. In $L(234)\circ L(132)$, the last two are absent and the first has graded dimension $q$, spanned by $g(v)$. Thus the cokernel is $L(234,132)$.

\textbf{(d7)} $(23,1)$. We construct the following exact sequence:
\begin{equation}\label{eq:D-23-1}
0\longrightarrow q^2L(132)\xlongrightarrow{f}qL(2)\circ L(13)
\xlongrightarrow{g}L(23)\circ L(1)\longrightarrow L(23,1)\longrightarrow0.
\end{equation}
The map $f$ is the shifted fundamental injection for $(2,13)$, with cokernel $qL(2,13)$. The map $g$ comes from $(3,1)$ and $(3,2)$ through $L(2)\circ L(3)\circ L(1)$. For $v=u_2\otimes u_{13}$ and $w=u_{23}\otimes u_1$, the chosen normalizations give $f(u_{132})=\tau_2\tau_1v$ and $g(v)=\tau_2w\ne0$. The ordinary braid relation yields
\[
gf(u_{132})=\tau_2\tau_1\tau_2w
=\tau_1\tau_2\tau_1w=0,
\]
since $\tau_1w=0$. Hence $\ker g=\operatorname{Im}f$ and $\operatorname{Im}g\simeq qL(2,13)$ lies in the radical. The only possible lower simples are $L(2,13)$ and $L(132)$. The word $132$ is absent from $L(23)\circ L(1)$, while its $213$-word space has graded dimension $q$ and is spanned by $g(v)$. This proves exactness.

\section{Resolutions and the dual canonical basis}\label{sec:resolutions}
We use the fundamental exact sequences of Section~\ref{sec:5} to construct resolutions of $L(\beta,\gamma)$ for arbitrary positive roots $\beta\succ\gamma$. Section~\ref{subsec: classification of KP2} classifies the possible configurations of their endpoints, and Section~\ref{subsec: exact resolution} transports the corresponding fundamental sequences by reflection functors. Section~\ref{subsec: dCB to dPBW} computes the dual PBW expansions of $[L(\beta,\gamma)]$ and identifies these classes with the corresponding dual canonical basis elements.

We first summarize the forms of the resolutions constructed in this section. Write $R=L(\beta)\circ L(\gamma)$ and $H=L(\beta,\gamma)$. In the table below, $P$ and $Q$ denote proper standard modules, including cuspidal modules as special cases, and $M$ denotes the module $M_{\beta,\gamma}$ arising from the extension construction in type $B$. These modules depend on the case under consideration. For order-minimal pairs, $R\cong H$, while the resolutions for the remaining cases are given in the following table.
\medskip
\begin{center}
\small
\setlength{\tabcolsep}{5pt}
\renewcommand{\arraystretch}{1.4}
\begin{tabular}{c|c|c}
\hline
Type & Cases & Resolution \\ \hline
$A$ & All non-order-minimal cases & $0\to qP\to R\to H\to0$ \\ \hline
$B$ & Other non-order-minimal cases & $0\to q^mP\to R\to H\to0$, $m\in\{1,2\}$ \\
$B$ & \textup{(B17), (B22), (B25)} & $0\to q^4Q\to q^2P\oplus qM\to R\to H\to0$ \\ \hline
$C$ & All non-order-minimal cases & $0\to q^mP\to R\to H\to0$, $m\in\{1,2\}$ \\ \hline
$D$ & Other non-order-minimal cases & $0\to qP\to R\to H\to0$ \\
$D$ & \textup{(D6), (D11), (D14)} & $0\to q^2Q\to qP\to R\to H\to0$ \\ \hline
\end{tabular}
\end{center}
\medskip
The case labels are defined in Section~\ref{subsec: classification of KP2}. The modules and grading shifts are specified in Section~\ref{subsec: exact resolution}. The resulting dual PBW expansion of $[L(\beta,\gamma)]$ is given in Section~\ref{subsec: dCB to dPBW}.

\subsection{Classification of length-two Kostant partitions} \label{subsec: classification of KP2}
Throughout this subsection, we keep the notation for positive roots introduced in Section~\ref{subsec:cuspidal-modules-reflection}. In each classical type, we fix a positive root $\gamma$ and classify the pairs $(\beta,\gamma)$ with $\beta\succ\gamma$ by comparing the indices describing the two roots. The resulting cases provide the framework for the reflection-functor constructions of resolutions in Section~\ref{subsec: exact resolution}.

The main result of this subsection is the following complete classification.

\begin{prop}\label{prop: classification length two}
Let $(\beta,\gamma)$ be a pair of positive roots with $\beta\succ\gamma$. Then the relative position of $(\beta,\gamma)$ is uniquely determined by one of the finitely many configurations described below. More precisely, there are $6$, $36$, $36$, and $25$ mutually exclusive cases in types $A$, $B$, $C$, and $D$, respectively.
\end{prop}

\subsubsection{Type $A$} \label{subsec: type A}

Recall that $\Phi^+=\{ [i,j]=\alpha_i + \alpha_{i+1} + \dots + \alpha_j \, | \, 1 \leq i \leq j \leq n  \}$, and the ordering on $\Phi^+$ is as follows:
\begin{equation*}
[1,1] \prec [1,2] \prec \dots \prec [1,n] \prec [2,2] \prec \dots \prec [2,n] \prec \dots \prec [n,n]
\end{equation*}

Write $\beta=[a_1,b_1]\succ\gamma=[a_2,b_2]$. Comparing $a_1$ with $a_2$ and $b_2+1$, and $b_1$ with $b_2$, gives the six cases in the following table. In all classification tables below, `---' indicates a combination incompatible with the defining inequalities for the roots.

\medskip
\begin{center}
\begin{tabular}{c|ccc}
\hline
\diagbox{$a_1$}{$b_1$} & $b_1 < b_2$ & $b_1 = b_2$ & $b_1 > b_2$ \\ \hline
$a_1 = a_2$           & $\beta \prec \gamma$        & $\beta=\gamma$        & (A1) \\
$a_2 < a_1 \le b_2$   & (A2)        & (A3)        & (A4)       \\
$a_1 = b_2 + 1$       & ---           & ---           & (A5)       \\
$a_1 > b_2 + 1$       & ---           & ---           & (A6)       \\ \hline
\end{tabular}
\end{center}
\medskip

\noindent
More explicitly, these cases are:

\begin{multicols}{2} 
\begin{itemize}
    \item[(A1)] $a_1=a_2 \leq b_2<b_1$
    \item[(A2)] $a_2 <a_1 \leq b_1 < b_2$
    \item[(A3)] $a_2 < a_1 \leq b_1=b_2$
    \columnbreak
    \item[(A4)] $a_2 <a_1 \leq b_2 < b_1$
    \item[(A5)] $a_1 = b_2+1$
    \item[(A6)] $a_1 > b_2+1$
\end{itemize}
\end{multicols}


\noindent
The following diagram visualizes the possible cases for $\beta$ relative to a fixed $\gamma$. To distinguish their properties, the order-minimal cases (A1), (A2), (A3), and (A6) are shaded in light gray, while (A4) and the minimal pair (A5) are shaded in dark gray. The minimal pair (A5) is further indicated by an asterisk attached to its label. These distinctions are justified in Section~\ref{subsec: exact resolution}, where the corresponding exact resolutions are constructed.


\begin{equation}\label{eq:AR type A cases}
\raisedeqtag{75pt}
\begin{tikzpicture}
    \def\rank{8}
    \def\step{0.7}
    \def\height{0.6}
    \def\dotsize{2pt}
    \def\rd{0.4}
    \def\axx{2}
    \def\ayy{6}
    \pgfmathtruncatemacro{\ax}{\axx - 1}
    \pgfmathtruncatemacro{\ay}{\ayy - 2}
    \pgfmathtruncatemacro{\a}{\ax + \ay * (\rank)}
    \coordinate (X) at ( \step, -\height );
    \coordinate (Y) at ( \step,  \height );
    \pgfmathsetmacro{\rankk}{\rank-1}
    \filldraw[rounded corners=10pt, fill=lightgray!20, draw=none] ( $ {\ax-\rd}*(X) + {\ay+1-\rd}*(Y) $ ) -- ( $ {\ax+\rd}*(X) + {\ay+1-\rd}*(Y) $ ) -- ( $ {\ax+\rd}*(X) + {\rankk+\rd}*(Y) $ ) -- ( $ {\ax-\rd}*(X) + {\rankk+\rd}*(Y) $ ) -- cycle;
    \filldraw[rounded corners=10pt, fill=lightgray!20, draw=none] ( $ {\ax+1-\rd}*(X) + {\ax+1-2*\rd}*(Y) $ ) -- ( $ {\ay-1+2*\rd}*(X) + {\ay-1+\rd}*(Y) $ ) -- ( $ {\ax+1-\rd}*(X) + {\ay-1+\rd}*(Y) $ ) -- cycle;
    \filldraw[rounded corners=10pt, fill=lightgray!20, draw=none] ( $ {\ax+1-\rd}*(X) + {\ay-\rd}*(Y) $ ) -- ( $ {\ay+\rd}*(X) + {\ay-\rd}*(Y) $ ) -- ( $ {\ay+\rd}*(X) + {\ay+\rd}*(Y) $ ) -- ( $ {\ax+1-\rd}*(X) + {\ay+\rd}*(Y) $ ) -- cycle;
    \filldraw[rounded corners=10pt, fill=lightgray!20, draw=none] ( $ {\ay+2-\rd}*(X) + {\ay+2-2*\rd}*(Y) $ ) -- ( $ {\rankk+2*\rd}*(X) + {\rankk+\rd}*(Y) $ ) -- ( $ {\ay+2-\rd}*(X) + {\rankk+\rd}*(Y) $ ) -- cycle;
    \filldraw[rounded corners=10pt, fill=lightgray!60, draw=none] ( $ {\ax+1-\rd}*(X) + {\ay+1-\rd}*(Y) $ ) -- ( $ {\ay+\rd}*(X) + {\ay+1-\rd}*(Y) $ ) -- ( $ {\ay+\rd}*(X) + {\rankk+\rd}*(Y) $ ) -- ( $ {\ax+1-\rd}*(X) + {\rankk+\rd}*(Y) $ ) -- cycle;
    \filldraw[rounded corners=10pt, fill=lightgray!60, draw=none] ( $ {\ay+1-\rd}*(X) + {\ay+1-\rd}*(Y) $ ) -- ( $ {\ay+1+\rd}*(X) + {\ay+1-\rd}*(Y) $ ) -- ( $ {\ay+1+\rd}*(X) + {\rankk+\rd}*(Y) $ ) -- ( $ {\ay+1-\rd}*(X) + {\rankk+\rd}*(Y) $ ) -- cycle;
    \foreach \y in {0,...,\rankk} {
        \foreach \x in {0,...,\y} {
            \coordinate (P) at ($ \x*(X) + \y*(Y) $);
            \fill (P) circle (\dotsize);
            \pgfmathtruncatemacro{\test}{\x + \y * (\rank)}
            \ifnum \test = \a
                \node[below, yshift=-1pt] at (P) {$\gamma$};
            \fi
            \ifnum \test = 49
                \node[shift={(-10pt,-8.75pt)}] at (P) {\small (A1)};
            \fi
            \ifnum \test = 26
                \node[shift={(0pt,-12pt)}] at (P) {\small (A2)};
            \fi
            \ifnum \test = 35
                \node[shift={(10pt,-8.75pt)}] at (P) {\small (A3)};
            \fi
            \ifnum \test = 51
                \node[shift={(0pt,-12pt)}] at (P) {\small (A4)};
            \fi
            \ifnum \test = 53
                \node[shift={(-10pt,-8.75pt)}] at (P) {\small (A5)$^*$};
            \fi
            \ifnum \test = 62
                \node[shift={(0pt,-12pt)}] at (P) {\small (A6)};
            \fi
        }
    }
    \draw[dotted] ( $ \ax*(X) $ ) -- ( $ \ax*(X) + \rank*(Y) $ );
    \draw[loosely dotted] ( $ -1*(X) + \ay*(Y) $ ) -- ( $ {\ay+1}*(X) + \ay*(Y) $ )  -- ( $ {\ay+1}*(X) + \rank*(Y) $ );
    \node[above] at ( $ \ax*(X) + \rank*(Y) $ ) {\small $a_1=a_2$};
    \draw[<->] ( $ {\ax+1}*(X) + \rank*(Y) $ ) -- ( $ \ay*(X) + \rank*(Y) $ );
    \node[above] at ( $ {\ax+2.6}*(X) + {\rank+0.7}*(Y) $ ) {\small $a_2<a_1\leq b_2$};
    \node[above] at ( $ {\ay+1.2}*(X) + {\rank+0.2}*(Y) $ ) {\small $a_1=b_2+1$};
    \draw[<->] ( $ {\ay+2}*(X) + \rank*(Y) $ ) -- ( $ \rankk*(X) + \rank*(Y) $ );
    \node[above] at ( $ {\ay+3.1}*(X) + {\rank+0.7}*(Y) $ ) {\small $a_1> b_2+1$};
    \node[above] at ( $ -1*(X) + \ay*(Y) $ ) {\small $b_1=b_2$};
    \draw[<->] ( $ -1*(X) + {\ay+1}*(Y) $ ) -- ( $ -1*(X) + \rankk*(Y) $ );
    \node[above] at ( $ -1.5*(X) + {\ay+2}*(Y) $ ) {\small $b_1>b_2$};
    \draw[<->] ( $ -1*(X) $) -- ( $ -1*(X) + {\ay-1}*(Y) $ );
    \node[above] at ( $ -1.5*(X) + {\ay-2}*(Y) $ ) {\small $b_1<b_2$};
\end{tikzpicture}
\end{equation}

\subsubsection{Type $B$} \label{subsec: type B}
Recall that $\Phi^+=\Phi_1^+  \sqcup \Phi_2^+  \sqcup \Phi_A^+$, where
\begin{align*}
    \Phi_1^+ &=\{ (0,i)=\alpha_1 + \dots + \alpha_i \, | \, 1 \leq i \leq n  \} \\
    \Phi_2^+ &=\{ (i,j)=      2\alpha_1+\cdots+2\alpha_i +\alpha_{i+1}+\cdots+\alpha_j \, | \, 1\leq i < j \leq n \} \\
    \Phi_A^+ &=\{ [a,b]=\alpha_a + \dots + \alpha_b \, | \, 2\le a\le b\le n  \}
\end{align*}
and the ordering on $\Phi^+$ is as follows:
\begin{align*}
&(0,1) \prec(1,2) \prec \dots \prec (1,n) \prec (0,2) \prec (2,3) \prec \dots \prec (2,n) \prec \\
&(0,3) \prec (3,4) \prec \dots \prec (3,n) \prec (0,4) \prec \dots \prec (0,n-1) \prec (n-1,n) \prec (0,n) \\
&\prec[2,2] \prec [2,3] \prec \dots \prec [2,n] \prec [3,3] \prec \dots \prec [3,n] \prec \dots \prec [n,n]
\end{align*}
We distinguish the roots in $\Phi_1^+$ and $\Phi_2^+$ according to their lengths.

First, let $\gamma=(0,k_2)\in\Phi_1^+$. If $\beta=(0,k_1)\in\Phi_1^+$, then $\beta\succ\gamma$ is equivalent to $k_1>k_2$, giving
\begin{itemize}
    \item[(B1)] $k_2<k_1$.
\end{itemize}

Now suppose that $\beta=(i_1,j_1)\in\Phi_2^+$. Then $\beta\succ\gamma$ implies $i_1\geq k_2$, yielding the following two cases:
\begin{multicols}{2}
\begin{itemize}
    \item[(B2)] $k_2=i_1<j_1$,
    \columnbreak
    \item[(B3)] $k_2<i_1<j_1$.
\end{itemize}
\end{multicols}

For $\beta=[a_1,b_1]\in\Phi_A^+$ and $\gamma=(0,k_2)$, the boundary values are $k_2+1$ for $a_1$ and $k_2$ for $b_1$. The resulting cases are listed in the following table.

\medskip
\begin{center}
\begin{tabular}{c|ccc}
\hline
\diagbox{$b_1$}{$a_1$} & $a_1 \le k_2$ & $a_1 = k_2 + 1$ & $a_1 > k_2 + 1$ \\ \hline
$b_1 < k_2$         & (B4)          & ---             & ---             \\
$b_1 = k_2$         & (B5)          & ---             & ---             \\
$b_1 > k_2$         & (B6)          & (B7)            & (B8)            \\ \hline
\end{tabular}
\end{center}
\medskip

\noindent
More explicitly, these cases are:

\begin{multicols}{2}
\begin{itemize}
    \item[(B4)] $a_1\leq b_1<k_2$
    \item[(B5)] $a_1\leq b_1=k_2$
    \item[(B6)] $a_1\leq k_2<b_1$
    \columnbreak
    \item[(B7)] $a_1=k_2+1\leq b_1$
    \item[(B8)] $k_2+1<a_1\leq b_1$
\end{itemize}
\end{multicols}

We now turn to the cases where $\gamma=(i_2,j_2)\in\Phi_2^+$ with $i_2<j_2$.

First, suppose that $\beta=(0,k_1)\in\Phi_1^+$. Since $\beta\succ\gamma$ implies $k_1>i_2$, the only boundary value that needs to be considered for $k_1$ is $j_2$. Thus there are three possible cases:
\begin{equation*}
\textup{(B9) } i_2<k_1<j_2, \qquad
\textup{(B10) } i_2<k_1=j_2,\qquad
\textup{(B11) } i_2<j_2<k_1.
\end{equation*}

Next, suppose that $\beta=(i_1,j_1)$ and $\gamma=(i_2,j_2)$ both belong to $\Phi_2^+$. The boundary values are $i_2,j_2$ for $i_1$ and $j_2$ for $j_1$, giving the following table.

\medskip
\begin{center}
\begin{tabular}{c|ccc}
\hline
\diagbox{$i_1$}{$j_1$} & $j_1<j_2$ & $j_1=j_2$ & $j_1>j_2$ \\ \hline
$i_1=i_2$ & $\beta\prec\gamma$ & $\beta=\gamma$ & (B12) \\
$i_2<i_1<j_2$ & (B13) & (B14) & (B15) \\
$i_1=j_2$ & --- & --- & (B16) \\
$i_1>j_2$ & --- & --- & (B17) \\ \hline
\end{tabular}
\end{center}
\medskip

\noindent
More explicitly, these cases are:
\begin{multicols}{2}
\begin{itemize}
    \item[(B12)] $i_1=i_2<j_2<j_1$
    \item[(B13)] $i_2<i_1<j_1<j_2$
    \item[(B14)] $i_2<i_1<j_1=j_2$
    \columnbreak
    \item[(B15)] $i_2<i_1<j_2<j_1$
    \item[(B16)] $i_2<i_1=j_2<j_1$
    \item[(B17)] $i_2<j_2<i_1<j_1$
\end{itemize}
\end{multicols}

For $\beta=[a_1,b_1]\in\Phi_A^+$ and $\gamma=(i_2,j_2)\in\Phi_2^+$, the boundary values are $i_2+1,j_2+1$ for $a_1$ and $i_2,j_2$ for $b_1$. The resulting cases are listed in the following table.

\medskip
\begin{center}
\begin{tabular}{c|ccccc}
\hline
\diagbox{$b_1$}{$a_1$} & $a_1<i_2+1$ & $a_1=i_2+1$ & $i_2+1<a_1<j_2+1$ & $a_1=j_2+1$ & $a_1>j_2+1$ \\ \hline
$b_1<i_2$ & (B18) & --- & --- & --- & --- \\
$b_1=i_2$ & (B19) & --- & --- & --- & --- \\
$i_2<b_1<j_2$ & (B20) & (B23) & (B26) & --- & --- \\
$b_1=j_2$ & (B21) & (B24) & (B27) & --- & --- \\
$b_1>j_2$ & (B22) & (B25) & (B28) & (B29) & (B30) \\ \hline
\end{tabular}
\end{center}
\medskip

\noindent
More explicitly, these cases are:

\begin{multicols}{2}
\begin{itemize}
    \item[(B18)] $a_1\leq b_1<i_2<j_2$
    \item[(B19)] $a_1\leq b_1=i_2<j_2$
    \item[(B20)] $a_1\leq i_2<b_1<j_2$
    \item[(B21)] $a_1\leq i_2<b_1=j_2$
    \item[(B22)] $a_1\leq i_2<j_2<b_1$
    \item[(B23)] $a_1=i_2+1\leq b_1<j_2$
    \item[(B24)] $a_1=i_2+1\leq b_1=j_2$
    \columnbreak
    \item[(B25)] $a_1=i_2+1\leq j_2<b_1$
    \item[(B26)] $i_2+1<a_1\leq b_1<j_2$
    \item[(B27)] $i_2+1<a_1\leq b_1=j_2$
    \item[(B28)] $i_2+1<a_1\leq j_2<b_1$
    \item[(B29)] $j_2+1=a_1\leq b_1$
    \item[(B30)] $j_2+1<a_1\leq b_1$
\end{itemize}
\end{multicols}

Finally, when both $\beta, \gamma \in \Phi^+_A$, we set $\beta = [a_1, b_1]$ and $\gamma = [a_2, b_2]$ with $2 \leq a_1 \leq b_1 $ and $2 \leq a_2 \leq b_2 $. This case reduces to the Type $A$ classification discussed in Section~\ref{subsec: type A}, yielding the following cases:
\begin{multicols}{2} 
\begin{itemize}
    \item[(B31)] $a_1=a_2 \leq b_2<b_1$
    \item[(B32)] $a_2 <a_1 \leq b_1 < b_2$
    \item[(B33)] $a_2 < a_1 \leq b_1=b_2$
    \columnbreak
    \item[(B34)] $a_2 <a_1 \leq b_2 < b_1$
    \item[(B35)] $a_1 = b_2+1$
    \item[(B36)] $a_1 > b_2+1$
\end{itemize}
\end{multicols}

The following diagrams visualize the relative positions of $\beta$ with respect to a fixed $\gamma$, corresponding to the cases where $\gamma \in \Phi^+_1$, $\gamma \in \Phi^+_2$, and $\gamma \in \Phi^+_A$, respectively. Note that the third diagram \eqref{eq:AR type B cases 3} is identical to the Type $A$ diagram in \eqref{eq:AR type A cases}.

Order-minimal cases are shaded in light gray, while the remaining cases are shaded in dark gray. An asterisk indicates minimal-pair cases. These distinctions are justified in Section~\ref{subsec: exact resolution}, where the corresponding exact resolutions are constructed.

    
    

\begin{equation*} \label{eq:AR type B cases 1}
\raisedeqtag{70pt}
\begin{tikzpicture} [scale=0.8]
    \def\rank{8}
    \pgfmathsetmacro{\rankk}{\rank-1}
    \pgfmathsetmacro{\rankkk}{\rank-2}
    \def\step{0.7}
    \def\height{0.6}
    \def\dotsize{2pt}
    \def\ax{3}
    \def\ay{3}
    \pgfmathtruncatemacro{\a}{\ax + \ay * (\rank)}
    \coordinate (X) at ( \step, -\height ); 
    \coordinate (Y) at ( \step,  \height ); 
    \def\rd{0.35}
    \filldraw[rounded corners=10pt, fill=lightgray!20, draw=none] ( $ {\ax-1+\rd}*(X) + {\rankk+1-\rd}*(Y) $ ) -- ( $ {\ax-1+\rd}*(X) + {\ax-1+\rankk+2*\rd}*(Y) $ ) -- ( $ {1-2*\rd}*(X) + {\rankk+1-\rd}*(Y) $ ) -- cycle;
    \filldraw[rounded corners=10pt, fill=lightgray!20, draw=none] ( $ {\ax-\rd}*(X) + {\ay+1-\rd}*(Y) $ ) -- ( $ {\ax+\rd}*(X) + {\ay+1-\rd}*(Y) $ ) -- ( $ {\ax+\rd}*(X) + {\rankk+\rd}*(Y) $ ) -- ( $ {\ax-\rd}*(X) + {\rankk+\rd}*(Y) $ ) -- cycle;
    \filldraw[rounded corners=10pt, fill=lightgray!20, draw=none] ( $ {\ax-\rd}*(X) + {\rankk+1-\rd}*(Y) $ ) -- ( $ {\ax+\rd}*(X) + {\rankk+1-\rd}*(Y) $ ) -- ( $ {\ax+\rd}*(X) + {\ax+\rankk+\rd}*(Y) $ ) -- ( $ {\ax-\rd}*(X) + {\ax+\rankk+\rd}*(Y) $ ) -- cycle;
    \filldraw[rounded corners=5pt, fill=lightgray!60, draw=none] ( $ {\ay+1-\rd}*(X) + {\ay+1}*(Y) $ ) -- ( $ {\rankk}*(X) + {\rankk+\rd}*(Y) $ ) -- ( $ {\rankk+\rd}*(X) + {\rankk}*(Y) $ ) -- ( $ {\ay+1}*(X) + {\ay+1-\rd}*(Y) $ ) -- cycle;
    \filldraw[rounded corners=10pt, fill=lightgray!60, draw=none] ( $ {\ax+1-\rd}*(X) + {\ay+2-2*\rd}*(Y) $ ) -- ( $ {\rankk-\ay+\ax-1+2*\rd}*(X) + {\rankk+\rd}*(Y) $ ) -- ( $ {\ax+1-\rd}*(X) + {\rankk+\rd}*(Y) $ ) -- cycle;
    \filldraw[rounded corners=10pt, fill=lightgray!60, draw=none] ( $ {\ax+1-\rd}*(X) + {\rankk+1-\rd}*(Y) $ ) -- ( $ {\rankk+\rd}*(X) + {\rankk+1-\rd}*(Y) $ ) -- ( $ {\rankk+\rd}*(X) + {\ax+\rankk+\rd}*(Y) $ ) -- ( $ {\ax+1-\rd}*(X) + {\ax+\rankk+\rd}*(Y) $ ) -- cycle;
    \filldraw[rounded corners=10pt, fill=lightgray!60, draw=none] ( $ {\ax+1-\rd}*(X) + {\ax+1+\rankk-\rd}*(Y) $ ) -- ( $ {\rankk+\rd}*(X) + {\ax+1+\rankk-\rd}*(Y) $ ) -- ( $ {\rankk+\rd}*(X) + {\ax+1+\rankk+\rd}*(Y) $ ) -- ( $ {\ax+1-\rd}*(X) + {\ax+1+\rankk+\rd}*(Y) $ ) -- cycle;
    \filldraw[rounded corners=10pt, fill=lightgray!20, draw=none] ( $ {\rankk+\rd}*(X) + {\ax+2+\rankk-\rd}*(Y) $ ) -- ( $ {\rankk+\rd}*(X) + {2*\rankk+2*\rd}*(Y) $ ) -- ( $ {\ax+2-2*\rd}*(X) + {\ax+2+\rankk-\rd}*(Y) $ ) -- cycle;
    \foreach \y in {0,...,\rankk} {
        \foreach \x in {0,...,\y} {
            \coordinate (P) at ($ \x*(X) + \y*(Y) $);
            \fill (P) circle (\dotsize);
            \pgfmathtruncatemacro{\test}{\x + \y * (\rank)}
            \ifnum \test = \a
                \node[below, yshift=-1pt] at (P) {$\gamma$};
            \fi
            \ifnum \test = 51
                \node[shift={(-8pt,-7pt)}] at (P) {\scriptsize (B2)};
            \fi
            \ifnum \test = 53
                \node[shift={(0pt,14pt)}] at (P) {\scriptsize (B3)};
            \fi
            \ifnum \test = 54
                \node[shift={(-16pt,0pt)}] at (P) {\scriptsize (B1)$^*$};
            \fi
        }
    }
    \foreach \y in {1,...,\rankk} {
        \foreach \x in {\y,...,\rankk} {
            \coordinate (P) at ($ {\x}*(X) + {\y+\rankk}*(Y) $);
            \fill[lightgray] (P) circle (\dotsize);
            \pgfmathtruncatemacro{\test}{\x + (\y+\rankk) * (\rank)}
            \ifnum \test = 66
                \node[shift={(0pt,10pt)}] at (P) {\scriptsize (B4)};
            \fi
            \ifnum \test = 75
                \node at (P) {\scriptsize (B5)};
            \fi
            \ifnum \test = 77
                \node[shift={(8pt,-7pt)}] at (P) {\scriptsize (B6)};
            \fi
            \ifnum \test = 93
                \node[shift={(8pt,-7pt)}] at (P) {\scriptsize (B7)$^*$};
            \fi
            \ifnum \test = 102
                \node[shift={(16pt,0pt)}] at (P) {\scriptsize (B8)};
            \fi
            }
    }
    \draw[dotted] ( $ \ax*(X) + \ay*(Y) $ ) -- ( $ {\ax}*(X) + {\rank+\ax}*(Y) $ ) -- ( $ {\rank}*(X) + {\rank+\ax}*(Y) $ );
\end{tikzpicture}
\end{equation*}

\begin{equation*} \label{eq:AR type B cases 2}
\raisedeqtag{60pt}
\begin{tikzpicture} [scale=0.8]
    \def\rank{8}
    \pgfmathsetmacro{\rankk}{\rank-1}
    \pgfmathsetmacro{\rankkk}{\rank-2}
    \def\step{0.7}
    \def\height{0.6}
    \def\dotsize{2pt}
    \def\ax{2}
    \def\ay{5}
    \pgfmathtruncatemacro{\a}{\ax + \ay * (\rank)}
    \coordinate (X) at ( \step, -\height ); 
    \coordinate (Y) at ( \step,  \height ); 
    \def\rd{0.35}
    %
    \filldraw[rounded corners=10pt, fill=lightgray!20, draw=none] ( $ {\ax-1+\rd}*(X) + {\rankk+1-\rd}*(Y) $ ) -- ( $ {\ax-1+\rd}*(X) + {\ax-1+\rankk+2*\rd}*(Y) $ ) -- ( $ {1-2*\rd}*(X) + {\rankk+1-\rd}*(Y) $ ) -- cycle;
    \filldraw[rounded corners=10pt, fill=lightgray!20, draw=none] ( $ {\ax-\rd}*(X) + {\ay+1-\rd}*(Y) $ ) -- ( $ {\ax+\rd}*(X) + {\ay+1-\rd}*(Y) $ ) -- ( $ {\ax+\rd}*(X) + {\rankk+\rd}*(Y) $ ) -- ( $ {\ax-\rd}*(X) + {\rankk+\rd}*(Y) $ ) -- cycle;
    \filldraw[rounded corners=10pt, fill=lightgray!20, draw=none] ( $ {\ax-\rd}*(X) + {\rankk+1-\rd}*(Y) $ ) -- ( $ {\ax+\rd}*(X) + {\rankk+1-\rd}*(Y) $ ) -- ( $ {\ax+\rd}*(X) + {\ax+\rankk+\rd}*(Y) $ ) -- ( $ {\ax-\rd}*(X) + {\ax+\rankk+\rd}*(Y) $ ) -- cycle;
    \filldraw[rounded corners=5pt, fill=lightgray!20, draw=none] ( $ {\ax+1-\rd}*(X) + {\ax+1}*(Y) $ ) -- ( $ {\ay-1}*(X) + {\ay-1+\rd}*(Y) $ ) -- ( $ {\ay-1+\rd}*(X) + {\ay-1}*(Y) $ ) -- ( $ {\ax+1}*(X) + {\ax+1-\rd}*(Y) $ ) -- cycle;
    \filldraw[rounded corners=10pt, fill=lightgray!20, draw=none] ( $ {\ax+1-\rd}*(X) + {\ax+2-2*\rd}*(Y) $ ) -- ( $ {\ay-2+2*\rd}*(X) + {\ay-1+\rd}*(Y) $ ) -- ( $ {\ax+1-\rd}*(X) + {\ay-1+\rd}*(Y) $ ) -- cycle;
    \filldraw[rounded corners=10pt, fill=lightgray!20, draw=none] ( $ {\ax+1-\rd}*(X) + {\ay-\rd}*(Y) $ ) -- ( $ {\ay-1+\rd}*(X) + {\ay-\rd}*(Y) $ ) -- ( $ {\ay-1+\rd}*(X) + {\ay+\rd}*(Y) $ ) -- ( $ {\ax+1-\rd}*(X) + {\ay+\rd}*(Y) $ ) -- cycle;
    \filldraw[rounded corners=10pt, fill=lightgray!60, draw=none] ( $ {\ax+1-\rd}*(X) + {\ay+1-\rd}*(Y) $ ) -- ( $ {\ay-1+\rd}*(X) + {\ay+1-\rd}*(Y) $ ) -- ( $ {\ay-1+\rd}*(X) + {\rankk+\rd}*(Y) $ ) -- ( $ {\ax+1-\rd}*(X) + {\rankk+\rd}*(Y) $ ) -- cycle;
    \filldraw[rounded corners=10pt, fill=lightgray!60, draw=none] ( $ {\ax+1-\rd}*(X) + {\rankk+1-\rd}*(Y) $ ) -- ( $ {\ay-1+\rd}*(X) + {\rankk+1-\rd}*(Y) $ ) -- ( $ {\ay-1+\rd}*(X) + {\ax+\rankk+\rd}*(Y) $ ) -- ( $ {\ax+1-\rd}*(X) + {\ax+\rankk+\rd}*(Y) $ ) -- cycle;
    \filldraw[rounded corners=10pt, fill=lightgray!60, draw=none] ( $ {\ax+1-\rd}*(X) + {\ax+1+\rankk-\rd}*(Y) $ ) -- ( $ {\ay-1+\rd}*(X) + {\ax+1+\rankk-\rd}*(Y) $ ) -- ( $ {\ay-1+\rd}*(X) + {\ax+1+\rankk+\rd}*(Y) $ ) -- ( $ {\ax+1-\rd}*(X) + {\ax+1+\rankk+\rd}*(Y) $ ) -- cycle;
    \filldraw[rounded corners=10pt, fill=lightgray!20, draw=none] ( $ {\ay-1+\rd}*(X) + {\ay-1+\rankk-\rd}*(Y) $ ) -- ( $ {\ay-1+\rd}*(X) + {\ay-1+\rankk+2*\rd}*(Y) $ ) -- ( $ {\ay-1-2*\rd}*(X) + {\ay-1+\rankk-\rd}*(Y) $ ) -- cycle;
    \filldraw[fill=lightgray!20, draw=none] ( $ {\ay}*(X) + {\ay}*(Y) $ ) circle (\rd) ;
    \filldraw[rounded corners=10pt, fill=lightgray!60, draw=none] ( $ {\ay-\rd}*(X) + {\ay+1-\rd}*(Y) $ ) -- ( $ {\ay+\rd}*(X) + {\ay+1-\rd}*(Y) $ ) -- ( $ {\ay+\rd}*(X) + {\rankk+\rd}*(Y) $ ) -- ( $ {\ay-\rd}*(X) + {\rankk+\rd}*(Y) $ ) -- cycle;
    \filldraw[rounded corners=10pt, fill=lightgray!60, draw=none] ( $ {\ay-\rd}*(X) + {\rankk+1-\rd}*(Y) $ ) -- ( $ {\ay+\rd}*(X) + {\rankk+1-\rd}*(Y) $ ) -- ( $ {\ay+\rd}*(X) + {\ax+\rankk+\rd}*(Y) $ ) -- ( $ {\ay-\rd}*(X) + {\ax+\rankk+\rd}*(Y) $ ) -- cycle;
    \filldraw[fill=lightgray!60, draw=none] ( $ {\ay}*(X) + {\ax+1+\rankk}*(Y) $ ) circle (\rd) ;
    \filldraw[rounded corners=10pt, fill=lightgray!20, draw=none] ( $ {\ay-\rd}*(X) + {\ax+2+\rankk-\rd}*(Y) $ ) -- ( $ {\ay+\rd}*(X) + {\ax+2+\rankk-\rd}*(Y) $ ) -- ( $ {\ay+\rd}*(X) + {\ay+\rankk+\rd}*(Y) $ ) -- ( $ {\ay-\rd}*(X) + {\ay+\rankk+\rd}*(Y) $ ) -- cycle;
    \filldraw[rounded corners=5pt, fill=lightgray!60, draw=none] ( $ {\ay+1-\rd}*(X) + {\ay+1}*(Y) $ ) -- ( $ {\rankk}*(X) + {\rankk+\rd}*(Y) $ ) -- ( $ {\rankk+\rd}*(X) + {\rankk}*(Y) $ ) -- ( $ {\ay+1}*(X) + {\ay+1-\rd}*(Y) $ ) -- cycle;
    \filldraw[rounded corners=10pt, fill=lightgray!60, draw=none] ( $ {\ay+1-\rd}*(X) + {\ay+2-2*\rd}*(Y) $ ) -- ( $ {\rankk-1+2*\rd}*(X) + {\rankk+\rd}*(Y) $ ) -- ( $ {\ay+1-\rd}*(X) + {\rankk+\rd}*(Y) $ ) -- cycle;
    \filldraw[rounded corners=10pt, fill=lightgray!60, draw=none] ( $ {\ay+1-\rd}*(X) + {\rankk+1-\rd}*(Y) $ ) -- ( $ {\rankk+\rd}*(X) + {\rankk+1-\rd}*(Y) $ ) -- ( $ {\rankk+\rd}*(X) + {\ax+\rankk+\rd}*(Y) $ ) -- ( $ {\ay+1-\rd}*(X) + {\ax+\rankk+\rd}*(Y) $ ) -- cycle;
    \filldraw[rounded corners=10pt, fill=lightgray!60, draw=none] ( $ {\ay+1-\rd}*(X) + {\ax+1+\rankk-\rd}*(Y) $ ) -- ( $ {\rankk+\rd}*(X) + {\ax+1+\rankk-\rd}*(Y) $ ) -- ( $ {\rankk+\rd}*(X) + {\ax+1+\rankk+\rd}*(Y) $ ) -- ( $ {\ay+1-\rd}*(X) + {\ax+1+\rankk+\rd}*(Y) $ ) -- cycle;
    \filldraw[rounded corners=10pt, fill=lightgray!60, draw=none] ( $ {\ay+1-\rd}*(X) + {\ax+2+\rankk-\rd}*(Y) $ ) -- ( $ {\rankk+\rd}*(X) + {\ax+2+\rankk-\rd}*(Y) $ ) -- ( $ {\rankk+\rd}*(X) + {\ay+\rankk+\rd}*(Y) $ ) -- ( $ {\ay+1-\rd}*(X) + {\ay+\rankk+\rd}*(Y) $ ) -- cycle;
    \filldraw[rounded corners=10pt, fill=lightgray!60, draw=none] ( $ {\ay+1-\rd}*(X) + {\ay+1+\rankk-\rd}*(Y) $ ) -- ( $ {\rankk+\rd}*(X) + {\ay+1+\rankk-\rd}*(Y) $ ) -- ( $ {\rankk+\rd}*(X) + {\ay+1+\rankk+\rd}*(Y) $ ) -- ( $ {\ay+1-\rd}*(X) + {\ay+1+\rankk+\rd}*(Y) $ ) -- cycle;
    \filldraw[rounded corners=10pt, fill=lightgray!20, draw=none] ( $ {\rankk+\rd}*(X) + {\ay+2+\rankk-\rd}*(Y) $ ) -- ( $ {\rankk+\rd}*(X) + {2*\rankk+2*\rd}*(Y) $ ) -- ( $ {\ay+2-2*\rd}*(X) + {\ay+2+\rankk-\rd}*(Y) $ ) -- cycle;
    \foreach \y in {0,...,\rankk} {
        \foreach \x in {0,...,\y} {
            \coordinate (P) at ($ \x*(X) + \y*(Y) $);
            \fill (P) circle (\dotsize);
            \pgfmathtruncatemacro{\test}{\x + \y * (\rank)}
            \ifnum \test = \a
                \node[below, yshift=-1pt] at (P) {$\gamma$};
            \fi
            \ifnum \test = 27
                \node[shift={(16pt,0pt)}] at (P) {\scriptsize (B9)};
            \fi
            \ifnum \test = 35
                \node[shift={(-12pt,0pt)}] at (P) {\scriptsize (B13)};
            \fi
            \ifnum \test = 43
                \node[shift={(8pt,-7pt)}] at (P) {\scriptsize (B14)};
            \fi
            \ifnum \test = 45
                \node[shift={(12pt,0pt)}] at (P) {\scriptsize (B10)};
            \fi
            \ifnum \test = 50
                \node[shift={(8pt,7pt)}] at (P) {\scriptsize (B12)};
            \fi
            \ifnum \test = 51
                \node[shift={(16pt,0pt)}] at (P) {\scriptsize (B15)};
            \fi
            \ifnum \test = 53
                \node[shift={(8pt,7pt)}] at (P) {\scriptsize (B16)};
            \fi
            \ifnum \test = 54
                \node[shift={(16pt,0pt)}] at (P) {\scriptsize (B11)};
            \fi
            \ifnum \test = 62
                \node[shift={(12pt,0pt)}] at (P) {\scriptsize (B17)};
            \fi
        }
    }
    \foreach \y in {1,...,\rankk} {
        \foreach \x in {\y,...,\rankk} {
            \coordinate (P) at ($ {\x}*(X) + {\y+\rankk}*(Y) $);
            \fill[lightgray] (P) circle (\dotsize);
            \pgfmathtruncatemacro{\test}{\x + (\y+\rankk) * (\rank)}
            \ifnum \test = 65
                \node[shift={(0pt,0pt)}] at (P) {\scriptsize (B18)};
            \fi
            \ifnum \test = 66
                \node[shift={(8pt,7pt)}] at (P) {\scriptsize (B19)};
            \fi
            \ifnum \test = 67
                \node[shift={(16pt,0pt)}] at (P) {\scriptsize (B20)};
            \fi
            \ifnum \test = 69
                \node[shift={(8pt,7pt)}] at (P) {\scriptsize (B21)};
            \fi
            \ifnum \test = 70
                \node[shift={(16pt,0pt)}] at (P) {\scriptsize (B22)};
            \fi
            \ifnum \test = 83
                \node[shift={(8pt,-7pt)}] at (P) {\scriptsize (B23)};
            \fi
            \ifnum \test = 85
                \node[shift={(0pt,0pt)}] at (P) {\scriptsize (B24)};
            \fi
            \ifnum \test = 86
                \node[shift={(8pt,-7pt)}] at (P) {\scriptsize (B25)};
            \fi
            \ifnum \test = 92
                \node[shift={(0pt,0pt)}] at (P) {\scriptsize (B26)};
            \fi
            \ifnum \test = 93
                \node[shift={(8pt,7pt)}] at (P) {\scriptsize (B27)};
            \fi
            \ifnum \test = 94
                \node[shift={(16pt,0pt)}] at (P) {\scriptsize (B28)};
            \fi
            \ifnum \test = 110
                \node[shift={(8pt,-7pt)}] at (P) {\scriptsize (B29)$^*$};
            \fi
            \ifnum \test = 119
                \node[shift={(0pt,0pt)}] at (P) {\scriptsize (B30)};
            \fi
            }
    }
    \draw[dotted] ( $ \ax*(X) + \ay*(Y) $ ) -- ( $ {\ax}*(X) + {\rank+\ax}*(Y) $ ) -- ( $ {\rank}*(X) + {\rank+\ax}*(Y) $ );
    \draw[loosely dotted] ( $ \ax*(X) + \ay*(Y) $ ) -- ( $ {\ay}*(X) + \ay*(Y) $ ) -- ( $ {\ay}*(X) + {\ay+\rank}*(Y) $ ) -- ( $ {\rank}*(X) + {\ay+\rank}*(Y) $ );
\end{tikzpicture}
\end{equation*}

\begin{equation} \label{eq:AR type B cases 3}
\raisedeqtag{50pt}
\begin{tikzpicture} [scale=0.8]
    \def\rank{8}
    \pgfmathsetmacro{\rankk}{\rank-1}
    \pgfmathsetmacro{\rankkk}{\rank-2}
    \def\step{0.7}
    \def\height{0.6}
    \def\dotsize{2pt}
    \def\ax{4}
    \def\ay{9}
    \pgfmathtruncatemacro{\a}{\ax + \ay * (\rank)}
    \coordinate (X) at ( \step, -\height ); 
    \coordinate (Y) at ( \step,  \height ); 
    \def\rd{0.35}
    \filldraw[rounded corners=10pt, fill=lightgray!20, draw=none] ( $ {\ax-1+\rd}*(X) + {\ay+1-\rd}*(Y) $ ) -- ( $ {\ax-1+\rd}*(X) + {\ax+\rankk-1+2*\rd}*(Y) $ ) -- ( $ {\ay+1-\rankk-2*\rd}*(X) + {\ay+1-\rd}*(Y) $ ) -- cycle;
    \filldraw[rounded corners=10pt, fill=lightgray!20, draw=none] ( $ {\ax+1-\rd}*(X) + {\ay-\rd}*(Y) $ ) -- ( $ {\rankk+\rd}*(X) + {\ay-\rd}*(Y) $ ) -- ( $ {\rankk+\rd}*(X) + {\ay+\rd}*(Y) $ ) -- ( $ {\ax+1-\rd}*(X) + {\ay+\rd}*(Y) $ ) -- cycle;
    \filldraw[rounded corners=10pt, fill=lightgray!20, draw=none] ( $ {\ax-\rd}*(X) + {\ay+1-\rd}*(Y) $ ) -- ( $ {\ax+\rd}*(X) + {\ay+1-\rd}*(Y) $ ) -- ( $ {\ax+\rd}*(X) + {\ax+\rankk+\rd}*(Y) $ ) -- ( $ {\ax-\rd}*(X) + {\ax+\rankk+\rd}*(Y) $ ) -- cycle;
    \filldraw[rounded corners=10pt, fill=lightgray!60, draw=none] ( $ {\ax+1-\rd}*(X) + {\ay+1-\rd}*(Y) $ ) -- ( $ {\rankk+\rd}*(X) + {\ay+1-\rd}*(Y) $ ) -- ( $ {\rankk+\rd}*(X) + {\ax+\rankk+\rd}*(Y) $ ) -- ( $ {\ax+1-\rd}*(X) + {\ax+\rankk+\rd}*(Y) $ ) -- cycle;
    \filldraw[rounded corners=10pt, fill=lightgray!60, draw=none] ( $ {\ax+1-\rd}*(X) + {\ax+\rank-\rd}*(Y) $ ) -- ( $ {\rankk+\rd}*(X) + {\ax+\rank-\rd}*(Y) $ ) -- ( $ {\rankk+\rd}*(X) + {\ax+\rank+\rd}*(Y) $ ) -- ( $ {\ax+1-\rd}*(X) + {\ax+\rank+\rd}*(Y) $ ) -- cycle;
    \filldraw[rounded corners=10pt, fill=lightgray!20, draw=none] ( $ {\rankk+\rd}*(X) + {\ax+\rank+1-\rd}*(Y) $ ) -- ( $ {\rankk+\rd}*(X) + {2*\rankk+2*\rd}*(Y) $ ) -- ( $ {\ax+2-2*\rd}*(X) + {\ax+\rank+1-\rd}*(Y) $ ) -- cycle;
    \foreach \y in {1,...,\rankk} {
        \pgfmathsetmacro{\yy}{\y-1}
        \foreach \x in {0,...,\yy} {
            \coordinate (P) at ($ \x*(X) + \y*(Y) $);
            \fill (P) circle (\dotsize);
            \pgfmathtruncatemacro{\test}{\x + \y * (\rank)}
        }
    }
    \foreach \y in {1,...,\rankk} {
        \foreach \x in {\y,...,\rankk} {
            \coordinate (P) at ($ {\x}*(X) + {\y+\rankk}*(Y) $);
            \fill[lightgray] (P) circle (\dotsize);
            \pgfmathtruncatemacro{\test}{\x + (\y+\rankk) * (\rank)}
            \ifnum \test = \a
                \node[below, yshift=-1pt] at (P) {$\gamma$};
            \fi
            \ifnum \test = 78
                \node[shift={(0pt,0pt)}] at (P) {\scriptsize (B31)};
            \fi
            \ifnum \test = 83
                \node[shift={(0pt,0pt)}] at (P) {\scriptsize (B32)};
            \fi
            \ifnum \test = 84
                \node[shift={(8pt,7pt)}] at (P) {\scriptsize (B33)};
            \fi
            \ifnum \test = 86
                \node[shift={(8pt,7pt)}] at (P) {\scriptsize (B34)};
            \fi
            \ifnum \test = 102
                \node[shift={(0pt,0pt)}] at (P) {\scriptsize (B35)$^*$};
            \fi
            \ifnum \test = 111
                \node[shift={(0pt,10pt)}] at (P) {\scriptsize (B36)};
            \fi
            }
    }
    \draw[dotted] ( $ \ax*(X) + \ay*(Y) $ ) -- ( $ {\ax}*(X) + {\rank+\ax}*(Y) $ ) -- ( $ {\rank}*(X) + {\rank+\ax}*(Y) $ );
    \draw[loosely dotted] ( $ \ax*(X) + \ay*(Y) $ ) -- ( $ {\rank}*(X) + \ay*(Y) $ );
\end{tikzpicture}
\end{equation}
\medskip

\subsubsection{Type $C$} \label{subsec: type C}
Recall that $\Phi^+=\Phi_1^+ \sqcup \Phi_2^+ \sqcup \Phi_A^+$, where
\begin{align*}
    \Phi_1^+ =&\{ (i,1)=\alpha_1 + \dots + \alpha_i \, | \, 2 \leq i \leq n  \} \ \sqcup \\
        &\{ (i,j)=      \alpha_1+2\alpha_2+\cdots+2\alpha_j +\alpha_{j+1}+\cdots+\alpha_i \, | \, 2\leq  j < i \leq n \} \\
    \Phi_2^+ =&\{ (i,i)=      \alpha_1+2\alpha_2+\cdots+2\alpha_i \, | \, 1\leq  i \leq n \} \\
    \Phi_A^+ =&\{ [a,b]=\alpha_a + \dots + \alpha_b \, | \, 2\le a\le b\le n  \}
\end{align*}
and the ordering on $\Phi^+$ is as follows:
\begin{align*}
&(1,1) \prec (2,1) \prec (2,2) \prec (3,1) \prec (3,2) \prec (3,3) \prec (4,1) \prec \dots \prec (n,1) \prec \dots \prec (n,n) \\
&\prec [2,2] \prec [2,3] \prec \dots \prec [2,n] \prec [3,3] \prec \dots \prec [3,n] \prec \dots \prec [n,n]
\end{align*}

First, consider $\gamma=(i_2,i_2)\in\Phi_2^+$. Let $\beta=(i_1,j_1)\in\Phi_1^+\sqcup\Phi_2^+$, where $i_1\geq j_1$. Since $\beta\succ\gamma$ implies $i_1>i_2$, the only boundary values that need to be considered for $j_1$ are $i_2$ and $i_1$. This gives the following four cases:

\begin{multicols}{2}
\begin{itemize}
    \item[(C1)] $j_1 < i_2 < i_1$
    \item[(C2)] $j_1 = i_2 < i_1$
    \columnbreak
    \item[(C3)] $i_2 < j_1 < i_1$
    \item[(C4)] $i_2 < j_1 = i_1$
\end{itemize}
\end{multicols}

Next, keeping the same assumption on \(\gamma\), suppose that \(\beta=[a_1,b_1]\in\Phi_A^+\). As in cases (B4)--(B8) in Section~\ref{subsec: type B}, the boundary value for \(a_1\) is \(i_2+1\), while that for \(b_1\) is \(i_2\). Thus, we obtain the following cases:

\begin{multicols}{2} 
\begin{itemize}
    \item[(C5)] $a_1\leq b_1<i_2$
    \item[(C6)] $a_1\leq b_1=i_2$
    \item[(C7)] $a_1\leq i_2 < b_1$
    \columnbreak
    \item[(C8)] $a_1=i_2+1\leq b_1$
    \item[(C9)] $i_2+1< a_1 \leq b_1$
\end{itemize}
\end{multicols}

Next, let $\gamma=(i_2,j_2)\in\Phi_1^+$ and $\beta=(i_1,j_1)\in\Phi_1^+\sqcup\Phi_2^+$. The boundary values are $i_2$ for $i_1$ and $j_2,i_2,i_1$ for $j_1$, giving the following table.

\medskip
\begin{center}
\begin{tabular}{c|cc}
\hline
\diagbox{$j_1$}{$i_1$} & $i_1=i_2$ & $i_1>i_2$ \\ \hline
$j_1<j_2$ & $\beta\prec\gamma$ & (C12) \\
$j_1=j_2$ & $\beta=\gamma$ & (C13) \\
$j_2<j_1<i_2$ & (C10) & (C14) \\
$j_1=i_2$ & (C11) & (C15) \\
$i_2<j_1<i_1$ & --- & (C16) \\
$j_1=i_1>i_2$ & --- & (C17) \\ \hline
\end{tabular}
\end{center}
\medskip

\noindent
More explicitly, these cases are:

\begin{multicols}{2}
\begin{itemize}
    \item[(C10)] $j_2<j_1<i_2=i_1$
    \item[(C11)] $j_2<i_2=j_1=i_1$
    \item[(C12)] $j_1<j_2<i_2<i_1$
    \item[(C13)] $j_1=j_2<i_2<i_1$
    \columnbreak
    \item[(C14)] $j_2<j_1<i_2<i_1$
    \item[(C15)] $j_2<i_2=j_1<i_1$
    \item[(C16)] $j_2<i_2<j_1<i_1$
    \item[(C17)] $j_2<i_2<j_1=i_1$
\end{itemize}
\end{multicols}

Next, keeping the assumption $\gamma=(i_2,j_2)\in\Phi^+_1$ with $i_2>j_2$, suppose that $\beta=[a_1,b_1]\in\Phi^+_A$ with $a_1\leq b_1$. As in cases (B18)--(B30) in Section~\ref{subsec: type B}, with the roles of $i_2$ and $j_2$ interchanged, we obtain the following cases:

\begin{multicols}{2}
\begin{itemize}
    \item[(C18)] $a_1\leq b_1<j_2<i_2$
    \item[(C19)] $a_1\leq b_1=j_2<i_2$
    \item[(C20)] $a_1\leq j_2<b_1<i_2$
    \item[(C21)] $a_1\leq j_2<b_1=i_2$
    \item[(C22)] $a_1\leq j_2<i_2<b_1$
    \item[(C23)] $a_1=j_2+1\leq b_1<i_2$
    \item[(C24)] $a_1=j_2+1\leq b_1=i_2$
    \columnbreak
    \item[(C25)] $a_1=j_2+1\leq i_2<b_1$
    \item[(C26)] $j_2+1<a_1\leq b_1<i_2$
    \item[(C27)] $j_2+1<a_1\leq b_1=i_2$
    \item[(C28)] $j_2+1<a_1\leq i_2<b_1$
    \item[(C29)] $i_2+1=a_1\leq b_1$
    \item[(C30)] $i_2+1<a_1\leq b_1$
\end{itemize}
\end{multicols}

Finally, when both $\beta, \gamma \in \Phi^+_A$, we set $\beta = [a_1, b_1]$ and $\gamma = [a_2, b_2]$ with $2 \leq a_1 \leq b_1$ and $2 \leq a_2 \leq b_2$. This case reduces directly to the Type $A$ classification discussed in Section~\ref{subsec: type A}, yielding six cases corresponding to (A1)--(A6):

\begin{multicols}{2} 
\begin{itemize}
    \item[(C31)] $a_1=a_2 \leq b_2<b_1$
    \item[(C32)] $a_2 <a_1 \leq b_1 < b_2$
    \item[(C33)] $a_2 < a_1 \leq b_1=b_2$
    \columnbreak
    \item[(C34)] $a_2 <a_1 \leq b_2 < b_1$
    \item[(C35)] $a_1 = b_2+1$
    \item[(C36)] $a_1 > b_2+1$
\end{itemize}
\end{multicols}

The following two diagrams visualize the relative positions of $\beta$ with respect to a fixed $\gamma$, corresponding to the cases where $\gamma \in \Phi^+_2$ and $\gamma \in \Phi^+_1$, respectively. The case where $\gamma \in \Phi^+_A$ is omitted here, since the diagram for (C31)--(C36) is identical to that in Type~$B$ \eqref{eq:AR type B cases 3} under the natural identification of (C31)--(C36) with (B31)--(B36). 

Order-minimal cases are shaded in light gray, while the remaining cases are shaded in dark gray. An asterisk marks cases consisting entirely of minimal pairs. A dagger marks \textup{(C8)} and \textup{(C29)}. In \textup{(C8)}, $(\beta,\gamma)$ is a minimal pair precisely when $\gamma=(1,1)$; in \textup{(C29)}, it is a minimal pair precisely when $\gamma=(i_2,1)$. See Theorem~\ref{thm:main-1 type C}\textup{(1)}.

\begin{equation} \label{eq:AR type C cases 1}
\raisedeqtag{60pt}
\begin{tikzpicture} [scale=0.8]
    \def\rank{8}
    \pgfmathsetmacro{\rankk}{\rank-1}
    \pgfmathsetmacro{\rankkk}{\rank-2}
    \def\step{0.7}
    \def\height{0.6}
    \def\dotsize{2pt}
    \def\ax{3}
    \def\ay{3}
    \pgfmathtruncatemacro{\a}{\ax + \ay * (\rank)}
    \coordinate (X) at ( \step, -\height ); 
    \coordinate (Y) at ( \step,  \height ); 
    \def\rd{0.35}
    \filldraw[rounded corners=10pt, fill=lightgray!20, draw=none] ( $ {-\rd}*(X) + {\ay+1-\rd}*(Y) $ ) -- ( $ {\ax-1+\rd}*(X) + {\ay+1-\rd}*(Y) $ ) -- ( $ {\ax-1+\rd}*(X) + {\rankk+\rd}*(Y) $ ) -- ( $ {0-\rd}*(X) + {\rankk+\rd}*(Y) $ ) -- cycle;
    \filldraw[rounded corners=10pt, fill=lightgray!20, draw=none] ( $ {\ax-1+\rd}*(X) + {\rankk+1-\rd}*(Y) $ ) -- ( $ {\ax-1+\rd}*(X) + {\ax-1+\rankk+2*\rd}*(Y) $ ) -- ( $ {1-2*\rd}*(X) + {\rankk+1-\rd}*(Y) $ ) -- cycle;
    \filldraw[rounded corners=10pt, fill=lightgray!20, draw=none] ( $ {\ax-\rd}*(X) + {\ay+1-\rd}*(Y) $ ) -- ( $ {\ax+\rd}*(X) + {\ay+1-\rd}*(Y) $ ) -- ( $ {\ax+\rd}*(X) + {\rankk+\rd}*(Y) $ ) -- ( $ {\ax-\rd}*(X) + {\rankk+\rd}*(Y) $ ) -- cycle;
    \filldraw[rounded corners=10pt, fill=lightgray!20, draw=none] ( $ {\ax-\rd}*(X) + {\rankk+1-\rd}*(Y) $ ) -- ( $ {\ax+\rd}*(X) + {\rankk+1-\rd}*(Y) $ ) -- ( $ {\ax+\rd}*(X) + {\ax+\rankk+\rd}*(Y) $ ) -- ( $ {\ax-\rd}*(X) + {\ax+\rankk+\rd}*(Y) $ ) -- cycle;
    \filldraw[rounded corners=5pt, fill=lightgray!60, draw=none] ( $ {\ay+1-\rd}*(X) + {\ay+1}*(Y) $ ) -- ( $ {\rankk}*(X) + {\rankk+\rd}*(Y) $ ) -- ( $ {\rankk+\rd}*(X) + {\rankk}*(Y) $ ) -- ( $ {\ay+1}*(X) + {\ay+1-\rd}*(Y) $ ) -- cycle;
    \filldraw[rounded corners=10pt, fill=lightgray!60, draw=none] ( $ {\ax+1-\rd}*(X) + {\ay+2-2*\rd}*(Y) $ ) -- ( $ {\rankk-\ay+\ax-1+2*\rd}*(X) + {\rankk+\rd}*(Y) $ ) -- ( $ {\ax+1-\rd}*(X) + {\rankk+\rd}*(Y) $ ) -- cycle;
    \filldraw[rounded corners=10pt, fill=lightgray!60, draw=none] ( $ {\ax+1-\rd}*(X) + {\rankk+1-\rd}*(Y) $ ) -- ( $ {\rankk+\rd}*(X) + {\rankk+1-\rd}*(Y) $ ) -- ( $ {\rankk+\rd}*(X) + {\ax+\rankk+\rd}*(Y) $ ) -- ( $ {\ax+1-\rd}*(X) + {\ax+\rankk+\rd}*(Y) $ ) -- cycle;
    \filldraw[rounded corners=10pt, fill=lightgray!60, draw=none] ( $ {\ax+1-\rd}*(X) + {\ax+1+\rankk-\rd}*(Y) $ ) -- ( $ {\rankk+\rd}*(X) + {\ax+1+\rankk-\rd}*(Y) $ ) -- ( $ {\rankk+\rd}*(X) + {\ax+1+\rankk+\rd}*(Y) $ ) -- ( $ {\ax+1-\rd}*(X) + {\ax+1+\rankk+\rd}*(Y) $ ) -- cycle;
    \filldraw[rounded corners=10pt, fill=lightgray!20, draw=none] ( $ {\rankk+\rd}*(X) + {\ax+2+\rankk-\rd}*(Y) $ ) -- ( $ {\rankk+\rd}*(X) + {2*\rankk+2*\rd}*(Y) $ ) -- ( $ {\ax+2-2*\rd}*(X) + {\ax+2+\rankk-\rd}*(Y) $ ) -- cycle;
    \foreach \y in {0,...,\rankk} {
        \foreach \x in {0,...,\y} {
            \coordinate (P) at ($ \x*(X) + \y*(Y) $);
            \fill (P) circle (\dotsize);
            \pgfmathtruncatemacro{\test}{\x + \y * (\rank)}
            \ifnum \test = \a
                \node[below, yshift=-1pt] at (P) {$\gamma$};
            \fi
            \ifnum \test = 49
                \node[shift={(-8pt,-7pt)}] at (P) {\scriptsize (C1)};
            \fi
            \ifnum \test = 51
                \node[shift={(-8pt,-7pt)}] at (P) {\scriptsize (C2)};
            \fi
            \ifnum \test = 53
                \node[shift={(0pt,14pt)}] at (P) {\scriptsize (C3)};
            \fi
            \ifnum \test = 54
                \node[shift={(-16pt,0pt)}] at (P) {\scriptsize (C4)};
            \fi
        }
    }
    \foreach \y in {1,...,\rankk} {
        \foreach \x in {\y,...,\rankk} {
            \coordinate (P) at ($ {\x}*(X) + {\y+\rankk}*(Y) $);
            \fill[lightgray] (P) circle (\dotsize);
            \pgfmathtruncatemacro{\test}{\x + (\y+\rankk) * (\rank)}
            \ifnum \test = 66
                \node[shift={(0pt,10pt)}] at (P) {\scriptsize (C5)};
            \fi
            \ifnum \test = 75
                \node at (P) {\scriptsize (C6)};
            \fi
            \ifnum \test = 77
                \node[shift={(8pt,-7pt)}] at (P) {\scriptsize (C7)};
            \fi
            \ifnum \test = 93
                \node[shift={(8pt,-7pt)}] at (P) {\scriptsize (C8)$^\dagger$};
            \fi
            \ifnum \test = 102
                \node[shift={(16pt,0pt)}] at (P) {\scriptsize (C9)};
            \fi
            }
    }
    \draw[dotted] ( $ \ax*(X) + \ay*(Y) $ ) -- ( $ {\ax}*(X) + {\rank+\ax}*(Y) $ ) -- ( $ {\rank}*(X) + {\rank+\ax}*(Y) $ );
\end{tikzpicture}
\end{equation}

\begin{equation} \label{eq:AR type C cases 2}
\raisedeqtag{60pt}
\begin{tikzpicture} [scale=0.8]
    \def\rank{8}
    \pgfmathsetmacro{\rankk}{\rank-1}
    \pgfmathsetmacro{\rankkk}{\rank-2}
    \def\step{0.7}
    \def\height{0.6}
    \def\dotsize{2pt}
    \def\ax{2}
    \def\ay{5}
    \pgfmathtruncatemacro{\a}{\ax + \ay * (\rank)}
    \coordinate (X) at ( \step, -\height ); 
    \coordinate (Y) at ( \step,  \height ); 
    \def\rd{0.35}
    \filldraw[rounded corners=10pt, fill=lightgray!20, draw=none] ( $ {-\rd}*(X) + {\ay+1-\rd}*(Y) $ ) -- ( $ {\ax-1+\rd}*(X) + {\ay+1-\rd}*(Y) $ ) -- ( $ {\ax-1+\rd}*(X) + {\rankk+\rd}*(Y) $ ) -- ( $ {0-\rd}*(X) + {\rankk+\rd}*(Y) $ ) -- cycle;
    \filldraw[rounded corners=10pt, fill=lightgray!20, draw=none] ( $ {\ax-1+\rd}*(X) + {\rankk+1-\rd}*(Y) $ ) -- ( $ {\ax-1+\rd}*(X) + {\ax-1+\rankk+2*\rd}*(Y) $ ) -- ( $ {1-2*\rd}*(X) + {\rankk+1-\rd}*(Y) $ ) -- cycle;
    \filldraw[rounded corners=10pt, fill=lightgray!20, draw=none] ( $ {\ax-\rd}*(X) + {\ay+1-\rd}*(Y) $ ) -- ( $ {\ax+\rd}*(X) + {\ay+1-\rd}*(Y) $ ) -- ( $ {\ax+\rd}*(X) + {\rankk+\rd}*(Y) $ ) -- ( $ {\ax-\rd}*(X) + {\rankk+\rd}*(Y) $ ) -- cycle;
    \filldraw[rounded corners=10pt, fill=lightgray!20, draw=none] ( $ {\ax-\rd}*(X) + {\rankk+1-\rd}*(Y) $ ) -- ( $ {\ax+\rd}*(X) + {\rankk+1-\rd}*(Y) $ ) -- ( $ {\ax+\rd}*(X) + {\ax+\rankk+\rd}*(Y) $ ) -- ( $ {\ax-\rd}*(X) + {\ax+\rankk+\rd}*(Y) $ ) -- cycle;
    %
    \filldraw[rounded corners=10pt, fill=lightgray!20, draw=none] ( $ {\ax+1-\rd}*(X) + {\ay-\rd}*(Y) $ ) -- ( $ {\ay-1+\rd}*(X) + {\ay-\rd}*(Y) $ ) -- ( $ {\ay-1+\rd}*(X) + {\ay+\rd}*(Y) $ ) -- ( $ {\ax+1-\rd}*(X) + {\ay+\rd}*(Y) $ ) -- cycle;
    \filldraw[rounded corners=10pt, fill=lightgray!60, draw=none] ( $ {\ax+1-\rd}*(X) + {\ay+1-\rd}*(Y) $ ) -- ( $ {\ay-1+\rd}*(X) + {\ay+1-\rd}*(Y) $ ) -- ( $ {\ay-1+\rd}*(X) + {\rankk+\rd}*(Y) $ ) -- ( $ {\ax+1-\rd}*(X) + {\rankk+\rd}*(Y) $ ) -- cycle;
    \filldraw[rounded corners=10pt, fill=lightgray!60, draw=none] ( $ {\ax+1-\rd}*(X) + {\rankk+1-\rd}*(Y) $ ) -- ( $ {\ay-1+\rd}*(X) + {\rankk+1-\rd}*(Y) $ ) -- ( $ {\ay-1+\rd}*(X) + {\ax+\rankk+\rd}*(Y) $ ) -- ( $ {\ax+1-\rd}*(X) + {\ax+\rankk+\rd}*(Y) $ ) -- cycle;
    \filldraw[rounded corners=10pt, fill=lightgray!60, draw=none] ( $ {\ax+1-\rd}*(X) + {\ax+1+\rankk-\rd}*(Y) $ ) -- ( $ {\ay-1+\rd}*(X) + {\ax+1+\rankk-\rd}*(Y) $ ) -- ( $ {\ay-1+\rd}*(X) + {\ax+1+\rankk+\rd}*(Y) $ ) -- ( $ {\ax+1-\rd}*(X) + {\ax+1+\rankk+\rd}*(Y) $ ) -- cycle;
    \filldraw[rounded corners=10pt, fill=lightgray!20, draw=none] ( $ {\ay-1+\rd}*(X) + {\ay-1+\rankk-\rd}*(Y) $ ) -- ( $ {\ay-1+\rd}*(X) + {\ay-1+\rankk+2*\rd}*(Y) $ ) -- ( $ {\ay-1-2*\rd}*(X) + {\ay-1+\rankk-\rd}*(Y) $ ) -- cycle;
    \filldraw[fill=lightgray!20, draw=none] ( $ {\ay}*(X) + {\ay}*(Y) $ ) circle (\rd) ;
    \filldraw[rounded corners=10pt, fill=lightgray!60, draw=none] ( $ {\ay-\rd}*(X) + {\ay+1-\rd}*(Y) $ ) -- ( $ {\ay+\rd}*(X) + {\ay+1-\rd}*(Y) $ ) -- ( $ {\ay+\rd}*(X) + {\rankk+\rd}*(Y) $ ) -- ( $ {\ay-\rd}*(X) + {\rankk+\rd}*(Y) $ ) -- cycle;
    \filldraw[rounded corners=10pt, fill=lightgray!60, draw=none] ( $ {\ay-\rd}*(X) + {\rankk+1-\rd}*(Y) $ ) -- ( $ {\ay+\rd}*(X) + {\rankk+1-\rd}*(Y) $ ) -- ( $ {\ay+\rd}*(X) + {\ax+\rankk+\rd}*(Y) $ ) -- ( $ {\ay-\rd}*(X) + {\ax+\rankk+\rd}*(Y) $ ) -- cycle;
    \filldraw[fill=lightgray!60, draw=none] ( $ {\ay}*(X) + {\ax+1+\rankk}*(Y) $ ) circle (\rd) ;
    \filldraw[rounded corners=10pt, fill=lightgray!20, draw=none] ( $ {\ay-\rd}*(X) + {\ax+2+\rankk-\rd}*(Y) $ ) -- ( $ {\ay+\rd}*(X) + {\ax+2+\rankk-\rd}*(Y) $ ) -- ( $ {\ay+\rd}*(X) + {\ay+\rankk+\rd}*(Y) $ ) -- ( $ {\ay-\rd}*(X) + {\ay+\rankk+\rd}*(Y) $ ) -- cycle;
    \filldraw[rounded corners=5pt, fill=lightgray!60, draw=none] ( $ {\ay+1-\rd}*(X) + {\ay+1}*(Y) $ ) -- ( $ {\rankk}*(X) + {\rankk+\rd}*(Y) $ ) -- ( $ {\rankk+\rd}*(X) + {\rankk}*(Y) $ ) -- ( $ {\ay+1}*(X) + {\ay+1-\rd}*(Y) $ ) -- cycle;
    \filldraw[rounded corners=10pt, fill=lightgray!60, draw=none] ( $ {\ay+1-\rd}*(X) + {\ay+2-2*\rd}*(Y) $ ) -- ( $ {\rankk-1+2*\rd}*(X) + {\rankk+\rd}*(Y) $ ) -- ( $ {\ay+1-\rd}*(X) + {\rankk+\rd}*(Y) $ ) -- cycle;
    \filldraw[rounded corners=10pt, fill=lightgray!60, draw=none] ( $ {\ay+1-\rd}*(X) + {\rankk+1-\rd}*(Y) $ ) -- ( $ {\rankk+\rd}*(X) + {\rankk+1-\rd}*(Y) $ ) -- ( $ {\rankk+\rd}*(X) + {\ax+\rankk+\rd}*(Y) $ ) -- ( $ {\ay+1-\rd}*(X) + {\ax+\rankk+\rd}*(Y) $ ) -- cycle;
    \filldraw[rounded corners=10pt, fill=lightgray!60, draw=none] ( $ {\ay+1-\rd}*(X) + {\ax+1+\rankk-\rd}*(Y) $ ) -- ( $ {\rankk+\rd}*(X) + {\ax+1+\rankk-\rd}*(Y) $ ) -- ( $ {\rankk+\rd}*(X) + {\ax+1+\rankk+\rd}*(Y) $ ) -- ( $ {\ay+1-\rd}*(X) + {\ax+1+\rankk+\rd}*(Y) $ ) -- cycle;
    \filldraw[rounded corners=10pt, fill=lightgray!60, draw=none] ( $ {\ay+1-\rd}*(X) + {\ax+2+\rankk-\rd}*(Y) $ ) -- ( $ {\rankk+\rd}*(X) + {\ax+2+\rankk-\rd}*(Y) $ ) -- ( $ {\rankk+\rd}*(X) + {\ay+\rankk+\rd}*(Y) $ ) -- ( $ {\ay+1-\rd}*(X) + {\ay+\rankk+\rd}*(Y) $ ) -- cycle;
    \filldraw[rounded corners=10pt, fill=lightgray!60, draw=none] ( $ {\ay+1-\rd}*(X) + {\ay+1+\rankk-\rd}*(Y) $ ) -- ( $ {\rankk+\rd}*(X) + {\ay+1+\rankk-\rd}*(Y) $ ) -- ( $ {\rankk+\rd}*(X) + {\ay+1+\rankk+\rd}*(Y) $ ) -- ( $ {\ay+1-\rd}*(X) + {\ay+1+\rankk+\rd}*(Y) $ ) -- cycle;
    \filldraw[rounded corners=10pt, fill=lightgray!20, draw=none] ( $ {\rankk+\rd}*(X) + {\ay+2+\rankk-\rd}*(Y) $ ) -- ( $ {\rankk+\rd}*(X) + {2*\rankk+2*\rd}*(Y) $ ) -- ( $ {\ay+2-2*\rd}*(X) + {\ay+2+\rankk-\rd}*(Y) $ ) -- cycle;
    \foreach \y in {0,...,\rankk} {
        \foreach \x in {0,...,\y} {
            \coordinate (P) at ($ \x*(X) + \y*(Y) $);
            \fill (P) circle (\dotsize);
            \pgfmathtruncatemacro{\test}{\x + \y * (\rank)}
            \ifnum \test = \a
                \node[below, yshift=-1pt] at (P) {$\gamma$};
            \fi
            \ifnum \test = 43
                \node[shift={(8pt,-7pt)}] at (P) {\scriptsize (C10)};
            \fi
            \ifnum \test = 45
                \node[shift={(12pt,0pt)}] at (P) {\scriptsize (C11)};
            \fi
            \ifnum \test = 48
                \node[shift={(16pt,0pt)}] at (P) {\scriptsize (C12)};
            \fi
            \ifnum \test = 50
                \node[shift={(8pt,7pt)}] at (P) {\scriptsize (C13)};
            \fi
            \ifnum \test = 51
                \node[shift={(16pt,0pt)}] at (P) {\scriptsize (C14)};
            \fi
            \ifnum \test = 53
                \node[shift={(8pt,7pt)}] at (P) {\scriptsize (C15)};
            \fi
            \ifnum \test = 54
                \node[shift={(16pt,0pt)}] at (P) {\scriptsize (C17)};
            \fi
            \ifnum \test = 62
                \node[shift={(12pt,0pt)}] at (P) {\scriptsize (C16)};
            \fi
        }
    }
    \foreach \y in {1,...,\rankk} {
        \foreach \x in {\y,...,\rankk} {
            \coordinate (P) at ($ {\x}*(X) + {\y+\rankk}*(Y) $);
            \fill[lightgray] (P) circle (\dotsize);
            \pgfmathtruncatemacro{\test}{\x + (\y+\rankk) * (\rank)}
            \ifnum \test = 65
                \node[shift={(0pt,0pt)}] at (P) {\scriptsize (C18)};
            \fi
            \ifnum \test = 66
                \node[shift={(8pt,7pt)}] at (P) {\scriptsize (C19)};
            \fi
            \ifnum \test = 67
                \node[shift={(16pt,0pt)}] at (P) {\scriptsize (C20)};
            \fi
            \ifnum \test = 69
                \node[shift={(8pt,7pt)}] at (P) {\scriptsize (C21)};
            \fi
            \ifnum \test = 70
                \node[shift={(16pt,0pt)}] at (P) {\scriptsize (C22)};
            \fi
            \ifnum \test = 83
                \node[shift={(8pt,-7pt)}] at (P) {\scriptsize (C23)$^*$};
            \fi
            \ifnum \test = 85
                \node[shift={(0pt,0pt)}] at (P) {\scriptsize (C24)$^*$};
            \fi
            \ifnum \test = 86
                \node[shift={(8pt,-7pt)}] at (P) {\scriptsize (C25)};
            \fi
            \ifnum \test = 92
                \node[shift={(0pt,0pt)}] at (P) {\scriptsize (C26)};
            \fi
            \ifnum \test = 93
                \node[shift={(8pt,7pt)}] at (P) {\scriptsize (C27)};
            \fi
            \ifnum \test = 94
                \node[shift={(16pt,0pt)}] at (P) {\scriptsize (C28)};
            \fi
            \ifnum \test = 110
                \node[shift={(8pt,-7pt)}] at (P) {\scriptsize (C29)$^\dagger$};
            \fi
            \ifnum \test = 119
                \node[shift={(0pt,0pt)}] at (P) {\scriptsize (C30)};
            \fi
            }
    }
    \draw[dotted] ( $ \ax*(X) + \ay*(Y) $ ) -- ( $ {\ax}*(X) + {\rank+\ax}*(Y) $ ) -- ( $ {\rank}*(X) + {\rank+\ax}*(Y) $ );
    \draw[loosely dotted] ( $ \ax*(X) + \ay*(Y) $ ) -- ( $ {\ay}*(X) + \ay*(Y) $ ) -- ( $ {\ay}*(X) + {\ay+\rank}*(Y) $ ) -- ( $ {\rank}*(X) + {\ay+\rank}*(Y) $ );
\end{tikzpicture}
\end{equation}

\subsubsection{Type $D$} \label{subsec: type D}
Recall that $\Phi^+=\Phi_1^+ \sqcup \Phi_A^+$, where
\begin{align*}
    \Phi_1^+ =&\{ (2,1) = \alpha_1 \} \sqcup \{ (i,1)=\alpha_1 + \alpha_3 + \dots + \alpha_i \, | \,  3 \leq i \leq n   \} \ \sqcup \\
        &\{ (i,j)=      \alpha_1+\alpha_2+2\alpha_3+\cdots+2\alpha_j +\alpha_{j+1}+\cdots+\alpha_i \, | \, 2\leq j < i \leq n \} \\
    \Phi_A^+ =&\{ [i,j]=\alpha_i + \dots + \alpha_j \, | \, 2\le i\le j\le n  \}
\end{align*}
and the ordering on $\Phi^+$ is as follows:
\begin{align*}
&(2,1) \prec (3,1) \prec (3,2) \prec (4,1) \prec (4,2) \prec (4,3) \prec (5,1) \prec \dots \prec (n,1) \prec \dots \prec (n,n-1) \\
&\prec [2,2] \prec [2,3] \prec \dots \prec [2,n] \prec [3,3] \prec \dots \prec [3,n] \prec \dots \prec [n,n]
\end{align*}

For $\beta=(i_1,j_1)\succ\gamma=(i_2,j_2)$ in $\Phi_1^+$, the boundary values are $i_2$ for $i_1$ and $j_2,i_2$ for $j_1$. The resulting cases are listed in the following table.

\medskip
\begin{center}
\begin{tabular}{c|cc}
\hline
\diagbox{$j_1$}{$i_1$} & $i_1 = i_2$ & $i_1 > i_2$ \\ \hline
$j_1 < j_2$         & $\beta\prec \gamma$        & (D2)           \\
$j_1 = j_2$         & $\beta = \gamma$        & (D3)           \\
$j_2 < j_1 < i_2$   & (D1)        & (D4)           \\
$j_1 = i_2$         & ---             & (D5)        \\
$j_1 > i_2$         & ---        & (D6)        \\ \hline
\end{tabular}
\end{center}
\medskip

\noindent
More explicitly, these cases are:

\begin{multicols}{2} 
\begin{itemize}
    \item[(D1)] $j_2<j_1<i_2=i_1$
    \item[(D2)] $j_1<j_2<i_2<i_1$
    \item[(D3)] $j_1=j_2<i_2<i_1$
    \columnbreak
    \item[(D4)] $j_2<j_1<i_2<i_1$
    \item[(D5)] $j_2<j_1=i_2<i_1$
    \item[(D6)] $j_2<i_2<j_1<i_1$
\end{itemize}
\end{multicols}

Next, suppose that $\gamma\in\Phi^+_1$ and $\beta\in\Phi^+_A$, and write $\beta=[a_1,b_1]\succ\gamma=(i_2,j_2)$, where $2\leq a_1\leq b_1$ and $i_2>j_2$. As in cases (C18)--(C30) in Section~\ref{subsec: type C}, we obtain the following cases:

\begin{multicols}{2} 
\begin{itemize}
    \item[(D7)] $a_1\leq b_1<j_2<i_2$
    \item[(D8)] $a_1\leq b_1=j_2<i_2$
    \item[(D9)] $a_1\leq j_2<b_1<i_2$
    \item[(D10)] $a_1\leq j_2<b_1=i_2$
    \item[(D11)] $a_1\leq j_2<i_2<b_1$
    \item[(D12)] $a_1=j_2+1\leq b_1 < i_2$
    \item[(D13)] $a_1=j_2+1\leq b_1 = i_2$
    \columnbreak
    \item[(D14)] $a_1=j_2+1\leq i_2 < b_1$
    \item[(D15)] $j_2+1< a_1 \leq b_1 <i_2$
    \item[(D16)] $j_2+1< a_1 \leq b_1 =i_2$
    \item[(D17)] $j_2+1< a_1 \leq i_2 <b_1$
    \item[(D18)] $i_2+1=a_1\leq b_1$
    \item[(D19)] $i_2+1<a_1\leq b_1$
\end{itemize}
\end{multicols}

    
    

Finally, when both $\beta, \gamma \in \Phi^+_A$, we set $\beta = [a_1, b_1]$ and $\gamma = [a_2, b_2]$ with $2 \leq a_1 \leq b_1 $ and $2 \leq a_2 \leq b_2 $. This case reduces to the Type $A$ classification discussed in Section~\ref{subsec: type A}, yielding the following cases:
\begin{multicols}{2} 
\begin{itemize}
    \item[(D20)] $a_1=a_2 \leq b_2<b_1$
    \item[(D21)] $a_2 <a_1 \leq b_1 < b_2$
    \item[(D22)] $a_2 < a_1 \leq b_1=b_2$
    \columnbreak
    \item[(D23)] $a_2 <a_1 \leq b_2 < b_1$
    \item[(D24)] $a_1 = b_2+1$
    \item[(D25)] $a_1 > b_2+1$
\end{itemize}
\end{multicols}

The following diagram visualizes the relative positions of $\beta$ with respect to a fixed $\gamma\in\Phi^+_1$. The case where $\gamma \in \Phi^+_A$ is omitted here, since the diagram for (D20)--(D25) is identical to that in Type~$B$ \eqref{eq:AR type B cases 3} under the natural identification of (D20)--(D25) with (B31)--(B36). 

Order-minimal cases are shaded in light gray, while the remaining cases are shaded in dark gray. An asterisk marks cases consisting entirely of minimal pairs. The dagger marks \textup{(D18)}, where $(\beta,\gamma)$ is a minimal pair precisely when $\gamma=(i_2,1)$; see Theorem~\ref{thm:main-1 type D}\textup{(1)}.


\begin{equation*} 
\begin{tikzpicture} [scale=0.8]
    \def\rank{8}
    \pgfmathsetmacro{\rankk}{\rank-1}
    \pgfmathsetmacro{\rankkk}{\rank-2}
    \def\step{0.7}
    \def\height{0.6}
    \def\dotsize{2pt}
    \def\ax{2}
    \def\ay{5}
    \pgfmathtruncatemacro{\a}{\ax + \ay * (\rank)}
    \coordinate (X) at ( \step, -\height ); 
    \coordinate (Y) at ( \step,  \height ); 
    \def\rd{0.35}
    \filldraw[rounded corners=10pt, fill=lightgray!20, draw=none] ( $ {-\rd}*(X) + {\ay+1-\rd}*(Y) $ ) -- ( $ {\ax-1+\rd}*(X) + {\ay+1-\rd}*(Y) $ ) -- ( $ {\ax-1+\rd}*(X) + {\rankk+\rd}*(Y) $ ) -- ( $ {0-\rd}*(X) + {\rankk+\rd}*(Y) $ ) -- cycle;
    \filldraw[rounded corners=10pt, fill=lightgray!20, draw=none] ( $ {\ax-1+\rd}*(X) + {\rankk+1-\rd}*(Y) $ ) -- ( $ {\ax-1+\rd}*(X) + {\ax-1+\rankk+2*\rd}*(Y) $ ) -- ( $ {1-2*\rd}*(X) + {\rankk+1-\rd}*(Y) $ ) -- cycle;
    \filldraw[rounded corners=10pt, fill=lightgray!20, draw=none] ( $ {\ax-\rd}*(X) + {\ay+1-\rd}*(Y) $ ) -- ( $ {\ax+\rd}*(X) + {\ay+1-\rd}*(Y) $ ) -- ( $ {\ax+\rd}*(X) + {\rankk+\rd}*(Y) $ ) -- ( $ {\ax-\rd}*(X) + {\rankk+\rd}*(Y) $ ) -- cycle;
    \filldraw[rounded corners=10pt, fill=lightgray!20, draw=none] ( $ {\ax-\rd}*(X) + {\rankk+1-\rd}*(Y) $ ) -- ( $ {\ax+\rd}*(X) + {\rankk+1-\rd}*(Y) $ ) -- ( $ {\ax+\rd}*(X) + {\ax+\rankk+\rd}*(Y) $ ) -- ( $ {\ax-\rd}*(X) + {\ax+\rankk+\rd}*(Y) $ ) -- cycle;
    \filldraw[rounded corners=10pt, fill=lightgray!20, draw=none] ( $ {\ax+1-\rd}*(X) + {\ay-\rd}*(Y) $ ) -- ( $ {\ay-1+\rd}*(X) + {\ay-\rd}*(Y) $ ) -- ( $ {\ay-1+\rd}*(X) + {\ay+\rd}*(Y) $ ) -- ( $ {\ax+1-\rd}*(X) + {\ay+\rd}*(Y) $ ) -- cycle;
    \filldraw[rounded corners=10pt, fill=lightgray!60, draw=none] ( $ {\ax+1-\rd}*(X) + {\ay+1-\rd}*(Y) $ ) -- ( $ {\ay-1+\rd}*(X) + {\ay+1-\rd}*(Y) $ ) -- ( $ {\ay-1+\rd}*(X) + {\rankk+\rd}*(Y) $ ) -- ( $ {\ax+1-\rd}*(X) + {\rankk+\rd}*(Y) $ ) -- cycle;
    \filldraw[rounded corners=10pt, fill=lightgray!60, draw=none] ( $ {\ax+1-\rd}*(X) + {\rankk+1-\rd}*(Y) $ ) -- ( $ {\ay-1+\rd}*(X) + {\rankk+1-\rd}*(Y) $ ) -- ( $ {\ay-1+\rd}*(X) + {\ax+\rankk+\rd}*(Y) $ ) -- ( $ {\ax+1-\rd}*(X) + {\ax+\rankk+\rd}*(Y) $ ) -- cycle;
    \filldraw[rounded corners=10pt, fill=lightgray!60, draw=none] ( $ {\ax+1-\rd}*(X) + {\ax+1+\rankk-\rd}*(Y) $ ) -- ( $ {\ay-1+\rd}*(X) + {\ax+1+\rankk-\rd}*(Y) $ ) -- ( $ {\ay-1+\rd}*(X) + {\ax+1+\rankk+\rd}*(Y) $ ) -- ( $ {\ax+1-\rd}*(X) + {\ax+1+\rankk+\rd}*(Y) $ ) -- cycle;
    \filldraw[rounded corners=10pt, fill=lightgray!20, draw=none] ( $ {\ay-1+\rd}*(X) + {\ay-1+\rankk-\rd}*(Y) $ ) -- ( $ {\ay-1+\rd}*(X) + {\ay-1+\rankk+2*\rd}*(Y) $ ) -- ( $ {\ay-1-2*\rd}*(X) + {\ay-1+\rankk-\rd}*(Y) $ ) -- cycle;
    \filldraw[rounded corners=10pt, fill=lightgray!20, draw=none] ( $ {\ay-\rd}*(X) + {\ay+1-\rd}*(Y) $ ) -- ( $ {\ay+\rd}*(X) + {\ay+1-\rd}*(Y) $ ) -- ( $ {\ay+\rd}*(X) + {\rankk+\rd}*(Y) $ ) -- ( $ {\ay-\rd}*(X) + {\rankk+\rd}*(Y) $ ) -- cycle;
    \filldraw[rounded corners=10pt, fill=lightgray!20, draw=none] ( $ {\ay-\rd}*(X) + {\rankk+1-\rd}*(Y) $ ) -- ( $ {\ay+\rd}*(X) + {\rankk+1-\rd}*(Y) $ ) -- ( $ {\ay+\rd}*(X) + {\ax+\rankk+\rd}*(Y) $ ) -- ( $ {\ay-\rd}*(X) + {\ax+\rankk+\rd}*(Y) $ ) -- cycle;
    \filldraw[fill=lightgray!20, draw=none] ( $ {\ay}*(X) + {\ax+1+\rankk}*(Y) $ ) circle (\rd) ;
    \filldraw[rounded corners=10pt, fill=lightgray!20, draw=none] ( $ {\ay-\rd}*(X) + {\ax+2+\rankk-\rd}*(Y) $ ) -- ( $ {\ay+\rd}*(X) + {\ax+2+\rankk-\rd}*(Y) $ ) -- ( $ {\ay+\rd}*(X) + {\ay+\rankk+\rd}*(Y) $ ) -- ( $ {\ay-\rd}*(X) + {\ay+\rankk+\rd}*(Y) $ ) -- cycle;
    \filldraw[rounded corners=10pt, fill=lightgray!60, draw=none] ( $ {\ay+1-\rd}*(X) + {\ay+2-2*\rd}*(Y) $ ) -- ( $ {\rankk-1+2*\rd}*(X) + {\rankk+\rd}*(Y) $ ) -- ( $ {\ay+1-\rd}*(X) + {\rankk+\rd}*(Y) $ ) -- cycle;
    \filldraw[rounded corners=10pt, fill=lightgray!60, draw=none] ( $ {\ay+1-\rd}*(X) + {\rankk+1-\rd}*(Y) $ ) -- ( $ {\rankk+\rd}*(X) + {\rankk+1-\rd}*(Y) $ ) -- ( $ {\rankk+\rd}*(X) + {\ax+\rankk+\rd}*(Y) $ ) -- ( $ {\ay+1-\rd}*(X) + {\ax+\rankk+\rd}*(Y) $ ) -- cycle;
    \filldraw[rounded corners=10pt, fill=lightgray!60, draw=none] ( $ {\ay+1-\rd}*(X) + {\ax+1+\rankk-\rd}*(Y) $ ) -- ( $ {\rankk+\rd}*(X) + {\ax+1+\rankk-\rd}*(Y) $ ) -- ( $ {\rankk+\rd}*(X) + {\ax+1+\rankk+\rd}*(Y) $ ) -- ( $ {\ay+1-\rd}*(X) + {\ax+1+\rankk+\rd}*(Y) $ ) -- cycle;
    \filldraw[rounded corners=10pt, fill=lightgray!60, draw=none] ( $ {\ay+1-\rd}*(X) + {\ax+2+\rankk-\rd}*(Y) $ ) -- ( $ {\rankk+\rd}*(X) + {\ax+2+\rankk-\rd}*(Y) $ ) -- ( $ {\rankk+\rd}*(X) + {\ay+\rankk+\rd}*(Y) $ ) -- ( $ {\ay+1-\rd}*(X) + {\ay+\rankk+\rd}*(Y) $ ) -- cycle;
    \filldraw[rounded corners=10pt, fill=lightgray!60, draw=none] ( $ {\ay+1-\rd}*(X) + {\ay+1+\rankk-\rd}*(Y) $ ) -- ( $ {\rankk+\rd}*(X) + {\ay+1+\rankk-\rd}*(Y) $ ) -- ( $ {\rankk+\rd}*(X) + {\ay+1+\rankk+\rd}*(Y) $ ) -- ( $ {\ay+1-\rd}*(X) + {\ay+1+\rankk+\rd}*(Y) $ ) -- cycle;
    \filldraw[rounded corners=10pt, fill=lightgray!20, draw=none] ( $ {\rankk+\rd}*(X) + {\ay+2+\rankk-\rd}*(Y) $ ) -- ( $ {\rankk+\rd}*(X) + {2*\rankk+2*\rd}*(Y) $ ) -- ( $ {\ay+2-2*\rd}*(X) + {\ay+2+\rankk-\rd}*(Y) $ ) -- cycle;
    \foreach \y in {1,...,\rankk} {
        \pgfmathsetmacro{\yy}{\y-1}
        \foreach \x in {0,...,\yy} {
            \coordinate (P) at ($ \x*(X) + \y*(Y) $);
            \fill (P) circle (\dotsize);
            \pgfmathtruncatemacro{\test}{\x + \y * (\rank)}
            \ifnum \test = \a
                \node[below, yshift=-1pt] at (P) {$\gamma$};
            \fi
            \ifnum \test = 43
                \node[shift={(8pt,-7pt)}] at (P) {\scriptsize (D1)};
            \fi
            \ifnum \test = 48
                \node[shift={(16pt,0pt)}] at (P) {\scriptsize (D2)};
            \fi
            \ifnum \test = 50
                \node[shift={(8pt,7pt)}] at (P) {\scriptsize (D3)};
            \fi
            \ifnum \test = 51
                \node[shift={(16pt,0pt)}] at (P) {\scriptsize (D4)};
            \fi
            \ifnum \test = 53
                \node[shift={(8pt,7pt)}] at (P) {\scriptsize (D5)};
            \fi
            \ifnum \test = 62
                \node[shift={(12pt,0pt)}] at (P) {\scriptsize (D6)};
            \fi
        }
    }
    \foreach \y in {1,...,\rankk} {
        \foreach \x in {\y,...,\rankk} {
            \coordinate (P) at ($ {\x}*(X) + {\y+\rankk}*(Y) $);
            \fill[lightgray] (P) circle (\dotsize);
            \pgfmathtruncatemacro{\test}{\x + (\y+\rankk) * (\rank)}
            \ifnum \test = 65
                \node[shift={(0pt,0pt)}] at (P) {\scriptsize (D7)};
            \fi
            \ifnum \test = 66
                \node[shift={(8pt,7pt)}] at (P) {\scriptsize (D8)};
            \fi
            \ifnum \test = 67
                \node[shift={(16pt,0pt)}] at (P) {\scriptsize (D9)};
            \fi
            \ifnum \test = 69
                \node[shift={(8pt,7pt)}] at (P) {\scriptsize (D10)};
            \fi
            \ifnum \test = 70
                \node[shift={(16pt,0pt)}] at (P) {\scriptsize (D11)};
            \fi
            \ifnum \test = 83
                \node[shift={(8pt,-7pt)}] at (P) {\scriptsize (D12)$^*$};
            \fi
            \ifnum \test = 85
                \node[shift={(0pt,0pt)}] at (P) {\scriptsize (D13)};
            \fi
            \ifnum \test = 86
                \node[shift={(8pt,-7pt)}] at (P) {\scriptsize (D14)};
            \fi
            \ifnum \test = 92
                \node[shift={(0pt,0pt)}] at (P) {\scriptsize (D15)};
            \fi
            \ifnum \test = 93
                \node[shift={(8pt,7pt)}] at (P) {\scriptsize (D16)};
            \fi
            \ifnum \test = 94
                \node[shift={(16pt,0pt)}] at (P) {\scriptsize (D17)};
            \fi
            \ifnum \test = 110
                \node[shift={(8pt,-7pt)}] at (P) {\scriptsize (D18)$^\dagger$};
            \fi
            \ifnum \test = 119
                \node[shift={(0pt,0pt)}] at (P) {\scriptsize (D19)};
            \fi
            }
    }
    \draw[dotted] ( $ \ax*(X) + \ay*(Y) $ ) -- ( $ {\ax}*(X) + {\rank+\ax}*(Y) $ ) -- ( $ {\rank}*(X) + {\rank+\ax}*(Y) $ );
    \draw[loosely dotted] ( $ \ax*(X) + \ay*(Y) $ ) -- ( $ {\ay}*(X) + \ay*(Y) $ ) -- ( $ {\ay}*(X) + {\ay+\rank}*(Y) $ ) -- ( $ {\rank}*(X) + {\ay+\rank}*(Y) $ );
\end{tikzpicture}
\end{equation*}

The exhaustive case-by-case analyses in Types $A$, $B$, $C$, and $D$ show that every pair $\beta\succ\gamma$ belongs to a unique configuration listed above. This completes the proof of Proposition~\ref{prop: classification length two}.

\subsection{Resolutions for arbitrary pairs $(\beta,\gamma)$} \label{subsec: exact resolution}
We obtain the required resolutions by transporting the fundamental exact sequences of Section~\ref{sec:5} along the reflection blocks described below. These blocks send the endpoints of a fundamental representative to those of $(\beta,\gamma)$ in decreasing order, with coincident endpoints moved together. The reflection formulas of Section~\ref{subsec:cuspidal-modules-reflection}, together with the exact monoidal equivalences of Theorem~\ref{thm:KKOP-reflection-functors}, ensure that this transport preserves exactness. The resolutions in the three exceptional cases of type $B$, \textup{(B17), (B22), and (B25)}, involve additional extension modules, which are constructed in the type $B$ subsection.

The type $A$ resolutions were previously obtained in \cite[Proposition~4.3]{KKK18}. For completeness, we give a proof using reflection functors.

\subsubsection{Type $A$}\label{subsec: exact type A}
Recall that (A1)--(A6) are the cases introduced in Section~\ref{subsec: type A}.

\begin{thm}[{\cite[Proposition~4.3]{KKK18}}]
\label{thm:main-1 type A}
Suppose that $\g=A_n$. Write $\beta=[a_1,b_1]$ and $\gamma=[a_2,b_2]$. Then we have the following exact sequences:

\begin{itemize}
\item[(1)] In case \emph{(A5)}, we have
\begin{equation*}
0\longrightarrow qL(\beta+\gamma)\longrightarrow L(\beta)\circ L(\gamma)\longrightarrow L(\beta,\gamma)\longrightarrow0,
\end{equation*}
where the corresponding roots are given in the following table. In this case, $(\beta,\gamma)$ is a minimal pair.

\medskip
\begin{center}
\small
\setlength{\tabcolsep}{4pt}
\renewcommand{\arraystretch}{1.2}
\begin{tabular}{c|c|c|c|c}
\hline
Case & $\beta$ & $\gamma$ & Condition & $\beta+\gamma$ \ \\ \hline
\emph{(A5)} & $[a_1,b_1]$ & $[a_2,b_2]$ & $a_1=b_2+1$ & $[a_2,b_1]$ \ \\ \hline
\end{tabular}
\end{center}
\medskip

\item[(2)] For case \emph{(A4)}, we have
\begin{equation*}
0\longrightarrow qL(\delta)\circ L(\zeta)\longrightarrow L(\beta)\circ L(\gamma)\longrightarrow L(\beta,\gamma)\longrightarrow0,
\end{equation*}
where the corresponding roots are given in the following table.

\medskip
\begin{center}
\small
\setlength{\tabcolsep}{4pt}
\renewcommand{\arraystretch}{1.2}
\begin{tabular}{c|c|c|c|c}
\hline
Case & $\beta$ & $\gamma$ & Condition & $(\delta,\zeta)$ \ \\ \hline
\emph{(A4)} & $[a_1,b_1]$ & $[a_2,b_2]$ & $a_2<a_1\leq b_2<b_1$ & $([a_1,b_2],[a_2,b_1])$ \ \\ \hline
\end{tabular}
\end{center}
\medskip

\item[(3)] In all other cases, $(\beta,\gamma)$ is order-minimal, and we have
\begin{equation*}
L(\beta,\gamma)\cong L(\beta)\circ L(\gamma).
\end{equation*}
\end{itemize}
\end{thm}
\smallskip

The diagrams illustrate the positions of $\beta$, $\gamma$, and the other roots in the resolutions, including $\beta+\gamma$ when it occurs.
\medskip

    \begin{tikzpicture}[scale=0.8]
        \def\rank{6}
        \def\step{0.7}
        \def\height{0.6}
        \def\dotsize{2pt}
        \def\axx{1}
        \def\ayy{4}
        \def\bxx{4} 
        \def\byy{7}
        \pgfmathtruncatemacro{\ax}{\axx - 1}
        \pgfmathtruncatemacro{\ay}{\ayy - 2}
        \pgfmathtruncatemacro{\bx}{\bxx - 1}
        \pgfmathtruncatemacro{\by}{\byy - 2}
        \pgfmathtruncatemacro{\a}{\ax + \ay * (\rank)}
        \pgfmathtruncatemacro{\b}{\bx + \by * (\rank)}
        \pgfmathtruncatemacro{\c}{\ax + \by * (\rank)}
        \coordinate (P) at ($ {\rank+1}*(0,\height) + (3,0)$);
        \node[anchor=west] at (P) {(1)--(A5)};
        \coordinate (X) at ( \step, -\height );
        \coordinate (Y) at ( \step,  \height );
        \pgfmathsetmacro{\rankk}{\rank-1}
        \foreach \y in {0,...,\rankk} {
            \foreach \x in {0,...,\y} {
                \coordinate (P) at ($ \x*(X) + \y*(Y) $);
                \fill (P) circle (\dotsize);
                \pgfmathtruncatemacro{\test}{\x + \y * (\rank)}
                \ifnum \test = \a
                    \pgfmathtruncatemacro{\xx}{\x+1}
                    \pgfmathtruncatemacro{\yy}{\y+1}
                    \node[below] at (P) {$\gamma$};
                \fi
                \ifnum \test = \b
                    \pgfmathtruncatemacro{\xx}{\x+1}
                    \pgfmathtruncatemacro{\yy}{\y+1}
                    \node[below] at (P) {$\beta$};
                \fi
                \ifnum \test = \c
                    \pgfmathtruncatemacro{\xx}{\x+1}
                    \pgfmathtruncatemacro{\yy}{\y+1}
                    \node[below, yshift=-1pt, font=\scriptsize] at (P) {$\beta+\gamma$};
                \fi
            }
        }
        \draw[dotted] ( $ \ax*(X) + \ay*(Y) $ ) -- ( $ \ax*(X) + \rank*(Y) $ );
        \draw[loosely dotted] ( $ \ax*(X) + \ay*(Y) $ ) -- ( $ {\ay+1}*(X) + \ay*(Y) $ );
        \draw[dotted] ( $ \bx*(X) + \by*(Y) $ ) -- ( $ -1*(X) + \by*(Y) $ );
        \draw[loosely dotted] ( $ \bx*(X) + \by*(Y) $ ) -- ( $ \bx*(X) + {\bx-1}*(Y) $ );
        \begin{scope}[shift={(9,0)}]
            \def\axx{1}
            \def\ayy{4}
            \def\bxx{3} 
            \def\byy{6}
            \pgfmathtruncatemacro{\ax}{\axx - 1}
            \pgfmathtruncatemacro{\ay}{\ayy - 2}
            \pgfmathtruncatemacro{\bx}{\bxx - 1}
            \pgfmathtruncatemacro{\by}{\byy - 2}
            \pgfmathtruncatemacro{\a}{\ax + \ay * (\rank)}
            \pgfmathtruncatemacro{\b}{\bx + \by * (\rank)}
            \pgfmathtruncatemacro{\c}{\ax + \by * (\rank)}
            \pgfmathtruncatemacro{\d}{\bx + \ay * (\rank)}
            \coordinate (P) at ($ {\rank+1}*(0,\height) + (3,0) $);
            \node[anchor=west] at (P) {(2)--(A4)};
            \coordinate (X) at ( \step, -\height );
            \coordinate (Y) at ( \step,  \height );
            \pgfmathsetmacro{\rankk}{\rank-1}
            \foreach \y in {0,...,\rankk} {
                \foreach \x in {0,...,\y} {
                    \coordinate (P) at ($ \x*(X) + \y*(Y) $);
                    \fill (P) circle (\dotsize);
                    \pgfmathtruncatemacro{\test}{\x + \y * (\rank)}
                    \ifnum \test = \a
                        \pgfmathtruncatemacro{\xx}{\x+1}
                        \pgfmathtruncatemacro{\yy}{\y+1}
                        \node[below] at (P) {$\gamma$};
                    \fi
                    \ifnum \test = \b
                        \pgfmathtruncatemacro{\xx}{\x+1}
                        \pgfmathtruncatemacro{\yy}{\y+1}
                        \node[below] at (P) {$\beta$};
                    \fi
                    \ifnum \test = \c
                        \pgfmathtruncatemacro{\xx}{\x+1}
                        \pgfmathtruncatemacro{\yy}{\y+1}
                        \node[below] at (P) {$\zeta$};
                    \fi
                    \ifnum \test = \d
                        \pgfmathtruncatemacro{\xx}{\x+1}
                        \pgfmathtruncatemacro{\yy}{\y+1}
                        \node[below] at (P) {$\delta$};
                    \fi
                }
            }
            \draw[dotted] ( $ \ax*(X) + \ay*(Y) $ ) -- ( $ \ax*(X) + \rank*(Y) $ );
            \draw[loosely dotted] ( $ \ax*(X) + \ay*(Y) $ ) -- ( $ {\ay+1}*(X) + \ay*(Y) $ );
            \draw[dotted] ( $ \bx*(X) + \by*(Y) $ ) -- ( $ -1*(X) + \by*(Y) $ );
            \draw[loosely dotted] ( $ \bx*(X) + \by*(Y) $ ) -- ( $ \bx*(X) + {\bx-1}*(Y) $ );
        \end{scope}
    \end{tikzpicture}

\begin{proof}
We first explain the construction in detail for case (A4). Let $\beta=[a_1,b_1]$ and $\gamma=[a_2,b_2]$, where $a_2<a_1\leq b_2<b_1$. We start from the fundamental exact sequence
\[
0\longrightarrow qL([2,2])\circ L([1,3])
\longrightarrow L([2,3])\circ L([1,2])
\longrightarrow L([2,3],[1,2])
\longrightarrow 0
\]
given in~\eqref{eq:A-nonminimal}. Applying the reflection functors successively, we obtain the following chain of exact sequences. By the reflection-functor formulas, each functor appearing in the following diagram sends the cuspidal modules in one row to the corresponding cuspidal modules in the next. Since the reflection functors are exact on the modules under consideration, each application preserves exactness.
\[
\begin{tikzcd}[
    row sep=2.4em,
    squigarrow/.style={
        decorate,
        decoration={snake, amplitude=0.4mm, segment length=2mm},
        ->
    }
]
\displaystyle
0 \longrightarrow qL([2,2])\circ L([1,3])
\longrightarrow L([2,3])\circ L([1,2])
\longrightarrow L([2,3],[1,2])
\longrightarrow 0
\arrow[d, squigarrow, "\scriptstyle S'_{b_1}\cdots S'_5S'_4"]
\\
\displaystyle
0 \longrightarrow qL([2,2])\circ L([1,b_1])
\longrightarrow L([2,b_1])\circ L([1,2])
\longrightarrow L([2,b_1],[1,2])
\longrightarrow 0
\arrow[d, squigarrow, "\scriptstyle S'_{b_2}\cdots S'_4S'_3"]
\\
\displaystyle
0 \longrightarrow qL([2,b_2])\circ L([1,b_1])
\longrightarrow L([2,b_1])\circ L([1,b_2])
\longrightarrow L([2,b_1],[1,b_2])
\longrightarrow 0
\arrow[d, squigarrow, "\scriptstyle S'_{a_1-1}\cdots S'_3S'_2"]
\\
\displaystyle
0 \longrightarrow qL([a_1,b_2])\circ L([1,b_1])
\longrightarrow L([a_1,b_1])\circ L([1,b_2])
\longrightarrow L([a_1,b_1],[1,b_2])
\longrightarrow 0
\arrow[d, squigarrow, "\scriptstyle S'_{a_2-1}\cdots S'_2S'_1"]
\\
\displaystyle
0 \longrightarrow qL([a_1,b_2])\circ L([a_2,b_1])
\longrightarrow L([a_1,b_1])\circ L([a_2,b_2])
\longrightarrow L([a_1,b_1],[a_2,b_2])
\longrightarrow 0
\end{tikzcd}
\]

\noindent
This proves the assertion in case (A4).

The remaining cases are obtained in the same way by applying the sequences of reflection functors listed in the table below to the corresponding fundamental representatives from Section~\ref{sec:5}. For integers $c$ and $d$, define
\begin{equation} \label{eq: S sequence}
S'_{c,d}:=
\begin{cases}
S'_c S'_{c-1}\cdots S'_d, & n \geq c\geq d \geq 1,\\
\operatorname{Id}, & \text{otherwise}.
\end{cases}
\end{equation}

\begin{table}[H]
\centering
\caption{Fundamental representatives and reflection functors in type $A$.}
\label{tab:reflection-A}
\footnotesize
\setlength{\tabcolsep}{3pt}
\renewcommand{\arraystretch}{1.3}
\begin{tabular}{c|c|c|c|c}
\hline
Case & Condition & Class & \shortstack{Fundamental\\representative} & Reflection block \\ \hline
(A1) & $a_1=a_2\leq b_2<b_1$ & order-minimal & $(12,1)$ & $S'_{a_1-1,1}S'_{b_2,2}S'_{b_1,3}$ \\
(A2) & $a_2<a_1\leq b_1<b_2$ & order-minimal & $(2,123)$ & $S'_{a_2-1,1}S'_{a_1-1,2}S'_{b_1,3}S'_{b_2,4}$ \\
(A3) & $a_2<a_1\leq b_1=b_2$ & order-minimal & $(2,12)$ & $S'_{a_2-1,1}S'_{a_1-1,2}S'_{b_1,3}$ \\
(A4) & $a_2<a_1\leq b_2<b_1$ & remaining & $(23,12)$ & $S'_{a_2-1,1}S'_{a_1-1,2}S'_{b_2,3}S'_{b_1,4}$ \\
(A5) & $a_1=b_2+1$ & minimal pair & $(2,1)$ & $S'_{a_2-1,1}S'_{a_1-1,2}S'_{b_1,3}$ \\
(A6) & $a_1>b_2+1$ & order-minimal & $(3,1)$ & $S'_{a_2-1,1}S'_{b_2,2}S'_{a_1-1,3}S'_{b_1,4}$ \\ \hline
\end{tabular}
\end{table}

\end{proof}

\subsubsection{Type $B$}\label{subsec: exact type B}
Recall that (B1)--(B36) are the cases introduced in Section~\ref{subsec: type B}.

\begin{thm}\label{thm:main-1 type B}
Suppose that $\g=B_n$. Then we have the following exact sequences.

\begin{itemize}

\item[(1)] For \emph{(B1)}, \emph{(B7)}, \emph{(B23)}, \emph{(B29)}, and \emph{(B35)}, we have
\[
0\longrightarrow q^mL(\beta+\gamma)
\longrightarrow L(\beta)\circ L(\gamma)
\longrightarrow L(\beta,\gamma)
\longrightarrow0,
\]
where $m$ and $\beta+\gamma$ are given in the following table. In all these cases except \emph{(B23)}, $(\beta,\gamma)$ is a minimal pair.

\medskip

\begin{center}
\scriptsize
\setlength{\tabcolsep}{3pt}
\renewcommand{\arraystretch}{1.25}
\begin{tabular}{c|c|c|c|c|c}
\hline
Case & $\beta$ & $\gamma$ & Condition & $m$ & $\beta+\gamma$ \\ \hline
\emph{(B1)} & $(0,k_1)$ & $(0,k_2)$ & $k_2<k_1$ & $1$ & $(k_2,k_1)$ \\
\emph{(B7)} & $[a_1,b_1]$ & $(0,k_2)$ & $a_1=k_2+1\leq b_1$ & $2$ & $(0,b_1)$ \\
\emph{(B23)} & $[a_1,b_1]$ & $(i_2,j_2)$ & $a_1=i_2+1\leq b_1<j_2$ & $2$ & $(b_1,j_2)$ \\
\emph{(B29)} & $[a_1,b_1]$ & $(i_2,j_2)$ & $j_2+1=a_1\leq b_1$ & $2$ & $(i_2,b_1)$ \\
\emph{(B35)} & $[a_1,b_1]$ & $[a_2,b_2]$ & $a_1=b_2+1$ & $2$ & $[a_2,b_1]$ \\ \hline
\end{tabular}
\end{center}

\medskip

\item[(2)] For \emph{(B24)}, we have
\[
0\longrightarrow q^2L(\eta^2)
\longrightarrow L(\beta)\circ L(\gamma)
\longrightarrow L(\beta,\gamma)
\longrightarrow0,
\]
where the corresponding roots are given in the following table.

\medskip

\begin{center}
\small
\setlength{\tabcolsep}{4pt}
\renewcommand{\arraystretch}{1.2}
\begin{tabular}{c|c|c|c|c}
\hline
Case & $\beta$ & $\gamma$ & Condition & $\eta$ \\ \hline
\emph{(B24)} & $[a_1,b_1]$ & $(i_2,j_2)$ & $a_1=i_2+1\leq b_1=j_2$ & $(0,j_2)$ \\ \hline
\end{tabular}
\end{center}

\medskip

\item[(3)] For \emph{(B3)}, \emph{(B6)}, \emph{(B11)}, \emph{(B15)}, \emph{(B20)}, \emph{(B28)}, and \emph{(B34)}, we have
\[
0\longrightarrow q^2L(\delta)\circ L(\zeta)
\longrightarrow L(\beta)\circ L(\gamma)
\longrightarrow L(\beta,\gamma)
\longrightarrow0,
\]
where $(\delta,\zeta)$ is given in the following table.

\medskip
\begin{center}
\scriptsize
\setlength{\tabcolsep}{2pt}
\renewcommand{\arraystretch}{1.25}
\begin{tabular}{
    c|c|c|
    >{\centering\arraybackslash}p{0.20\textwidth}|
    >{\centering\arraybackslash}p{0.22\textwidth}
}
\hline
Case & $\beta$ & $\gamma$ & Condition & $(\delta,\zeta)$ \\ \hline
\emph{(B3)} & $(i_1,j_1)$ & $(0,k_2)$ & $k_2<i_1<j_1$ & $((0,i_1),(k_2,j_1))$ \\
\emph{(B6)} & $[a_1,b_1]$ & $(0,k_2)$ & $a_1\leq k_2<b_1$ & $([a_1,k_2],(0,b_1))$ \\
\emph{(B11)} & $(0,k_1)$ & $(i_2,j_2)$ & $i_2<j_2<k_1$ & $((0,j_2),(i_2,k_1))$ \\
\emph{(B15)} & $(i_1,j_1)$ & $(i_2,j_2)$ & $i_2<i_1<j_2<j_1$ & $((i_1,j_2),(i_2,j_1))$ \\
\emph{(B20)} & $[a_1,b_1]$ & $(i_2,j_2)$ & $a_1\leq i_2<b_1<j_2$ & $([a_1,i_2],(b_1,j_2))$ \\
\emph{(B28)} & $[a_1,b_1]$ & $(i_2,j_2)$ & $i_2+1<a_1\leq j_2<b_1$ & $([a_1,j_2],(i_2,b_1))$ \\
\emph{(B34)} & $[a_1,b_1]$ & $[a_2,b_2]$ & $a_2<a_1\leq b_2<b_1$ & $([a_1,b_2],[a_2,b_1])$ \\ \hline
\end{tabular}
\end{center}
\medskip

\item[(4)] For \emph{(B16)} and \emph{(B21)}, we have
\[
0\longrightarrow q^2L(\delta^a)\circ L(\zeta^b)
\longrightarrow L(\beta)\circ L(\gamma)
\longrightarrow L(\beta,\gamma)
\longrightarrow0,
\]
where $(\delta,\zeta)$ and $(a,b)$ are given in the following table.

\medskip

\begin{center}
\scriptsize
\setlength{\tabcolsep}{3pt}
\renewcommand{\arraystretch}{1.25}
\begin{tabular}{c|c|c|c|c|c}
\hline
Case & $\beta$ & $\gamma$ & Condition & $(\delta,\zeta)$ & $(a,b)$ \\ \hline
\emph{(B16)} & $(i_1,j_1)$ & $(i_2,j_2)$ & $i_2<i_1=j_2<j_1$ & $((0,i_1),(i_2,j_1))$ & $(2,1)$ \\
\emph{(B21)} & $[a_1,b_1]$ & $(i_2,j_2)$ & $a_1\leq i_2<b_1=j_2$ & $([a_1,i_2],(0,j_2))$ & $(1,2)$ \\ \hline
\end{tabular}
\end{center}

\medskip
\item[(5)] For \emph{(B17)} and \emph{(B22)}, we have
\[
0\longrightarrow q^4L(\delta')\circ L(\zeta')
\longrightarrow
\left(q^2L(\delta)\circ L(\zeta) \right) \oplus qM_{\beta,\gamma}
\longrightarrow L(\beta)\circ L(\gamma)
\longrightarrow L(\beta,\gamma)
\longrightarrow0,
\]
where $(\delta,\zeta)$ and $(\delta',\zeta')$ are given in the following table, and the module $M_{\beta,\gamma}$ is defined by

\medskip

\begin{center}
\scriptsize
\setlength{\tabcolsep}{2pt}
\renewcommand{\arraystretch}{1.25}
\begin{tabular}{
    c|c|c|
    >{\centering\arraybackslash}p{0.18\textwidth}|
    >{\centering\arraybackslash}p{0.16\textwidth}|
    >{\centering\arraybackslash}p{0.16\textwidth}
}
\hline
Case & $\beta$ & $\gamma$ & Condition & $(\delta,\zeta)$ & $(\delta',\zeta')$ \\ \hline
\emph{(B17)} & $(i_1,j_1)$ & $(i_2,j_2)$ & $i_2<j_2<i_1<j_1$ & $((j_2,j_1),(i_2,i_1))$ & $((j_2,i_1),(i_2,j_1))$ \\
\emph{(B22)} & $[a_1,b_1]$ & $(i_2,j_2)$ & $a_1\leq i_2<j_2<b_1$ & $([a_1,j_2],(i_2,b_1))$ & $([a_1,i_2],(j_2,b_1))$ \\ \hline
\end{tabular}
\end{center}

\[
M_{\beta,\gamma}=
\begin{cases}
S'_{i_2,2}S'_{j_2,3}S'_{i_1,4}S'_{j_1,5}
\bigl(\mathcal E_{123,12}\circ L(11234)\bigr),
& \text{in case \emph{(B17)}},\\
S'_{a_1-1,2}S'_{i_2,3}S'_{j_2,4}S'_{b_1,5}
\bigl(L(2)\circ S'_3S'_4\mathcal E_{123,12}\bigr),
& \text{in case \emph{(B22)}},
\end{cases}
\]
where $\mathcal E_{123,12}$ is the non-split extension of $L(123,12)$ by $q^2L(123)\circ L(12)$ in~\eqref{eq:B-defining-extension}, and $S'_{c,d}$ is defined in~\eqref{eq: S sequence}.

\item[(6)] For \emph{(B25)}, we have
\[
0\longrightarrow q^4L(\beta+\gamma)
\longrightarrow
q^2L(\delta)\circ L(\zeta)\oplus qM_{\beta,\gamma}
\longrightarrow L(\beta)\circ L(\gamma)
\longrightarrow L(\beta,\gamma)
\longrightarrow0,
\]
where the corresponding roots are given in the following table, and the module $M_{\beta,\gamma}$ is defined by

\medskip

\begin{center}
\scriptsize
\setlength{\tabcolsep}{4pt}
\renewcommand{\arraystretch}{1.25}
\begin{tabular}{c|c|c|c|c|c}
\hline
Case & $\beta$ & $\gamma$ & Condition & $(\delta,\zeta)$ & $\beta+\gamma$ \\ \hline
\emph{(B25)} & $[a_1,b_1]$ & $(i_2,j_2)$ & $a_1=i_2+1\leq j_2<b_1$ & $([a_1,j_2],(i_2,b_1))$ & $(j_2,b_1)$ \\ \hline
\end{tabular}
\end{center}

\[
M_{\beta,\gamma}
=
S'_{i_2,2}S'_{j_2,3}S'_{b_1,4}
\mathcal E_{123,12},
\]
where $S'_{c,d}$ is defined in \eqref{eq: S sequence}.

\item[(7)] In all other cases, $(\beta,\gamma)$ is order-minimal, and we have
\[
L(\beta,\gamma)\cong L(\beta)\circ L(\gamma).
\]

\end{itemize}
\end{thm}

The diagrams illustrate the positions of $\beta$, $\gamma$, and the other roots in the resolutions, including $\beta+\gamma$ when it occurs. The cases (B34) and (B35) are omitted, since they reduce to cases (A4) and (A5) in Section~\ref{subsec: exact type A}, respectively.

\medskip



\medskip

As in type $A$, the reflection functors in Table~\ref{tab:reflection-B} take the fundamental exact sequences to the stated resolutions. When $qM_{\beta,\gamma}$ occurs as a summand, we obtain the short exact sequence for $M_{\beta,\gamma}$ by applying the functors in its defining formula to~\eqref{eq:B-defining-extension}. The fundamental cases for \textup{(B17)}, \textup{(B22)}, and \textup{(B25)} are \textup{(b13)}, \textup{(b12)}, and \textup{(b11)}, respectively. In each fundamental case, Section~\ref{subsubsec:B-extension-terms} shows that the extension summand is indecomposable and that its quotient by the indicated submodule is simple. The reflection domains are closed under convolution, subquotients, and extensions, and each subsequent reflection equivalence preserves the short exact sequence and both properties.

{\scriptsize
\setlength{\tabcolsep}{2.5pt}
\renewcommand{\arraystretch}{1.25}

\begin{longtable}{
    c|
    >{\centering\arraybackslash}p{0.20\textwidth}|
    >{\centering\arraybackslash}p{0.18\textwidth}|
    >{\centering\arraybackslash}p{0.14\textwidth}|
    >{\centering\arraybackslash}p{0.30\textwidth}
}
\caption{Fundamental representatives and reflection functors in type $B$.}
\label{tab:reflection-B}\\
\hline
Case & Condition & Class & \shortstack{Fundamental\\representative} & Reflection block \\ \hline
\endfirsthead

\hline
Case & Condition & Class & \shortstack{Fundamental\\representative} & Reflection block \\ \hline
\endhead

\hline
\endfoot

\multicolumn{5}{c}{$\beta=(0,k_1),\quad \gamma=(0,k_2)$} \\ \hline
(B1) & $k_2<k_1$ & minimal pair & $(12,1)$ & $S'_{k_2,2}S'_{k_1,3}$ \\ \hline

\multicolumn{5}{c}{$\beta=(i_1,j_1),\quad \gamma=(0,k_2)$} \\ \hline
(B2) & $k_2=i_1<j_1$ & order-minimal & $(112,1)$ & $S'_{k_2,2}S'_{j_1,3}$ \\
(B3) & $k_2<i_1<j_1$ & remaining (b7) & $(12123,1)$ & $S'_{k_2,2}S'_{i_1,3}S'_{j_1,4}$ \\ \hline

\multicolumn{5}{c}{$\beta=[a_1,b_1],\quad \gamma=(0,k_2)$} \\ \hline
(B4) & $a_1\leq b_1<k_2$ & order-minimal & $(2,123)$ & $S'_{a_1-1,2}S'_{b_1,3}S'_{k_2,4}$ \\
(B5) & $a_1\leq b_1=k_2$ & order-minimal & $(2,12)$ & $S'_{a_1-1,2}S'_{k_2,3}$ \\
(B6) & $a_1\leq k_2<b_1$ & remaining (b8) & $(23,12)$ & $S'_{a_1-1,2}S'_{k_2,3}S'_{b_1,4}$ \\
(B7) & $a_1=k_2+1\leq b_1$ & minimal pair & $(2,1)$ & $S'_{k_2,2}S'_{b_1,3}$ \\
(B8) & $k_2+1<a_1\leq b_1$ & order-minimal & $(3,1)$ & $S'_{k_2,2}S'_{a_1-1,3}S'_{b_1,4}$ \\ \hline

\multicolumn{5}{c}{$\beta=(0,k_1),\quad \gamma=(i_2,j_2),\quad i_2<j_2$} \\ \hline
(B9) & $i_2<k_1<j_2$ & order-minimal & $(12,1123)$ & $S'_{i_2,2}S'_{k_1,3}S'_{j_2,4}$ \\
(B10) & $i_2<k_1=j_2$ & order-minimal & $(12,112)$ & $S'_{i_2,2}S'_{j_2,3}$ \\
(B11) & $i_2<j_2<k_1$ & remaining (b6) & $(123,112)$ & $S'_{i_2,2}S'_{j_2,3}S'_{k_1,4}$ \\ \hline

\multicolumn{5}{c}{$\beta=(i_1,j_1),\quad \gamma=(i_2,j_2),\quad i_2<j_2$} \\ \hline
(B12) & $i_1=i_2<j_2<j_1$ & order-minimal & $(1123,112)$ & $S'_{i_1,2}S'_{j_2,3}S'_{j_1,4}$ \\
(B13) & $i_2<i_1<j_1<j_2$ & order-minimal & $(12123,11234)$ & $S'_{i_2,2}S'_{i_1,3}S'_{j_1,4}S'_{j_2,5}$ \\
(B14) & $i_2<i_1<j_1=j_2$ & order-minimal & $(12123,1123)$ & $S'_{i_2,2}S'_{i_1,3}S'_{j_1,4}$ \\
(B15) & $i_2<i_1<j_2<j_1$ & remaining (b2) & $(121234,1123)$ & $S'_{i_2,2}S'_{i_1,3}S'_{j_2,4}S'_{j_1,5}$ \\
(B16) & $i_2<i_1=j_2<j_1$ & remaining (b4) & $(12123,112)$ & $S'_{i_2,2}S'_{j_2,3}S'_{j_1,4}$ \\
(B17) & $i_2<j_2<i_1<j_1$ & remaining (b13) & $(1231234,112)$ & $S'_{i_2,2}S'_{j_2,3}S'_{i_1,4}S'_{j_1,5}$ \\ \hline

\multicolumn{5}{c}{$\beta=[a_1,b_1],\quad \gamma=(i_2,j_2),\quad i_2<j_2$} \\ \hline
(B18) & $a_1\leq b_1<i_2<j_2$ & order-minimal & $(2,1231234)$ & $S'_{a_1-1,2}S'_{b_1,3}S'_{i_2,4}S'_{j_2,5}$ \\
(B19) & $a_1\leq b_1=i_2<j_2$ & order-minimal & $(2,12123)$ & $S'_{a_1-1,2}S'_{i_2,3}S'_{j_2,4}$ \\
(B20) & $a_1\leq i_2<b_1<j_2$ & remaining (b3) & $(23,121234)$ & $S'_{a_1-1,2}S'_{i_2,3}S'_{b_1,4}S'_{j_2,5}$ \\
(B21) & $a_1\leq i_2<b_1=j_2$ & remaining (b5) & $(23,12123)$ & $S'_{a_1-1,2}S'_{i_2,3}S'_{j_2,4}$ \\
(B22) & $a_1\leq i_2<j_2<b_1$ & remaining (b12) & $(234,12123)$ & $S'_{a_1-1,2}S'_{i_2,3}S'_{j_2,4}S'_{b_1,5}$ \\
(B23) & $a_1=i_2+1\leq b_1<j_2$ & remaining (b1) & $(2,1123)$ & $S'_{i_2,2}S'_{b_1,3}S'_{j_2,4}$ \\
(B24) & $a_1=i_2+1\leq b_1=j_2$ & remaining (b9) & $(2,112)$ & $S'_{i_2,2}S'_{j_2,3}$ \\
(B25) & $a_1=i_2+1\leq j_2<b_1$ & remaining (b11) & $(23,112)$ & $S'_{i_2,2}S'_{j_2,3}S'_{b_1,4}$ \\
(B26) & $i_2+1<a_1\leq b_1<j_2$ & order-minimal & $(3,11234)$ & $S'_{i_2,2}S'_{a_1-1,3}S'_{b_1,4}S'_{j_2,5}$ \\
(B27) & $i_2+1<a_1\leq b_1=j_2$ & order-minimal & $(3,1123)$ & $S'_{i_2,2}S'_{a_1-1,3}S'_{j_2,4}$ \\
(B28) & $i_2+1<a_1\leq j_2<b_1$ & remaining (b10) & $(34,1123)$ & $S'_{i_2,2}S'_{a_1-1,3}S'_{j_2,4}S'_{b_1,5}$ \\
(B29) & $j_2+1=a_1\leq b_1$ & minimal pair & $(3,112)$ & $S'_{i_2,2}S'_{j_2,3}S'_{b_1,4}$ \\
(B30) & $j_2+1<a_1\leq b_1$ & order-minimal & $(4,112)$ & $S'_{i_2,2}S'_{j_2,3}S'_{a_1-1,4}S'_{b_1,5}$ \\ \hline

\multicolumn{5}{c}{$\beta=[a_1,b_1],\quad \gamma=[a_2,b_2]$} \\ \hline
(B31) & $a_1=a_2\leq b_2<b_1$ & order-minimal & $(23,2)$ & $S'_{a_1-1,2}S'_{b_2,3}S'_{b_1,4}$ \\
(B32) & $a_2<a_1\leq b_1<b_2$ & order-minimal & $(3,234)$ & $S'_{a_2-1,2}S'_{a_1-1,3}S'_{b_1,4}S'_{b_2,5}$ \\
(B33) & $a_2<a_1\leq b_1=b_2$ & order-minimal & $(3,23)$ & $S'_{a_2-1,2}S'_{a_1-1,3}S'_{b_1,4}$ \\
(B34) & $a_2<a_1\leq b_2<b_1$ & remaining (b10) & $(34,1123)$ & $S'_{a_2-1,2}S'_{a_1-1,3}S'_{b_2,4}S'_{b_1,5}S'_1$ \\
(B35) & $a_1=b_2+1$ & minimal pair & $(3,2)$ & $S'_{a_2-1,2}S'_{b_2,3}S'_{b_1,4}$ \\
(B36) & $a_1>b_2+1$ & order-minimal & $(4,2)$ & $S'_{a_2-1,2}S'_{b_2,3}S'_{a_1-1,4}S'_{b_1,5}$ \\ \hline
\end{longtable}
}

\subsubsection{Type $C$}\label{subsec: exact type C}
Recall that (C1)--(C36) are the cases introduced in Section~\ref{subsec: type C}.

\begin{thm}\label{thm:main-1 type C}
Suppose that $\g=C_n$. Then we have the following exact sequences.

\begin{itemize}

\item[(1)] For \emph{(C8)}, \emph{(C23)}, \emph{(C24)}, \emph{(C29)}, and \emph{(C35)}, we have
\[
0\longrightarrow q^mL(\beta+\gamma)\longrightarrow L(\beta)\circ L(\gamma)\longrightarrow L(\beta,\gamma)\longrightarrow0,
\]
where $m$ and $\beta+\gamma$ are given in the following table. Moreover, $(\beta,\gamma)$ is a minimal pair in cases \emph{(C23)}, \emph{(C24)}, and \emph{(C35)}. In case \emph{(C8)}, it is a minimal pair precisely when $\gamma=(1,1)$, while in case \emph{(C29)}, it is a minimal pair precisely when $\gamma=(i_2,1)$.

\medskip

\begin{center}
\scriptsize
\setlength{\tabcolsep}{4pt}
\renewcommand{\arraystretch}{1.25}
\begin{tabular}{c|c|c|c|c|c}
\hline
Case & $\beta$ & $\gamma$ & Condition & $m$ & $\beta+\gamma$ \\ \hline
\emph{(C8)} & $[a_1,b_1]$ & $(i_2,i_2)$ & $a_1=i_2+1\leq b_1$ & $2$ & $(b_1,i_2)$ \\
\emph{(C23)} & $[a_1,b_1]$ & $(i_2,j_2)$ & $a_1=j_2+1\leq b_1<i_2$ & $1$ & $(i_2,b_1)$ \\
\emph{(C24)} & $[a_1,b_1]$ & $(i_2,j_2)$ & $a_1=j_2+1\leq b_1=i_2$ & $1$ & $(i_2,i_2)$ \\
\emph{(C29)} & $[a_1,b_1]$ & $(i_2,j_2)$ & $i_2+1=a_1\leq b_1$ & $1$ & $(b_1,j_2)$ \\
\emph{(C35)} & $[a_1,b_1]$ & $[a_2,b_2]$ & $a_1=b_2+1$ & $1$ & $[a_2,b_1]$ \\ \hline
\end{tabular}
\end{center}

\medskip

\item[(2)] For \emph{(C4)}, we have
\[
0\longrightarrow q^2L(\eta^2)\longrightarrow L(\beta)\circ L(\gamma)\longrightarrow L(\beta,\gamma)\longrightarrow0,
\]
where $\eta^2$ denotes the Kostant partition $(\eta,\eta)$, and the corresponding roots are given in the following table.

\medskip

\begin{center}
\scriptsize
\setlength{\tabcolsep}{5pt}
\renewcommand{\arraystretch}{1.2}
\begin{tabular}{c|c|c|c|c}
\hline
Case & $\beta$ & $\gamma$ & Condition & $\eta$ \\ \hline
\emph{(C4)} & $(i_1,i_1)$ & $(i_2,i_2)$ & $i_2<i_1$ & $(i_1,i_2)$ \\ \hline
\end{tabular}
\end{center}

\medskip

\item[(3)] For \emph{(C3)}, \emph{(C7)}, \emph{(C14)}, \emph{(C15)}, \emph{(C16)}, \emph{(C17)}, \emph{(C20)}, \emph{(C21)}, \emph{(C22)}, \emph{(C25)}, \emph{(C28)}, and \emph{(C34)}, we have
\[
0\longrightarrow q^mL(\delta)\circ L(\zeta)\longrightarrow L(\beta)\circ L(\gamma)\longrightarrow L(\beta,\gamma)\longrightarrow0,
\]
where $m$ and $(\delta,\zeta)$ are given in the following table.

\medskip

\begin{center}
\scriptsize
\setlength{\tabcolsep}{2.5pt}
\renewcommand{\arraystretch}{1.25}
\begin{tabular}{c|c|c|c|c|c}
\hline
Case & $\beta$ & $\gamma$ & Condition & $m$ & $(\delta,\zeta)$ \\ \hline
\emph{(C3)} & $(i_1,j_1)$ & $(i_2,i_2)$ & $i_2<j_1<i_1$ & $2$ & $((i_1,i_2),(j_1,i_2))$ \\
\emph{(C7)} & $[a_1,b_1]$ & $(i_2,i_2)$ & $a_1\leq i_2<b_1$ & $2$ & $([a_1,i_2],(b_1,i_2))$ \\
\emph{(C14)} & $(i_1,j_1)$ & $(i_2,j_2)$ & $j_2<j_1<i_2<i_1$ & $1$ & $((i_1,j_2),(i_2,j_1))$ \\
\emph{(C15)} & $(i_1,j_1)$ & $(i_2,j_2)$ & $j_2<i_2=j_1<i_1$ & $1$ & $((i_1,j_2),(i_2,i_2))$ \\
\emph{(C16)} & $(i_1,j_1)$ & $(i_2,j_2)$ & $j_2<i_2<j_1<i_1$ & $1$ & $((i_1,i_2),(j_1,j_2))$ \\
\emph{(C17)} & $(i_1,i_1)$ & $(i_2,j_2)$ & $j_2<i_2<i_1$ & $2$ & $((i_1,i_2),(i_1,j_2))$ \\
\emph{(C20)} & $[a_1,b_1]$ & $(i_2,j_2)$ & $a_1\leq j_2<b_1<i_2$ & $1$ & $([a_1,j_2],(i_2,b_1))$ \\
\emph{(C21)} & $[a_1,b_1]$ & $(i_2,j_2)$ & $a_1\leq j_2<b_1=i_2$ & $1$ & $([a_1,j_2],(i_2,i_2))$ \\
\emph{(C22)} & $[a_1,b_1]$ & $(i_2,j_2)$ & $a_1\leq j_2<i_2<b_1$ & $1$ & $([a_1,i_2],(b_1,j_2))$ \\
\emph{(C25)} & $[a_1,b_1]$ & $(i_2,j_2)$ & $a_1=j_2+1\leq i_2<b_1$ & $1$ & $([a_1,i_2],(b_1,j_2))$ \\
\emph{(C28)} & $[a_1,b_1]$ & $(i_2,j_2)$ & $j_2+1<a_1\leq i_2<b_1$ & $1$ & $([a_1,i_2],(b_1,j_2))$ \\
\emph{(C34)} & $[a_1,b_1]$ & $[a_2,b_2]$ & $a_2<a_1\leq b_2<b_1$ & $1$ & $([a_1,b_2],[a_2,b_1])$ \\ \hline
\end{tabular}
\end{center}

\medskip

\item[(4)] In all other cases, $(\beta,\gamma)$ is order-minimal, and we have
\[
L(\beta,\gamma)\cong L(\beta)\circ L(\gamma).
\]

\end{itemize}
\end{thm}



The diagrams illustrate the positions of $\beta$, $\gamma$, and the other roots in the resolutions, including $\beta+\gamma$ when it occurs. The cases (C34) and (C35) are omitted, since they reduce to cases (A4) and (A5), respectively; see Section~\ref{subsec: exact type A}.

\medskip



\medskip

As in the proof of the Type $A$ case above, each resolution is obtained by applying the indicated sequence of reflection functors to the corresponding fundamental exact sequence. The relevant data are summarized in the following table.

\medskip
{\scriptsize
\setlength{\tabcolsep}{2.5pt}
\renewcommand{\arraystretch}{1.25}

\begin{longtable}{
    c|
    >{\centering\arraybackslash}p{0.21\textwidth}|
    >{\centering\arraybackslash}p{0.16\textwidth}|
    >{\centering\arraybackslash}p{0.14\textwidth}|
    >{\centering\arraybackslash}p{0.31\textwidth}
}
\caption{Fundamental representatives and reflection functors in type $C$.}
\label{tab:reflection-C}\\
\hline
Case & Condition & Class & \shortstack{Fundamental\\representative} & Reflection block \\ \hline
\endfirsthead

\hline
Case & Condition & Class & \shortstack{Fundamental\\representative} & Reflection block \\ \hline
\endhead

\hline
\endfoot

\multicolumn{5}{c}{$\beta=(i_1,j_1),\quad \gamma=(i_2,i_2)$} \\ \hline
(C1) & $j_1<i_2<i_1$ & order-minimal & $(123,122)$ & $S'_{j_1,2}S'_{i_2,3}S'_{i_1,4}$ \\
(C2) & $j_1=i_2<i_1$ & order-minimal & $(12,1)$ & $S'_{j_1,2}S'_{i_1,3}$ \\
(C3) & $i_2<j_1<i_1$ & remaining (c2) & $(1232,1)$ & $S'_{i_2,2}S'_{j_1,3}S'_{i_1,4}$ \\
(C4) & $i_2<j_1=i_1$ & remaining (c1) & $(122,1)$ & $S'_{i_2,2}S'_{i_1,3}$ \\ \hline

\multicolumn{5}{c}{$\beta=[a_1,b_1],\quad \gamma=(i_2,i_2)$} \\ \hline
(C5) & $a_1\leq b_1<i_2$ & order-minimal & $(2,12323)$ & $S'_{a_1-1,2}S'_{b_1,3}S'_{i_2,4}$ \\
(C6) & $a_1\leq b_1=i_2$ & order-minimal & $(2,122)$ & $S'_{a_1-1,2}S'_{b_1,3}$ \\
\hline
\end{longtable}
}
In the two cases marked with a dagger, $(\beta,\gamma)$ is a minimal pair precisely when $\gamma=(1,1)$ in \textup{(C8)} or $\gamma=(i_2,1)$ in \textup{(C29)}; see Theorem~\ref{thm:main-1 type C}\textup{(1)}. For example, in case (C8), the pair $(2,1)$ is a minimal pair for $12$, whereas $(3,122)$ is not a minimal pair for $1232$, because $(2,123)\precneqq(3,122)$. Similarly, in case (C29), the pair $(3,12)$ is a minimal pair for $123$, whereas $(4,1232)$ is not a minimal pair for $12342$, because $(2,1234)\precneqq(4,1232)$.

\subsubsection{Type $D$}\label{subsec: exact type D}
Recall that (D1)--(D25) are the cases introduced in Section~\ref{subsec: type D}.

\begin{thm}\label{thm:main-1 type D}
Suppose that $\g=D_n$. Then we have the following exact sequences.

\begin{itemize}

\item[(1)] For \emph{(D12)}, \emph{(D18)}, and \emph{(D24)}, we have
\[
0\longrightarrow qL(\beta+\gamma)\longrightarrow L(\beta)\circ L(\gamma)\longrightarrow L(\beta,\gamma)\longrightarrow0.
\]
Moreover, $(\beta,\gamma)$ is a minimal pair in cases \emph{(D12)} and \emph{(D24)}, while in case \emph{(D18)} it is a minimal pair precisely when $\gamma=(i_2,1)$.

\medskip

\begin{center}
\small
\setlength{\tabcolsep}{5pt}
\renewcommand{\arraystretch}{1.2}
\begin{tabular}{c|c|c|c|c}
\hline
Case & $\beta$ & $\gamma$ & Condition & $\beta+\gamma$ \\ \hline
\emph{(D12)} & $[a_1,b_1]$ & $(i_2,j_2)$ & $a_1=j_2+1\leq b_1<i_2$ & $(i_2,b_1)$ \\
\emph{(D18)} & $[a_1,b_1]$ & $(i_2,j_2)$ & $i_2+1=a_1\leq b_1$ & $(b_1,j_2)$ \\
\emph{(D24)} & $[a_1,b_1]$ & $[a_2,b_2]$ & $a_1=b_2+1$ & $[a_2,b_1]$ \\ \hline
\end{tabular}
\end{center}

\medskip

\item[(2)] For \emph{(D4)}, \emph{(D9)}, \emph{(D17)}, and \emph{(D23)}, we have
\[
0\longrightarrow qL(\delta)\circ L(\zeta)\longrightarrow L(\beta)\circ L(\gamma)\longrightarrow L(\beta,\gamma)\longrightarrow0,
\]
where $(\delta,\zeta)$ is given in the following table.

\medskip

\begin{center}
\scriptsize
\setlength{\tabcolsep}{4pt}
\renewcommand{\arraystretch}{1.25}
\begin{tabular}{c|c|c|c|c}
\hline
Case & $\beta$ & $\gamma$ & Condition & $(\delta,\zeta)$ \\ \hline
\emph{(D4)} & $(i_1,j_1)$ & $(i_2,j_2)$ & $j_2<j_1<i_2<i_1$ & $((i_1,j_2),(i_2,j_1))$ \\
\emph{(D9)} & $[a_1,b_1]$ & $(i_2,j_2)$ & $a_1\leq j_2<b_1<i_2$ & $([a_1,j_2],(i_2,b_1))$ \\
\emph{(D17)} & $[a_1,b_1]$ & $(i_2,j_2)$ & $j_2+1<a_1\leq i_2<b_1$ & $([a_1,i_2],(b_1,j_2))$ \\
\emph{(D23)} & $[a_1,b_1]$ & $[a_2,b_2]$ & $a_2<a_1\leq b_2<b_1$ & $([a_1,b_2],[a_2,b_1])$ \\ \hline
\end{tabular}
\end{center}

\medskip

\item[(3)] For \emph{(D6)} and \emph{(D11)}, we have
\[
0\longrightarrow q^2L(\delta')\circ L(\zeta')\longrightarrow qL(\delta)\circ L(\zeta)\longrightarrow L(\beta)\circ L(\gamma)\longrightarrow L(\beta,\gamma)\longrightarrow0,
\]
where $(\delta,\zeta)$ and $(\delta',\zeta')$ are given in the following table.

\medskip

\begin{center}
\scriptsize
\setlength{\tabcolsep}{3pt}
\renewcommand{\arraystretch}{1.25}
\begin{tabular}{c|c|c|c|c|c}
\hline
Case & $\beta$ & $\gamma$ & Condition & $(\delta,\zeta)$ & $(\delta',\zeta')$ \\ \hline
\emph{(D6)} & $(i_1,j_1)$ & $(i_2,j_2)$ & $j_2<i_2<j_1<i_1$ & $((i_1,i_2),(j_1,j_2))$ & $((i_1,j_2),(j_1,i_2))$ \\
\emph{(D11)} & $[a_1,b_1]$ & $(i_2,j_2)$ & $a_1\leq j_2<i_2<b_1$ & $([a_1,i_2],(b_1,j_2))$ & $([a_1,j_2],(b_1,i_2))$ \\ \hline
\end{tabular}
\end{center}

\medskip

\item[(4)] For \emph{(D14)}, we have
\[
0\longrightarrow q^2L(\beta+\gamma)\longrightarrow qL(\delta)\circ L(\zeta)\longrightarrow L(\beta)\circ L(\gamma)\longrightarrow L(\beta,\gamma)\longrightarrow0,
\]
where the corresponding roots are given in the following table.

\medskip

\begin{center}
\small
\setlength{\tabcolsep}{4pt}
\renewcommand{\arraystretch}{1.2}
\begin{tabular}{c|c|c|c|c|c}
\hline
Case & $\beta$ & $\gamma$ & Condition & $(\delta,\zeta)$ & $\beta+\gamma$ \\ \hline
\emph{(D14)} & $[a_1,b_1]$ & $(i_2,j_2)$ & $a_1=j_2+1\leq i_2<b_1$ & $([a_1,i_2],(b_1,j_2))$ & $(b_1,i_2)$ \\ \hline
\end{tabular}
\end{center}

\medskip

\item[(5)] In all other cases, $(\beta,\gamma)$ is order-minimal, and we have
\[
L(\beta,\gamma)\cong L(\beta)\circ L(\gamma).
\]

\end{itemize}
\end{thm}

The diagrams illustrate the positions of $\beta$, $\gamma$, and the other roots in the resolutions, including $\beta+\gamma$ when it occurs. The cases (D23) and (D24) are omitted, since they reduce to cases (A4) and (A5), respectively; see Section~\ref{subsec: exact type A}.


\medskip
%

As in the proof of the Type $A$ case above, each resolution is obtained by applying the indicated sequence of reflection functors to the corresponding fundamental exact sequence. The relevant data are summarized in the following table.

For \textup{(D5)}, we also use $S'_2L(1)\simeq L(1)$, since $\alpha_1$ and $\alpha_2$ are orthogonal.

{\scriptsize
\setlength{\tabcolsep}{2.5pt}
\renewcommand{\arraystretch}{1.25}

\begin{longtable}{
    c|
    >{\centering\arraybackslash}m{0.22\textwidth}|
    >{\centering\arraybackslash}m{0.21\textwidth}|
    >{\centering\arraybackslash}m{0.13\textwidth}|
    >{\centering\arraybackslash}m{0.26\textwidth}
}
\caption{Fundamental representatives and reflection functors in type $D$.}
\label{tab:reflection-D}\\
\hline
Case & Condition & Class & \shortstack{Fundamental\\representative} & Reflection block \\ \hline
\endfirsthead

\hline
Case & Condition & Class & \shortstack{Fundamental\\representative} & Reflection block \\ \hline
\endhead

\hline
\endfoot

\multicolumn{5}{c}{$\beta=(i_1,j_1),\quad \gamma=(i_2,j_2)$} \\ \hline
(D1) & $j_2<j_1<i_2=i_1$ & order-minimal & $(132,13)$
& $S'_{j_2,2}S'_{j_1,3}S'_{i_1,4}$ \\
(D2) & $j_1<j_2<i_2<i_1$ & order-minimal & $(134,132)$
& $S'_{j_1,2}S'_{j_2,3}S'_{i_2,4}S'_{i_1,5}$ \\
(D3) & $j_1=j_2<i_2<i_1$ & order-minimal & $(13,1)$
& $S'_{j_1,2}S'_{i_2,3}S'_{i_1,4}$ \\
(D4) & $j_2<j_1<i_2<i_1$ & remaining (d1) & $(1342,13)$
& $S'_{j_2,2}S'_{j_1,3}S'_{i_2,4}S'_{i_1,5}$ \\
(D5) & $j_2<j_1=i_2<i_1$ & order-minimal & $(13,1)$
& $S'_{j_2,2}S'_{i_2,3}S'_{i_1,4}S_2'$ \\
(D6) & $j_2<i_2<j_1<i_1$ & remaining (d5) & $(13423,1)$
& $S'_{j_2,2}S'_{i_2,3}S'_{j_1,4}S'_{i_1,5}$ \\ \hline

\multicolumn{5}{c}{$\beta=[a_1,b_1],\quad \gamma=(i_2,j_2)$} \\
\hline
\end{longtable}
}
\noindent
The dagger marks case \textup{(D18)}, where $(\beta,\gamma)$ is a minimal pair precisely when $\gamma=(i_2,1)$; see Theorem~\ref{thm:main-1 type D}\textup{(1)}. For example, in case (D18), the pair $(4,13)$ is a minimal pair for $134$, whereas $(4,132)$ is not a minimal pair for $1342$, because $(2,134)\precneqq(4,132)$.

\subsection{Dual PBW expansions of $[L(\beta,\gamma)]$}
\label{subsec: dCB to dPBW}

Let $\beta$ and $\gamma$ be positive roots with $\beta\succ\gamma$. Using the resolutions of Section \ref{subsec: exact resolution}, we give an explicit dual PBW expansion of $[L(\beta,\gamma)]$ and show that $[L(\beta,\gamma)]=b^*_{\beta,\gamma}$.


Recall that $r_\lambda^*=r_{\bi}^*({\bf c}(\lambda))$ and $b_\lambda^*=b_{\bi}^*({\bf c}(\lambda))$ denote the dual PBW and dual canonical basis elements indexed by a Kostant partition $\lambda$, respectively. By Theorem~\ref{thm:classification of simples}, $[\ov\Delta(\lambda)]=r_\lambda^*$; in particular, $[L(\beta)\circ L(\gamma)]=r_{\beta,\gamma}^*$ for $\beta\succ\gamma$. We first compute $[L(\beta,\gamma)]$ in terms of the dual PBW basis using the resolution in Section~\ref{subsec: exact resolution} and then identify it with $b_{\beta,\gamma}^*$ by Proposition~\ref{prop:dual-canonical-triangularity}.

For simplicity, $\eta^m$ denotes the Kostant partition consisting of $m$ copies of $\eta$, and $r_{\eta^m}^*=[L(\eta^m)] =q_\eta^{m(m-1)/2}(r_\eta^*)^m$. More generally, $[L(\delta^a)\circ L(\zeta^b)]=r_{\delta^a,\zeta^b}^*$ for $\delta\succ\zeta$. Thus the powers in these subscripts denote multiplicities in a Kostant partition, with the grading shifts already included. The auxiliary roots in the formulas below index the cuspidal factors in the resolutions of Theorems~\ref{thm:main-1 type A}--\ref{thm:main-1 type D}. For example, in \textup{(A4)}, with $\beta=[a_1,b_1]$ and $\gamma=[a_2,b_2]$, the term $qL(\delta)\circ L(\zeta)$ has $\delta=[a_1,b_2]$ and $\zeta=[a_2,b_1]$.

\begin{thm}\label{thm:length-two-dual-PBW}

We have the following formulas for $[L(\beta,\gamma)]$.

\smallskip
\begin{itemize}
\item[(1)] In type $A$, we have
\[
[L(\beta,\gamma)]=r_{\beta,\gamma}^*+
\begin{cases}
-q r_{\delta,\zeta}^*, & \textup{(A4)},\\
-q r_{\beta+\gamma}^*, & \textup{(A5)},\\
0, & \text{otherwise}.
\end{cases}
\]

\item[(2)] In type $B$, except cases \textup{(B17), (B22), (B25)}, we have
\[
[L(\beta,\gamma)]=r_{\beta,\gamma}^*+
\begin{cases}
-q r_{\beta+\gamma}^*,
  & \textup{(B1)},\\
-q^2r_{\beta+\gamma}^*,
  & \textup{(B7), (B23), (B29), (B35)},\\
-q^2r_{\eta^2}^*,
  & \textup{(B24)},\\
-q^2r_{\delta,\zeta}^*,
  & \begin{gathered}[t]
    \textup{(B3), (B6), (B11), (B15),}\\
    \textup{(B20), (B28), (B34)},
    \end{gathered}\\
-q^2r_{\delta^a,\zeta^b}^*,
  & \textup{(B16), (B21)},\\
0, & \text{otherwise}.
\end{cases}
\]

In cases \textup{(B17), (B22), (B25)}, we have
\begin{equation}\label{eq:type-B-exceptional-dual-PBW}
[L(\beta,\gamma)]
=r_{\beta,\gamma}^*-q^2r_{\delta,\zeta}^*
-(q+q^3)r_\mu^*+(q^2+q^4)r_\nu^*,
\end{equation}
where the Kostant partitions $\mu$ and $\nu$ are defined in the following table:
\medskip
\begin{center}
\small
\setlength{\tabcolsep}{5pt}
\renewcommand{\arraystretch}{1.25}
\begin{tabular}{c|c|c}
\hline
Case & $\mu$ & $\nu$ \\ \hline
\textup{(B17)}
& $((0,i_1),(0,j_2),(i_2,j_1))$
& $((j_2,i_1),(i_2,j_1))$ \\
\textup{(B22)}
& $([a_1,i_2],(0,b_1),(0,j_2))$
& $([a_1,i_2],(j_2,b_1))$ \\
\textup{(B25)}
& $((0,b_1),(0,j_2))$
& $((j_2,b_1))$ \\ \hline
\end{tabular}
\end{center}
\medskip

\item[(3)] In type $C$, we have
\[
[L(\beta,\gamma)]=r_{\beta,\gamma}^*+
\begin{cases}
-q^2r_{\beta+\gamma}^*,
  & \textup{(C8)},\\
-q r_{\beta+\gamma}^*,
  & \textup{(C23), (C24), (C29), (C35)},\\
-q^2r_{\eta^2}^*,
  & \textup{(C4)},\\
-q^2r_{\delta,\zeta}^*,
  & \textup{(C3), (C7), (C17)},\\
-q r_{\delta,\zeta}^*,
  & \begin{gathered}[t]
    \textup{(C14), (C15), (C16), (C20), (C21),}\\
    \textup{(C22), (C25), (C28), (C34)},
    \end{gathered}\\
0, & \text{otherwise}.
\end{cases}
\]

\item[(4)] In type $D$, we have
\[
[L(\beta,\gamma)]=r_{\beta,\gamma}^*+
\begin{cases}
-q r_{\beta+\gamma}^*,
  & \textup{(D12), (D18), (D24)},\\
-q r_{\delta,\zeta}^*,
  & \textup{(D4), (D9), (D17), (D23)},\\
-q r_{\delta,\zeta}^*+q^2r_{\delta',\zeta'}^*,
  & \textup{(D6), (D11)},\\
-q r_{\delta,\zeta}^*+q^2r_{\beta+\gamma}^*,
  & \textup{(D14)},\\
0, & \text{otherwise}.
\end{cases}
\]

\end{itemize}

\end{thm}

\begin{proof}
Using $[\ov\Delta(\lambda)]=r_\lambda^*$, we obtain the stated formulas in all cases except \textup{(B17)}, \textup{(B22)}, and \textup{(B25)} by taking the alternating sums of the classes in the resolutions of Section~\ref{subsec: exact resolution}. In each of these three resolutions, the term mapping to $L(\beta)\circ L(\gamma)$ is $q^2L(\delta)\circ L(\zeta)\oplus qM_{\beta,\gamma}$, so only $[M_{\beta,\gamma}]$ remains to be computed.

Set $A=L(123)\circ L(12)$ and $C=L(12123)$. Lemma~\ref{lem:B-extension} gives $[\mathcal E_{123,12}]=q^2[A]+[L(123,12)]$, while the minimal-pair sequence for $(123,12)$ gives $[L(123,12)]=[A]-q[C]$. Hence
\begin{equation}\label{eq:B-extension-dual-PBW}
[\mathcal E_{123,12}]
=(1+q^2)[A]-q[C]
=(1+q^2)r_{123,12}^*-q r_{12123}^*.
\end{equation}

Let $F_{\beta,\gamma}$ denote the composite functor in the corresponding formula of Theorem~\ref{thm:main-1 type B}, so that $F_{\beta,\gamma}(\mathcal E_{123,12})=M_{\beta,\gamma}$. We claim that $F_{\beta,\gamma}(A)\simeq\ov\Delta(\mu)$ and $F_{\beta,\gamma}(C)\simeq\ov\Delta(\nu)$, where $\mu$ and $\nu$ are the partitions in the statement. We use the reflection formulas of Lemma~\ref{lem:type-B-reflection-cuspidal}.

In \textup{(B17)}, we first convolve on the right with $L(11234)$. The subsequent reflection functors send $L(123)$, $L(12)$, and $L(11234)$ to $L((0,i_1))$, $L((0,j_2))$, and $L((i_2,j_1))$, respectively, and send $C$ to $L((j_2,i_1))$.

In \textup{(B22)}, applying $S'_3S'_4$ first gives $S'_3S'_4 A\simeq L(1234)\circ L(123)$ and $S'_3S'_4 C\simeq L(1231234)$. We then convolve on the left with $L(2)$. The remaining reflection functors send $L(2)$, $L(1234)$, and $L(123)$ to $L([a_1,i_2])$, $L((0,b_1))$, and $L((0,j_2))$, respectively, and send $L(1231234)$ to $L((j_2,b_1))$.

In \textup{(B25)}, the reflection functors send $L(123)$, $L(12)$, and $C$ to $L((0,b_1))$, $L((0,j_2))$, and $L((j_2,b_1))$, respectively.

Write $\mu=(\mu_1,\ldots,\mu_s)$ and $\nu=(\nu_1,\ldots,\nu_t)$. Since the reflection functors preserve convolution, the computations above give
\[
\begin{aligned}
F_{\beta,\gamma}(A) &\simeq L(\mu_1)\circ\cdots\circ L(\mu_s)=\ov\Delta(\mu),\\
F_{\beta,\gamma}(C) &\simeq L(\nu_1)\circ\cdots\circ L(\nu_t)=\ov\Delta(\nu).
\end{aligned}
\]
In each product the roots already occur in decreasing order, and each occurs only once, so the grading shift in the definition of the proper standard module is zero.

Since $F_{\beta,\gamma}$ is exact on the modules under consideration and commutes with grading shifts, \eqref{eq:B-extension-dual-PBW} gives
\[
[M_{\beta,\gamma}]=(1+q^2)r_\mu^*-q r_\nu^*.
\]
Now $\nu=(\delta',\zeta')$ in \textup{(B17)} and \textup{(B22)}, and $\nu=(\beta+\gamma)$ in \textup{(B25)}. Thus the resolutions in parts~\textup{(5)} and~\textup{(6)} of Theorem~\ref{thm:main-1 type B} give
\[
[L(\beta,\gamma)]
= r_{\beta,\gamma}^* - q^2r_{\delta,\zeta}^*
  - q[M_{\beta,\gamma}] + q^4r_\nu^*.
\]
Substituting the expression for $[M_{\beta,\gamma}]$ yields~\eqref{eq:type-B-exceptional-dual-PBW}.

\end{proof}

\begin{cor}\label{cor:length-two-dual-canonical}
For positive roots $\beta\succ\gamma$, we have $[L(\beta,\gamma)]=b_{\beta,\gamma}^*$.
\end{cor}

\begin{proof}
Put $\lambda=(\beta,\gamma)$. By Theorem~\ref{thm:classification of simples}, $r_\eta^*=[\ov\Delta(\eta)]$ is $[L(\eta)]$ plus a linear combination of $[L(\xi)]$ with $\xi\precneqq\eta$. Inverting this unitriangular change of basis in weight $\beta+\gamma$ shows that $[L(\lambda)]-r_\lambda^*$ is a linear combination of $r_\xi^*$ with $\xi\precneqq\lambda$.

By Theorem~\ref{thm:length-two-dual-PBW}, the coefficient of $r_\lambda^*$ is $1$, and the coefficient of every other term belongs to $q\Z[q]$. Since $L(\lambda)$ is self-dual, its class is fixed by the dual bar involution under Theorem~\ref{thm:KLR-categorification}. Proposition~\ref{prop:dual-canonical-triangularity} now gives $[L(\lambda)]=b_\lambda^*$.
\end{proof}

\begin{rem}
For a repeated root, $\ov\Delta(\beta^2)=L(\beta^2)$ is simple and self-dual. Hence $r_{\beta^2}^*=[L(\beta^2)]$ is fixed by the dual bar involution, and Proposition~\ref{prop:dual-canonical-triangularity} gives $b_{\beta^2}^*=r_{\beta^2}^*$.

The expansion of $b_{\beta,\gamma}^*$ may contain terms indexed by partitions of length three. These include $(\delta^a,\zeta^b)$ in cases (B16) and (B21), and $\mu$ in cases (B17) and (B22).
\end{rem}

\section{Dual Levendorskii–Soibelman formulas}\label{sec:dual-ls}

\subsection{Categorical dual LS sequences}\label{subsec:categorical-dual-ls}

Let $(\beta,\gamma)$ be a pair of positive roots with $\beta\succ\gamma$. By the results in Section~\ref{sec:resolutions}, we have a resolution
\begin{equation}\label{eq:dual-ls-resolution}
0\longrightarrow K_2\longrightarrow K_1
\longrightarrow L(\beta)\circ L(\gamma)
\longrightarrow L(\beta,\gamma)\longrightarrow0,
\end{equation}
where $K_1$ and $K_2$ are allowed to be zero. Since $D^*$ is exact and $L(\beta,\gamma)$ is self-dual, dualizing~\eqref{eq:dual-ls-resolution} gives a coresolution of $L(\beta,\gamma)$. By~\eqref{eq:graded-duality}, this coresolution begins with $L(\beta,\gamma)\hookrightarrow q^{(\beta\mid\gamma)}L(\gamma)\circ L(\beta)$. We then splice the two sequences to obtain
\begin{equation}\label{eq:categorical-dual-ls}
\begin{aligned}
0&\longrightarrow K_2\longrightarrow K_1
\longrightarrow L(\beta)\circ L(\gamma)\\
&\longrightarrow q^{(\beta\mid\gamma)}L(\gamma)\circ L(\beta)
\longrightarrow D^*K_1\longrightarrow D^*K_2\longrightarrow0.
\end{aligned}
\end{equation}
The middle morphism is the canonical quotient onto $L(\beta,\gamma)$ followed by its inclusion into $q^{(\beta\mid\gamma)}L(\gamma)\circ L(\beta)$.

For example, consider case \textup{(B23)} in type $B_n$, with $\beta=[a_1,b_1]$, $\gamma=(i_2,j_2)$, and $a_1=i_2+1\leq b_1<j_2$. Theorem~\ref{thm:main-1 type B} gives
\[
0\longrightarrow q^2L((b_1,j_2))
\longrightarrow L(\beta)\circ L(\gamma)
\longrightarrow L(\beta,\gamma)\longrightarrow0.
\]
Since $(\beta\mid\gamma)=-2$, splicing with its dual gives
\[
0\longrightarrow q^2L((b_1,j_2))
\longrightarrow L(\beta)\circ L(\gamma)
\longrightarrow q^{-2}L(\gamma)\circ L(\beta)
\longrightarrow q^{-2}L((b_1,j_2))\longrightarrow0.
\]

\subsection{Explicit dual Levendorskii--Soibelman formulas}\label{subsec:explicit-dual-ls}

By~\eqref{eq:categorical-dual-ls}, we obtain
\[
r_\gamma^*r_\beta^*
-q^{-(\beta\mid\gamma)}r_\beta^*r_\gamma^*
=
q^{-(\beta\mid\gamma)}
\sum_{j=1}^2(-1)^{j-1}
\bigl([D^*K_j]-[K_j]\bigr).
\]
The right-hand side is not necessarily given in terms of the dual PBW basis. Note that if $K_j\simeq q^a\bar\Delta(\lambda)$, then $[K_j]=q^a r_\lambda^*$, whereas $[D^*K_j]=q^{-a}[\bar\nabla(\lambda)]$ by~\eqref{eq:graded-duality}.

For example, consider case \textup{(C16)} of Theorem~\ref{thm:main-1 type C}, where $\beta=(i_1,j_1)$, $\gamma=(i_2,j_2)$, and $i_1>j_1>i_2>j_2\geq1$. As in that theorem, put $\delta=(i_1,i_2)$ and $\zeta=(j_1,j_2)$, and set $\delta'=(i_1,j_2)$ and $\zeta'=(j_1,i_2)$. The corresponding categorical dual LS sequence~\eqref{eq:categorical-dual-ls} is
\[
0\longrightarrow qL(\delta)\circ L(\zeta)
\longrightarrow L(\beta)\circ L(\gamma)
\longrightarrow L(\gamma)\circ L(\beta)
\longrightarrow q^{-1}L(\zeta)\circ L(\delta)
\longrightarrow0,
\]
which gives $r_\gamma^*r_\beta^*-r_\beta^*r_\gamma^* =q^{-1}r_\zeta^*r_\delta^* -q\,r_\delta^*r_\zeta^*$. But the right-hand side is not an expansion in the dual PBW basis, since $r_\zeta^*r_\delta^*$ is not in dual PBW order. The pair $(\delta,\zeta)$ belongs to case \textup{(C14)}, whose auxiliary pair $(\delta',\zeta')$ is order-minimal by case \textup{(C12)}. The sequence~\eqref{eq:categorical-dual-ls} for $(\delta,\zeta)$ gives
\[
r_\zeta^*r_\delta^*-r_\delta^*r_\zeta^*
=(q^{-1}-q)r_{\delta',\zeta'}^*.
\]
Substituting this into the preceding identity yields the dual LS formula
\[
r_\gamma^*r_\beta^*-r_\beta^*r_\gamma^*
=(q^{-1}-q)r_{\delta,\zeta}^*
+(q^{-2}-1)r_{\delta',\zeta'}^*.
\]

In \textup{(C16)}, only $K_1$ contributes to the alternating sum, since $K_2=0$. In type $D$, $K_2$ is nonzero precisely in cases \textup{(D6)}, \textup{(D11)}, and \textup{(D14)}; see parts~\textup{(3)} and~\textup{(4)} of Theorem~\ref{thm:main-1 type D}. In these three cases the sum also contains the term $[K_2]-[D^*K_2]$. In the exceptional type $B$ cases \textup{(B17)}, \textup{(B22)}, and \textup{(B25)}, the proof of Theorem~\ref{thm:length-two-dual-PBW} gives $[M_{\beta,\gamma}]=(1+q^2)r_\mu^*-q r_\nu^*$, where $\mu$ and $\nu$ are listed in part~\textup{(2)} of that theorem. Graded duality then gives $[D^*M_{\beta,\gamma}]=(1+q^{-2})[\bar\nabla(\mu)]-q^{-1}[\bar\nabla(\nu)]$. In both types, we use the dual LS relations to rewrite any remaining products in dual PBW order, as in \textup{(C16)}.

In summary, for the fixed convex order in each classical type, we obtain explicit coefficients in the dual PBW form of the Levendorskii--Soibelman formula~\cite{LS} for $\beta\succ\gamma$ (see~\cite[Theorem~4.24]{Ki}),
\begin{equation}\label{eq:dual-ls-formula}
r_\gamma^*r_\beta^*
-q^{-(\beta\mid\gamma)}r_\beta^*r_\gamma^*
=
\sum_{\lambda\precneqq(\beta,\gamma)}
c_{\beta,\gamma}^{\lambda}(q)r_\lambda^*,
\qquad
c_{\beta,\gamma}^{\lambda}(q)\in\mathbb Z[q,q^{-1}].
\end{equation}
See also~\cite{JKU23,JKU24} for related formulas for quantum superalgebras.

\raggedbottom

We list the expansions in~\eqref{eq:dual-ls-formula} for the cases classified in Section~\ref{sec:resolutions}.

\subsubsection{Type $A$}\label{subsubsec:dual-ls-A}

In cases \textup{(A1)}, \textup{(A2)}, \textup{(A3)}, and \textup{(A6)}, the pair $(\beta,\gamma)$ is order-minimal; in case \textup{(A5)}, it is a minimal pair. The remaining case is \textup{(A4)}. The corresponding dual LS relations are
\begin{align*}
\textup{(A1)}\qquad
&r_\gamma^*r_\beta^*
-q^{-1}r_\beta^*r_\gamma^*=0,\\
\textup{(A2)}\qquad
&r_\gamma^*r_\beta^*
-r_\beta^*r_\gamma^*=0,\\
\textup{(A3)}\qquad
&r_\gamma^*r_\beta^*
-q^{-1}r_\beta^*r_\gamma^*=0,\\
\textup{(A6)}\qquad
&r_\gamma^*r_\beta^*
-r_\beta^*r_\gamma^*=0,\\
\textup{(A5)}\qquad
&r_\gamma^*r_\beta^*
-q\,r_\beta^*r_\gamma^*
=(1-q^2)r_{[a_2,b_1]}^*,\\
\textup{(A4)}\qquad
&r_\gamma^*r_\beta^*
-r_\beta^*r_\gamma^*
=(q^{-1}-q)\,
r_{([a_1,b_2],[a_2,b_1])}^*.
\end{align*}

\Needspace{16\baselineskip}
\subsubsection{Type $B$}

\begingroup
\small
\setlength{\jot}{2pt}
\setlength{\abovedisplayskip}{4pt}
\setlength{\belowdisplayskip}{4pt}
\setlength{\abovedisplayshortskip}{2pt}
\setlength{\belowdisplayshortskip}{2pt}
\setlength{\multicolsep}{4pt}
\setlength{\columnsep}{14pt}
\renewcommand{\arraystretch}{1.15}

\Needspace{8\baselineskip}
\noindent\emph{Cases with order-minimal representatives.}

\[
\begin{array}{@{}r@{\;}l@{\qquad}r@{\;}l@{}}
\textup{(B2)} &
r_\gamma^*r_\beta^*-q^{-2}r_\beta^*r_\gamma^*=0, &
\textup{(B4)} &
r_\gamma^*r_\beta^*-r_\beta^*r_\gamma^*=0, \\
\textup{(B5)} &
r_\gamma^*r_\beta^*-q^{-2}r_\beta^*r_\gamma^*=0, &
\textup{(B8)} &
r_\gamma^*r_\beta^*-r_\beta^*r_\gamma^*=0, \\
\textup{(B9)} &
r_\gamma^*r_\beta^*-r_\beta^*r_\gamma^*=0, &
\textup{(B10)} &
r_\gamma^*r_\beta^*-q^{-2}r_\beta^*r_\gamma^*=0, \\
\textup{(B12)} &
r_\gamma^*r_\beta^*-q^{-2}r_\beta^*r_\gamma^*=0, &
\textup{(B13)} &
r_\gamma^*r_\beta^*-r_\beta^*r_\gamma^*=0, \\
\textup{(B14)} &
r_\gamma^*r_\beta^*-q^{-2}r_\beta^*r_\gamma^*=0, &
\textup{(B18)} &
r_\gamma^*r_\beta^*-r_\beta^*r_\gamma^*=0, \\
\textup{(B19)} &
r_\gamma^*r_\beta^*-q^{-2}r_\beta^*r_\gamma^*=0, &
\textup{(B26)} &
r_\gamma^*r_\beta^*-r_\beta^*r_\gamma^*=0, \\
\textup{(B27)} &
r_\gamma^*r_\beta^*-q^{-2}r_\beta^*r_\gamma^*=0, &
\textup{(B30)} &
r_\gamma^*r_\beta^*-r_\beta^*r_\gamma^*=0, \\
\textup{(B31)} &
r_\gamma^*r_\beta^*-q^{-2}r_\beta^*r_\gamma^*=0, &
\textup{(B32)} &
r_\gamma^*r_\beta^*-r_\beta^*r_\gamma^*=0, \\
\textup{(B33)} &
r_\gamma^*r_\beta^*-q^{-2}r_\beta^*r_\gamma^*=0, &
\textup{(B36)} &
r_\gamma^*r_\beta^*-r_\beta^*r_\gamma^*=0.
\end{array}
\]
\medskip
\Needspace{8\baselineskip}
\noindent\emph{Cases with minimal-pair representatives.}
\[
\begin{array}{@{}r@{\;}l@{\qquad}r@{\;}l@{}}
\textup{(B1)} &
r_\gamma^*r_\beta^*-r_\beta^*r_\gamma^*
=(q^{-1}-q)r_{(k_2,k_1)}^*, &
\textup{(B7)} &
r_\gamma^*r_\beta^*-q^2r_\beta^*r_\gamma^*
=(1-q^4)r_{(0,b_1)}^*, \\
\textup{(B29)} &
r_\gamma^*r_\beta^*-q^2r_\beta^*r_\gamma^*
=(1-q^4)r_{(i_2,b_1)}^*, &
\textup{(B35)} &
r_\gamma^*r_\beta^*-q^2r_\beta^*r_\gamma^*
=(1-q^4)r_{[a_2,b_1]}^*.
\end{array}
\]
\medskip
\Needspace{9\baselineskip}
\noindent\emph{Remaining cases.}

\begin{multicols}{2}
\raggedcolumns

\setlength{\abovedisplayskip}{2pt}
\setlength{\belowdisplayskip}{2pt}
\setlength{\abovedisplayshortskip}{1pt}
\setlength{\belowdisplayshortskip}{1pt}

\begin{align*}
\textup{(B3)}\quad
&r_\gamma^*r_\beta^*-r_\beta^*r_\gamma^*\\
&=(q^{-2}-q^2)r_{((0,i_1),(k_2,j_1))}^*,
\end{align*}

\begin{align*}
\textup{(B6)}\quad
&r_\gamma^*r_\beta^*-r_\beta^*r_\gamma^*\\
&=(q^{-2}-q^2)r_{([a_1,k_2],(0,b_1))}^*,
\end{align*}

\begin{align*}
\textup{(B11)}\quad
&r_\gamma^*r_\beta^*-r_\beta^*r_\gamma^*\\
&=(q^{-2}-q^2)r_{((0,j_2),(i_2,k_1))}^*,
\end{align*}

\begin{align*}
\textup{(B15)}\quad
&r_\gamma^*r_\beta^*-r_\beta^*r_\gamma^*\\
&=(q^{-2}-q^2)r_{((i_1,j_2),(i_2,j_1))}^*,
\end{align*}

\begin{align*}
\textup{(B16)}\quad
&r_\gamma^*r_\beta^*-q^{-2}r_\beta^*r_\gamma^*\\
&=(q^{-4}-1)r_{((0,i_1)^2,(i_2,j_1))}^*,
\end{align*}

\begin{align*}
\textup{(B17)}\quad
&r_\gamma^*r_\beta^*-r_\beta^*r_\gamma^*\\
&=(q^{-3}+q^{-1}-q-q^3)\\
&\quad\cdot\,r_{((0,i_1),(0,j_2),(i_2,j_1))}^*\\
&\quad+(q^{-2}-q^2)r_{((j_2,j_1),(i_2,i_1))}^*\\
&\quad+(q^{-4}-q^{-2}-2+q^2+q^4)\\
&\quad\cdot\,r_{((j_2,i_1),(i_2,j_1))}^*,
\end{align*}

\begin{align*}
\textup{(B20)}\quad
&r_\gamma^*r_\beta^*-r_\beta^*r_\gamma^*\\
&=(q^{-2}-q^2)r_{([a_1,i_2],(b_1,j_2))}^*,
\end{align*}

\begin{align*}
\textup{(B21)}\quad
&r_\gamma^*r_\beta^*-q^{-2}r_\beta^*r_\gamma^*\\
&=(q^{-4}-1)r_{([a_1,i_2],(0,j_2)^2)}^*,
\end{align*}

\begin{align*}
\textup{(B22)}\quad
&r_\gamma^*r_\beta^*-r_\beta^*r_\gamma^*\\
&=(q^{-2}-q^2)r_{([a_1,j_2],(i_2,b_1))}^*\\
&\quad+(q^{-3}+q^{-1}-q-q^3)\\
&\quad\cdot\,r_{([a_1,i_2],(0,b_1),(0,j_2))}^*\\
&\quad+(q^{-4}-q^{-2}-2+q^2+q^4)\\
&\quad\cdot\,r_{([a_1,i_2],(j_2,b_1))}^*,
\end{align*}

\begin{align*}
\textup{(B23)}\quad
&r_\gamma^*r_\beta^*-q^2r_\beta^*r_\gamma^*\\
&=(1-q^4)r_{(b_1,j_2)}^*,
\end{align*}

\begin{align*}
\textup{(B24)}\quad
&r_\gamma^*r_\beta^*-r_\beta^*r_\gamma^*\\
&=(q^{-2}-q^2)r_{(0,b_1)^2}^*,
\end{align*}

\begin{align*}
\textup{(B25)}\quad
&r_\gamma^*r_\beta^*-q^2r_\beta^*r_\gamma^*\\
&=(1-q^4)r_{([a_1,j_2],(i_2,b_1))}^*\\
&\quad+(q^{-1}+q-q^3-q^5)r_{((0,b_1),(0,j_2))}^*\\
&\quad+(q^{-2}-1-2q^2+q^4+q^6)r_{(j_2,b_1)}^*,
\end{align*}

\begin{align*}
\textup{(B28)}\quad
&r_\gamma^*r_\beta^*-r_\beta^*r_\gamma^*\\
&=(q^{-2}-q^2)r_{([a_1,j_2],(i_2,b_1))}^*,
\end{align*}

\begin{align*}
\textup{(B34)}\quad
&r_\gamma^*r_\beta^*-r_\beta^*r_\gamma^*\\
&=(q^{-2}-q^2)r_{([a_1,b_2],[a_2,b_1])}^*.
\end{align*}

\end{multicols}
\endgroup
\Needspace{16\baselineskip}
\subsubsection{Type $C$}

\begingroup
\small
\setlength{\jot}{2pt}
\setlength{\abovedisplayskip}{4pt}
\setlength{\belowdisplayskip}{4pt}
\setlength{\abovedisplayshortskip}{2pt}
\setlength{\belowdisplayshortskip}{2pt}
\setlength{\multicolsep}{4pt}
\setlength{\columnsep}{14pt}
\renewcommand{\arraystretch}{1.15}

\Needspace{8\baselineskip}
\noindent\emph{Cases with order-minimal representatives.}

\[
\begin{array}{@{}r@{\;}l@{\qquad}r@{\;}l@{}}
\textup{(C1)} &
r_\gamma^*r_\beta^*-r_\beta^*r_\gamma^*=0, &
\textup{(C2)} &
r_\gamma^*r_\beta^*-q^{-2}r_\beta^*r_\gamma^*=0, \\
\textup{(C5)} &
r_\gamma^*r_\beta^*-r_\beta^*r_\gamma^*=0, &
\textup{(C6)} &
r_\gamma^*r_\beta^*-q^{-2}r_\beta^*r_\gamma^*=0, \\
\textup{(C9)} &
r_\gamma^*r_\beta^*-r_\beta^*r_\gamma^*=0, &
\textup{(C10)} &
r_\gamma^*r_\beta^*-q^{-1}r_\beta^*r_\gamma^*=0, \\
\textup{(C11)} &
r_\gamma^*r_\beta^*-q^{-2}r_\beta^*r_\gamma^*=0, &
\textup{(C12)} &
r_\gamma^*r_\beta^*-r_\beta^*r_\gamma^*=0, \\
\textup{(C13)} &
r_\gamma^*r_\beta^*-q^{-1}r_\beta^*r_\gamma^*=0, &
\textup{(C18)} &
r_\gamma^*r_\beta^*-r_\beta^*r_\gamma^*=0, \\
\textup{(C19)} &
r_\gamma^*r_\beta^*-q^{-1}r_\beta^*r_\gamma^*=0, &
\textup{(C26)} &
r_\gamma^*r_\beta^*-r_\beta^*r_\gamma^*=0, \\
\textup{(C27)} &
r_\gamma^*r_\beta^*-q^{-1}r_\beta^*r_\gamma^*=0, &
\textup{(C30)} &
r_\gamma^*r_\beta^*-r_\beta^*r_\gamma^*=0, \\
\textup{(C31)} &
r_\gamma^*r_\beta^*-q^{-1}r_\beta^*r_\gamma^*=0, &
\textup{(C32)} &
r_\gamma^*r_\beta^*-r_\beta^*r_\gamma^*=0, \\
\textup{(C33)} &
r_\gamma^*r_\beta^*-q^{-1}r_\beta^*r_\gamma^*=0, &
\textup{(C36)} &
r_\gamma^*r_\beta^*-r_\beta^*r_\gamma^*=0.
\end{array}
\]
\medskip
\Needspace{8\baselineskip}
\noindent\emph{Cases with minimal-pair representatives.}

\[
\begin{array}{@{}r@{\;}l@{\qquad}r@{\;}l@{}}
\textup{(C8)} &
r_\gamma^*r_\beta^*-q^2r_\beta^*r_\gamma^*=(1-q^4)r_{(b_1,i_2)}^*, &
\textup{(C23)} &
r_\gamma^*r_\beta^*-q\,r_\beta^*r_\gamma^*=(1-q^2)r_{(i_2,b_1)}^*, \\
\textup{(C24)} &
r_\gamma^*r_\beta^*-r_\beta^*r_\gamma^*=(q^{-1}-q)r_{(b_1,b_1)}^*, &
\textup{(C29)} &
r_\gamma^*r_\beta^*-q\,r_\beta^*r_\gamma^*=(1-q^2)r_{(b_1,j_2)}^*, \\
\multicolumn{4}{c}{
\textup{(C35)}\quad
r_\gamma^*r_\beta^*-q\,r_\beta^*r_\gamma^*=(1-q^2)r_{[a_2,b_1]}^*.
}
\end{array}
\]

\medskip
\Needspace{9\baselineskip}
\noindent\emph{Remaining cases.}

\begin{multicols}{2}

\raggedcolumns

\setlength{\abovedisplayskip}{2pt}

\setlength{\belowdisplayskip}{2pt}

\setlength{\abovedisplayshortskip}{1pt}

\setlength{\belowdisplayshortskip}{1pt}

\begin{align*}
\textup{(C3)}\quad
&r_\gamma^*r_\beta^*-r_\beta^*r_\gamma^*\\&=(q^{-2}-q^2)r_{((i_1,i_2),(j_1,i_2))}^*,
\end{align*}

\begin{align*}
\textup{(C4)}\quad
&r_\gamma^*r_\beta^*-r_\beta^*r_\gamma^*\\&=(q^{-2}-q^2)r_{(i_1,i_2)^2}^*,
\end{align*}

\begin{align*}
\textup{(C7)}\quad
&r_\gamma^*r_\beta^*-r_\beta^*r_\gamma^*\\&=(q^{-2}-q^2)r_{([a_1,i_2],(b_1,i_2))}^*,
\end{align*}

\begin{align*}
\textup{(C14)}\quad
&r_\gamma^*r_\beta^*-r_\beta^*r_\gamma^*\\&=(q^{-1}-q)r_{((i_1,j_2),(i_2,j_1))}^*,
\end{align*}

\begin{align*}
\textup{(C15)}\quad
&r_\gamma^*r_\beta^*-q^{-1}r_\beta^*r_\gamma^*\\&=(q^{-2}-1)r_{((i_1,j_2),(j_1,j_1))}^*,
\end{align*}

\begin{align*}
\textup{(C16)}\quad
&r_\gamma^*r_\beta^*-r_\beta^*r_\gamma^*\\&=(q^{-1}-q)r_{((i_1,i_2),(j_1,j_2))}^*\\&\quad+(q^{-2}-1)r_{((i_1,j_2),(j_1,i_2))}^*,
\end{align*}

\begin{align*}
\textup{(C17)}\quad
&r_\gamma^*r_\beta^*-r_\beta^*r_\gamma^*\\&=(q^{-2}-q^2)r_{((i_1,i_2),(i_1,j_2))}^*,
\end{align*}

\begin{align*}
\textup{(C20)}\quad
&r_\gamma^*r_\beta^*-r_\beta^*r_\gamma^*\\&=(q^{-1}-q)r_{([a_1,j_2],(i_2,b_1))}^*,
\end{align*}

\begin{align*}
\textup{(C21)}\quad
&r_\gamma^*r_\beta^*-q^{-1}r_\beta^*r_\gamma^*\\&=(q^{-2}-1)r_{([a_1,j_2],(b_1,b_1))}^*,
\end{align*}

\begin{align*}
\textup{(C22)}\quad
&r_\gamma^*r_\beta^*-r_\beta^*r_\gamma^*\\&=(q^{-1}-q)r_{([a_1,i_2],(b_1,j_2))}^*\\&\quad+(q^{-2}-1)r_{([a_1,j_2],(b_1,i_2))}^*,
\end{align*}

\begin{align*}
\textup{(C25)}\quad
&r_\gamma^*r_\beta^*-q\,r_\beta^*r_\gamma^*\\&=(1-q^2)r_{([a_1,i_2],(b_1,j_2))}^*\\&\quad+(q^{-1}-q)r_{(b_1,i_2)}^*,
\end{align*}

\begin{align*}
\textup{(C28)}\quad
&r_\gamma^*r_\beta^*-r_\beta^*r_\gamma^*\\&=(q^{-1}-q)r_{([a_1,i_2],(b_1,j_2))}^*,
\end{align*}

\begin{align*}
\textup{(C34)}\quad
&r_\gamma^*r_\beta^*-r_\beta^*r_\gamma^*\\&=(q^{-1}-q)r_{([a_1,b_2],[a_2,b_1])}^*.
\end{align*}

\end{multicols}

\endgroup

\Needspace{16\baselineskip}
\subsubsection{Type $D$}\label{subsubsec:dual-ls-D}

\begingroup
\small
\setlength{\jot}{2pt}
\setlength{\abovedisplayskip}{4pt}
\setlength{\belowdisplayskip}{4pt}
\setlength{\abovedisplayshortskip}{2pt}
\setlength{\belowdisplayshortskip}{2pt}
\setlength{\multicolsep}{4pt}
\setlength{\columnsep}{14pt}
\renewcommand{\arraystretch}{1.15}

\Needspace{8\baselineskip}
\noindent\emph{Cases with order-minimal representatives.}

\[
\begin{array}{@{}r@{\;}l@{\qquad}r@{\;}l@{}}
\textup{(D1)} &
r_\gamma^*r_\beta^*-q^{-1}r_\beta^*r_\gamma^*=0, &
\textup{(D2)} &
r_\gamma^*r_\beta^*-r_\beta^*r_\gamma^*=0, \\
\textup{(D3)} &
r_\gamma^*r_\beta^*-q^{-1}r_\beta^*r_\gamma^*=0, &
\textup{(D5)} &
r_\gamma^*r_\beta^*-q^{-1}r_\beta^*r_\gamma^*=0, \\
\textup{(D7)} &
r_\gamma^*r_\beta^*-r_\beta^*r_\gamma^*=0, &
\textup{(D8)} &
r_\gamma^*r_\beta^*-q^{-1}r_\beta^*r_\gamma^*=0, \\
\textup{(D10)} &
r_\gamma^*r_\beta^*-q^{-1}r_\beta^*r_\gamma^*=0, &
\textup{(D13)} &
r_\gamma^*r_\beta^*-r_\beta^*r_\gamma^*=0, \\
\textup{(D15)} &
r_\gamma^*r_\beta^*-r_\beta^*r_\gamma^*=0, &
\textup{(D16)} &
r_\gamma^*r_\beta^*-q^{-1}r_\beta^*r_\gamma^*=0, \\
\textup{(D19)} &
r_\gamma^*r_\beta^*-r_\beta^*r_\gamma^*=0, &
\textup{(D20)} &
r_\gamma^*r_\beta^*-q^{-1}r_\beta^*r_\gamma^*=0, \\
\textup{(D21)} &
r_\gamma^*r_\beta^*-r_\beta^*r_\gamma^*=0, &
\textup{(D22)} &
r_\gamma^*r_\beta^*-q^{-1}r_\beta^*r_\gamma^*=0, \\
\multicolumn{4}{c}{
\textup{(D25)}\quad
r_\gamma^*r_\beta^*-r_\beta^*r_\gamma^*=0.
}
\end{array}
\]
\medskip
\Needspace{8\baselineskip}
\noindent\emph{Cases with minimal-pair representatives.}

\[
\begin{array}{@{}r@{\;}l@{\qquad}r@{\;}l@{}}
\textup{(D12)} &
r_\gamma^*r_\beta^*-q\,r_\beta^*r_\gamma^*=(1-q^2)r_{(i_2,b_1)}^*, &
\textup{(D18)} &
r_\gamma^*r_\beta^*-q\,r_\beta^*r_\gamma^*=(1-q^2)r_{(b_1,j_2)}^*, \\
\multicolumn{4}{c}{
\textup{(D24)}\quad
r_\gamma^*r_\beta^*-q\,r_\beta^*r_\gamma^*=(1-q^2)r_{[a_2,b_1]}^*.
}
\end{array}
\]
\medskip
\Needspace{9\baselineskip}
\noindent\emph{Remaining cases.}

\begin{multicols}{2}

\raggedcolumns

\setlength{\abovedisplayskip}{2pt}

\setlength{\belowdisplayskip}{2pt}

\setlength{\abovedisplayshortskip}{1pt}

\setlength{\belowdisplayshortskip}{1pt}

\begin{align*}
\textup{(D4)}\quad
&r_\gamma^*r_\beta^*-r_\beta^*r_\gamma^*\\&=(q^{-1}-q)r_{((i_1,j_2),(i_2,j_1))}^*,
\end{align*}

\begin{align*}
\textup{(D6)}\quad
&r_\gamma^*r_\beta^*-r_\beta^*r_\gamma^*\\&=(q^{-1}-q)r_{((i_1,i_2),(j_1,j_2))}^*\\&\quad-(1-q^2)r_{((i_1,j_2),(j_1,i_2))}^*,
\end{align*}

\begin{align*}
\textup{(D9)}\quad
&r_\gamma^*r_\beta^*-r_\beta^*r_\gamma^*\\&=(q^{-1}-q)r_{([a_1,j_2],(i_2,b_1))}^*,
\end{align*}

\begin{align*}
\textup{(D11)}\quad
&r_\gamma^*r_\beta^*-r_\beta^*r_\gamma^*\\&=(q^{-1}-q)r_{([a_1,i_2],(b_1,j_2))}^*\\&\quad-(1-q^2)r_{([a_1,j_2],(b_1,i_2))}^*,
\end{align*}

\begin{align*}
\textup{(D14)}\quad
&r_\gamma^*r_\beta^*-q\,r_\beta^*r_\gamma^*\\&=(1-q^2)r_{([a_1,i_2],(b_1,j_2))}^*\\&\quad-q(1-q^2)r_{(b_1,i_2)}^*,
\end{align*}

\begin{align*}
\textup{(D17)}\quad
&r_\gamma^*r_\beta^*-r_\beta^*r_\gamma^*\\&=(q^{-1}-q)r_{([a_1,i_2],(b_1,j_2))}^*,
\end{align*}

\begin{align*}
\textup{(D23)}\quad
&r_\gamma^*r_\beta^*-r_\beta^*r_\gamma^*\\&=(q^{-1}-q)r_{([a_1,b_2],[a_2,b_1])}^*.
\end{align*}

\end{multicols}

\endgroup

\subsection{A presentation of \texorpdfstring{$\mathcal{A}_q(\mathfrak{n})$}{A\_q(n)} by dual LS relations}	\label{subsec:dual-ls-presentation}

Let $\Phi^+=\{\beta_1,\ldots,\beta_N\}$ be the set of positive roots, indexed so that $\beta_1\prec\cdots\prec\beta_N$ in the convex order of Section~\ref{subsec:lyndon-words}. In this subsection, let $\mathcal F:={\bf A}\langle x_\beta\mid \beta\in\Phi^+\rangle$ be the free associative ${\bf A}$-algebra. For a Kostant partition $\lambda=(\gamma_1,\ldots,\gamma_r)$, put $x_\lambda:=q^{d({\bf c}(\lambda))} x_{\gamma_1}\cdots x_{\gamma_r}$. Thus $x_{\beta^m}=q_\beta^{m(m-1)/2}x_\beta^m$, and the assignment $x_\beta\mapsto r_\beta^*$ sends $x_\lambda$ to $r_{\bi}^*({\bf c}(\lambda))=[\bar\Delta(\lambda)]$.

Let $c_{\beta,\gamma}^\lambda(q)$ be the coefficients in~\eqref{eq:dual-ls-formula}. Define $\mathcal A$ to be the quotient of $\mathcal F$ by the relations
\[
x_\gamma x_\beta-q^{-(\beta\mid\gamma)}x_\beta x_\gamma
=\sum_{\lambda\precneqq(\beta,\gamma)}
c_{\beta,\gamma}^\lambda(q)x_\lambda
\qquad(\beta\succ\gamma).
\]
The map $x_\beta\mapsto r_\beta^*$ induces an ${\bf A}$-algebra homomorphism $\pi:\mathcal A\longrightarrow\mathbf f_{\bf A}^*$. Together with the explicit formulas for $c_{\beta,\gamma}^\lambda(q)$ in Section~\ref{subsec:explicit-dual-ls}, the following proposition gives a presentation of the ${\bf A}$-form $\mathbf f_{\bf A}^*$ of $\mathcal{A}_q(\mathfrak{n})$.

\begin{prop}
The map $\pi$ is an isomorphism of ${\bf A}$-algebras. Thus $\mathbf f_{\bf A}^*$ is generated by the dual root vectors $r_\beta^*$, $\beta\in\Phi^+$, subject only to the relations~\eqref{eq:dual-ls-formula}.
\end{prop}

\appendix
\section{Proofs of the reflection-functor formulas}\label{app:reflection-formulas}

\raggedbottom
We prove the remaining reflection formulas of Section~\ref{subsec:cuspidal-modules-reflection}. For brevity, write $T_i'=T_i^{-1}$. Since the reflection functors $S_i$ and $S_i'$ are equivalences on their respective domains and categorify $T_i$ and $T_i'$, respectively, it suffices to check each formula in the Grothendieck group. To prove one of the formulas $S_iL(\beta)\simeq L(\gamma)$ stated in Section~\ref{subsec:cuspidal-modules-reflection}, it suffices to verify $T_i(r_\beta^+)=r_\gamma^+$. Indeed, $[L(\beta)]=r_\beta^*=(1-q_\beta^2)r_\beta$, and the same factor occurs for $\gamma$ since $\gamma=s_i\beta$. We use the reduced expressions in~\eqref{eq:lyndon-reduced-expressions} to check this identity or, equivalently, $T_i'(r_\gamma^+)=r_\beta^+$.

For types $B$, $C$, and $D$, the subsystem generated by $\alpha_2,\ldots,\alpha_n$ is of type $A_{n-1}$, and the braid operators and the convex order $\prec$ restrict accordingly. For $k\ge2$, parts~\textup{(4)--(6)} of Lemmas~\ref{lem:type-B-reflection-cuspidal}--\ref{lem:type-D-reflection-cuspidal} follow from Lemma~\ref{lem:type-A-reflection-cuspidal} in this subsystem. In types $B$ and $C$, part~\textup{(6)} also allows $k=1$ when $i\ge3$. In that case $T_1$ fixes each of $E_i,\ldots,E_j$ and hence fixes $r_{[i,j]}^+$. We use braid and commutation relations freely and omit routine intermediate moves; for instance, in types $B$ and $C$ we also use the four-term relation $T_1T_2T_1T_2=T_2T_1T_2T_1$ and its inverse.

\subsection*{Type $A$}

Part~(1) of Lemma~\ref{lem:type-A-reflection-cuspidal} was proved in Section~\ref{subsubsec:cuspidal-reflection-A}. We prove parts~(2) and~(3). We use the elementary rank-two identities $T_aT_{a+1}(E_a)=E_{a+1}$ and $T_{a+1}T_a(E_{a+1})=E_a$, together with their inverse versions. These follow directly from the defining formulas for the braid operators.

For~(2), part~(1) gives $r_{[i,j]}^+=T_j'T_{j-1}'\cdots T_{i+1}'(E_i)$ for $i<j$. Hence
\[
T_i'(r_{[i,j]}^+)
=
(T_j'\cdots T_{i+2}')T_i'T_{i+1}'(E_i)
=
(T_j'\cdots T_{i+2}')(E_{i+1})
=
r_{[i+1,j]}^+.
\]
Replacing $i$ by $i-1$ gives~(2).

For~(3), part~(2) gives $r_{[i,j]}^+=T_iT_{i+1}\cdots T_{j-1}(E_j)$. If $k\le i-2$ or $k\ge j+2$, then $T_k(r_{[i,j]}^+)=r_{[i,j]}^+$ by commutativity. For $i+1\le k\le j-1$, the braid relation gives
\[
\begin{aligned}
T_k(r_{[i,j]}^+)
&=
(T_i\cdots T_{k-2})T_kT_{k-1}T_k
(T_{k+1}\cdots T_{j-1})(E_j)\\
&=
(T_i\cdots T_{k-2})T_{k-1}T_kT_{k-1}
(T_{k+1}\cdots T_{j-1})(E_j)\\
&=
(T_i\cdots T_{j-1})(E_j)
=
r_{[i,j]}^+.
\end{aligned}
\]
This proves~(3).

\subsection*{Type $B$}

Besides the relations used in type $A$, we use $T_1T_2T_1(E_2)=E_2$ and $T_2T_1T_2(E_1)=E_1$, together with the corresponding identities for $T_1'$ and $T_2'$.

For~(1), if $i=2$, then $T_2(r_{(0,2)}^+)=T_2T_1T_2(E_1)=E_1=r_{(0,1)}^+$. For $i\ge3$, moving $T_i$ through the blocks of the fixed reduced expression gives
\[
\begin{aligned}
T_i(r_{(0,i)}^+)
&=
T_i(T_1\cdots T_n)(T_1\cdots T_{n-1})\cdots
(T_1\cdots T_{n-i+2})(E_1)\\
&=\cdots\\
&=
(T_1\cdots T_n)\cdots
(T_1\cdots T_{n-i+3})T_2T_1T_2(E_1)\\
&=
(T_1\cdots T_n)\cdots
(T_1\cdots T_{n-i+3})(E_1)\\
&=
r_{(0,i-1)}^+.
\end{aligned}
\]
This proves~(1).

For~(2), the type $A_{n-1}$ Levi calculation gives $r_{[2,j]}^+=T_2T_3\cdots T_{j-1}(E_j)$, while the fixed reduced expression of type $B_n$ gives $r_{(1,j)}^+=T_1T_2\cdots T_{j-1}(E_j)$. Hence
\[
T_1(r_{[2,j]}^+)
=
T_1T_2\cdots T_{j-1}(E_j)
=
r_{(1,j)}^+,
\]
which proves~(2).

For~(3), the case $i=1$ is immediate. For $i\ge2$, repeated application of~(1) gives $r_{(0,i)}^+=T_i'T_{i-1}'\cdots T_2'(E_1)$. If $2\le k\le i-1$, the same three-term braid calculation as in Lemma~\ref{lem:type-A-reflection-cuspidal}(3) shows that $T_k'$ fixes this element, while for $k\ge i+2$ this follows directly from commutativity. Since $T_k=(T_k')^{-1}$, part~(3) follows.

For~(7), let $2\le i<j\le n$. Using the fixed reduced expression and successively applying the braid and commutation relations, we obtain
\[
\begin{aligned}
T_i(r_{(i,j)}^+)
&=
T_i(T_1\cdots T_n)\cdots
(T_1\cdots T_{n-i+2})
(T_1\cdots T_{j-i})(E_{j-i+1})\\
&=\cdots\\
&=
(T_1\cdots T_n)\cdots
(T_1\cdots T_{n-i+3})
T_2T_1T_2T_1
(T_3\cdots T_{n-i+2})
(T_2\cdots T_{j-i})(E_{j-i+1})\\
&=
(T_1\cdots T_n)\cdots
(T_1\cdots T_{n-i+3})
T_1T_2T_1T_2
(T_3\cdots T_{n-i+2})
(T_2\cdots T_{j-i})(E_{j-i+1})\\
&=
(T_1\cdots T_n)\cdots
(T_1\cdots T_{n-i+3})
T_1T_2T_1
(T_3\cdots T_{j-i+1})(E_{j-i+2})\\
&=
(T_1\cdots T_n)\cdots
(T_1\cdots T_{n-i+3})
(T_1\cdots T_{j-i+1})(E_{j-i+2})\\
&=
r_{(i-1,j)}^+.
\end{aligned}
\]
Here the middle equality is the four-term braid relation. This proves~(7).

For~(8), parts~(2) and~(7) give $r_{(i,j)}^+=T_i'\cdots T_2'T_1(r_{[2,j]}^+)$. Since $i<j-1$, $T_j$ commutes with all the operators preceding $r_{[2,j]}^+$. Thus, by Lemma~\ref{lem:type-A-reflection-cuspidal}(1),
\[
T_j(r_{(i,j)}^+)
=
T_i'\cdots T_2'T_1T_j(r_{[2,j]}^+)
=
T_i'\cdots T_2'T_1(r_{[2,j-1]}^+)
=
r_{(i,j-1)}^+.
\]
This proves~(8).

Finally, by~(2), (7), and~(8), $r_{(i,j)}^+=(T_i'\cdots T_2')(T_j'\cdots T_3')T_1(E_2)$. For~(9), if $2\le k\le i-1$, we apply the same braid calculation as in~(3) to the first string of operators; if $i+2\le k\le j-1$, we apply it to the second string; and if $k\ge j+2$, the assertion follows by commutativity. In every case $T_k'(r_{(i,j)}^+)=r_{(i,j)}^+$, so both $T_k'$ and $T_k$ fix $r_{(i,j)}^+$. This proves~(9).

\subsection*{Type $C$}

We use the same rank-two identities as in type $B$. From the fixed reduced expression, for $1\le j\le i\le n$ we have
\[
r_{(i,j)}^+
=
T_1(T_2T_1)\cdots(T_{i-1}\cdots T_1)
(T_i\cdots T_{i-j+2})(E_{i-j+1}).
\]
In particular, repeated braid and commutation relations give $r_{(i,1)}^+=T_1T_2\cdots T_{i-1}(E_i)$.

For~(1), using this expression and $i\ge3$, we obtain
\[
T_i(r_{(i,1)}^+)
=
(T_1\cdots T_{i-2})T_iT_{i-1}(E_i)
=
(T_1\cdots T_{i-2})(E_{i-1})
=
r_{(i-1,1)}^+.
\]

For~(2), the type $A_{n-1}$ Levi calculation gives $r_{[2,j]}^+=T_2T_3\cdots T_{j-1}(E_j)$, while the preceding formula gives $r_{(j,1)}^+=T_1T_2\cdots T_{j-1}(E_j)$. Hence $T_1(r_{[2,j]}^+)=r_{(j,1)}^+$, proving~(2).

For~(3), the cases $i\le2$ are immediate. If $i\ge3$, we use $r_{(i,1)}^+=T_1\cdots T_{i-1}(E_i)$. For $3\le k\le i-1$, the same three-term braid calculation as in Lemma~\ref{lem:type-A-reflection-cuspidal}(3) shows that $T_k$ fixes this element, while for $k\ge i+2$ this follows from commutativity. Thus~(3) follows.

For~(7), the case $i=2$ follows from $T_2T_1T_2(E_1)=E_1$. For $i\ge3$, moving $T_i$ through the triangular blocks of the fixed reduced expression gives
\[
\begin{aligned}
T_i(r_{(i,i)}^+)
&=
T_iT_1(T_2T_1)\cdots(T_{i-1}\cdots T_1)
(T_i\cdots T_2)(E_1)\\
&=\cdots\\
&=
T_1(T_2T_1)\cdots(T_{i-2}\cdots T_1)
(T_{i-1}\cdots T_2)(T_i\cdots T_3)
T_2T_1T_2(E_1)\\
&=
r_{(i-1,i-1)}^+.
\end{aligned}
\]
This proves~(7).

For~(8), we use the following consequence of the braid relations: for $2\le j\le m\le n$,
\[
T_jT_1(T_2T_1)\cdots(T_m\cdots T_1)
=
T_1(T_2T_1)\cdots(T_m\cdots T_1)T_{m-j+2}.
\]
This follows by induction on $m$, starting with the four-term braid relation when $m=2$.

Let $2\le j<i$ and put $k=i-j+1$. Applying this identity with $m=i-1$, and commuting $T_k$ past $T_i,\ldots,T_{k+2}$, gives
\[
\begin{aligned}
T_j(r_{(i,j)}^+)
&=
T_1(T_2T_1)\cdots(T_{i-1}\cdots T_1)
(T_i\cdots T_{k+2})T_kT_{k+1}(E_k)\\
&=
T_1(T_2T_1)\cdots(T_{i-1}\cdots T_1)
(T_i\cdots T_{k+2})(E_{k+1})\\
&=
r_{(i,j-1)}^+.
\end{aligned}
\]
Here we used $T_kT_{k+1}(E_k)=E_{k+1}$. The calculation also covers $j=2$ and $j=i-1$, with empty products omitted. This proves~(8).

For~(9), part~(8) gives $r_{(i,j)}^+=T_j'T_{j-1}'\cdots T_2'(r_{(i,1)}^+)$ for $2\le j<i<n $. Since $T_{i+1}'$ commutes with $T_j',\ldots,T_2'$, while the inverse of~(1) gives $T_{i+1}'(r_{(i,1)}^+)=r_{(i+1,1)}^+$, we have
\[
T_{i+1}'(r_{(i,j)}^+)
=
T_j'\cdots T_2'(r_{(i+1,1)}^+)
=
r_{(i+1,j)}^+.
\]
Replacing $i+1$ by $i$ and taking inverses gives~(9).

For~(10), suppose first that $2\le j<i$. By~(1), (8), and~(9),
\[
r_{(i,j)}^+
=
(T_j'\cdots T_2')(T_i'\cdots T_3')r_{(2,1)}^+.
\]
If $2\le k\le j-1$, the same braid calculation as in type $B$, part~(9), applies to the first string; if $j+2\le k\le i-1$, it applies to the second string; and if $k\ge i+2$, the assertion follows by commutativity. Thus $T_k'(r_{(i,j)}^+)=r_{(i,j)}^+$, so $T_k$ also fixes $r_{(i,j)}^+$.

If $j=i$, repeated application of~(7) gives $r_{(i,i)}^+=T_i'T_{i-1}'\cdots T_2'(E_1)$. The same braid calculation as in type $B$, part~(3), shows that this element is fixed by $T_k'$ for $2\le k\le i-1$, while the case $k\ge i+2$ follows from commutativity. This proves~(10).

\subsection*{Type $D$}

For an integer $m$, put $m^\vee=1$ if $m$ is odd and $m^\vee=2$ if $m$ is even. Besides the type $A$ rank-two identities, we use $T_aT_3(E_a)=E_3$ and $T_3T_a(E_3)=E_a$ for $a=1,2$, together with their inverse versions.

For $i\ge3$, the fixed reduced expression gives $r_{(i,1)}^+=T_1T_3T_4\cdots T_{i-1}(E_i)$. For $i=2$, we have $r_{(2,1)}^+=E_1$. For $2\le j\le i-2$, we also have
\[
r_{(i,j)}^+
=
T_1(T_3T_2)(T_4T_3T_1)(T_5T_4T_3T_2)\cdots
(T_{i-1}\cdots T_3T_{i^\vee})
(T_i\cdots T_{i-j+2})(E_{i-j+1}).
\]

For~(1), first let $j=1$. If $i=3$, then $T_3(r_{(3,1)}^+)=T_3T_1(E_3)=E_1=r_{(2,1)}^+$. For $i\ge4$,
\[
T_i(r_{(i,1)}^+)
=
T_1T_3\cdots T_{i-2}T_iT_{i-1}(E_i)
=
T_1T_3\cdots T_{i-2}(E_{i-1})
=
r_{(i-1,1)}^+.
\]
For $2\le j\le i-2$, put $t=i-j+1$. The braid relations give $(T_i\cdots T_3T_{i^\vee})T_k =T_{k-1}(T_i\cdots T_3T_{i^\vee})$ for $4\le k\le i$. Commuting $T_i$ past the initial blocks and applying this identity, we obtain
\[
\begin{aligned}
T_i(r_{(i,j)}^+)
&=
T_1(T_3T_2)\cdots
(T_{i-2}\cdots T_3T_{(i-1)^\vee})
(T_i\cdots T_3T_{i^\vee})
(T_i\cdots T_{t+1})(E_t)\\
&=
T_1(T_3T_2)\cdots
(T_{i-2}\cdots T_3T_{(i-1)^\vee})
(T_{i-1}\cdots T_t)
(T_i\cdots T_3T_{i^\vee})(E_t).
\end{aligned}
\]
The initial product of blocks reduces to $T_1$ when $i=4$. If $t\ge4$, the identity $T_tT_{t-1}(E_t)=E_{t-1}$ and commutativity give $(T_i\cdots T_3T_{i^\vee})(E_t)=E_{t-1}$. If $t=3$, equivalently $j=i-2$, we instead use $T_3T_{i^\vee}(E_3)=E_{i^\vee}$ to obtain $(T_i\cdots T_3T_{i^\vee})(E_3)=E_{i^\vee}$. In both cases the resulting expression is the fixed root-vector formula for $r_{(i-1,j)}^+$. This proves~(1).

For~(2), we first prove the boundary case $i=j+1$. If $j=2$, then
\[
T_2(r_{(3,2)}^+)
=
T_2T_1T_3(E_2)
=
T_1T_2T_3(E_2)
=
T_1(E_3)
=
r_{(3,1)}^+.
\]
For $j\ge3$, the fixed reduced expression gives
\[
r_{(j+1,j)}^+
=
T_1(T_3T_2)\cdots
(T_j\cdots T_3T_{(j+1)^\vee})
(T_{j+1}\cdots T_3)(E_{j^\vee}).
\]
Using the three-term braid relations and $T_1T_2=T_2T_1$, we move $T_j$ through the initial blocks, obtaining $T_{j^\vee}$ on their right. Since $T_{j^\vee}$ commutes with $T_4,\ldots,T_{j+1}$, we obtain
\[
\begin{aligned}
T_j(r_{(j+1,j)}^+)
&=
T_1(T_3T_2)\cdots
(T_j\cdots T_3T_{(j+1)^\vee})
(T_{j+1}\cdots T_4)
T_{j^\vee}T_3(E_{j^\vee})\\
&=
T_1(T_3T_2)\cdots
(T_j\cdots T_3T_{(j+1)^\vee})
(T_{j+1}\cdots T_4)(E_3)\\
&=
r_{(j+1,j-1)}^+,
\end{aligned}
\]
where we used $T_{j^\vee}T_3(E_{j^\vee})=E_3$.

For general $i>j+1$, repeated application of~(1) gives $r_{(i,j)}^+=T_i'T_{i-1}'\cdots T_{j+2}'(r_{(j+1,j)}^+)$. Since $T_j$ commutes with $T_i',\ldots,T_{j+2}'$, the boundary case gives
\[
T_j(r_{(i,j)}^+)
=
T_i'\cdots T_{j+2}'(r_{(j+1,j-1)}^+)
=
r_{(i,j-1)}^+,
\]
where the last equality follows again from~(1). Thus~(2) holds.

For~(3), parts~(1) and~(2) give
\[
r_{(i,j)}^+
=
(T_j'\cdots T_2')(T_i'\cdots T_3')(E_1),
\]
with an empty product omitted. If $2\le k\le j-1$, the same three-term braid calculation as before applies to the first string; if $j+2\le k\le i-1$, it applies to the second string; and if $k\ge i+2$, the assertion follows by commutativity. Hence $T_k'(r_{(i,j)}^+)=r_{(i,j)}^+$, and therefore the same holds for $T_k$. This proves~(3).

\end{document}